%% file: main.tex
\documentclass{article}
\usepackage{ulem}
\usepackage{subcaption}
\usepackage{mathtools}
\usepackage[a4paper, portrait, margin=1in]{geometry}
\usepackage[utf8]{inputenc}
\usepackage{mathbbol}
\usepackage{amsmath,amssymb}
\ifcsname @amsthm@reset@ynthm\endcsname
  \RemoveFromHook{package/amsthm/after}[firstaid/aliascounter]
\fi
\usepackage{amsthm}
\usepackage{booktabs}
\usepackage{graphicx}
\usepackage{longtable}
\usepackage{url}
\usepackage[numbers,square]{natbib}
\usepackage{multirow}
\usepackage{tikz}
\usepackage{tikz-cd}
\usetikzlibrary{arrows,matrix}
\usepackage{bbm}
\usepackage{authblk}

\usepackage{bm}  
\usepackage{comment}
\usepackage{enumerate}

\usetikzlibrary{matrix}

\usepackage{stmaryrd}

\input{macros}

\newcommand{\cphsdual}{\cite{CPHS_dual_preprint}} 
\newcommand{\cc}{\mathrm{c}}
\graphicspath{{}{img/}}

\newtheorem{theorem}{Theorem}[section]
\newtheorem{corollary}[theorem]{Corollary}

\usepackage{thmtools, thm-restate}
\declaretheorem[sibling=theorem]{lemma}

\usepackage[colorlinks=true, linkcolor=blue, citecolor=red, hypertexnames=false]{hyperref}

\theoremstyle{definition}
\newtheorem{definition}[theorem]{Definition}

\newtheorem{assumption}[theorem]{Assumption}

\theoremstyle{remark}
\newtheorem{remark}[theorem]{Remark}

\numberwithin{equation}{section}

\title{Local $L^2$ bounded commuting projections for multipatch spline finite elements through interface corrections}
\author{Martin Campos Pinto, Alexander Hoffmann, Frederik Schnack}
\date{\today}

\begin{document}

\maketitle

\begin{abstract}
We present commuting projection operators on de Rham sequences of two-dimensional multipatch spline spaces
with matching interfaces, which are local and stable in $L^2$ for an arbitrary number of patches around each vertex.
Following the approach of an earlier work by two of the authors, our projections consist of tensor-product
commuting projections on the single-patch de Rham sequences, plus local correction operators attached to the
edges, the vertices and the edge-vertex pairs of the multipatch decomposition, which enforce the conformity of the
projections and their commutation with the global derivatives. Here, the corrections are defined with a duality
construction based on local weight functions instead of path antiderivatives: this simplifies the analysis and
allows us to remove the former assumption that interior vertices are shared by exactly four patches. The resulting
operators are local projections onto the conforming spline spaces, they commute with the gradient and curl
operators, and they are locally $L^2$ stable with constants independent of both the diameter and inner resolution
of the patches. Our construction also applies to de Rham sequences with homogeneous boundary conditions.
\end{abstract}

\tableofcontents

\input{sections/approach.tex}
\input{sections/broken.tex}
\input{sections/differential_operators.tex}

\input{sections/conforming.tex}

\input{sections/construction}
\input{sections/results}
\input{sections/proofs}

\paragraph{Use of AI tools.}
The authors used AI assistants (Claude and Mistral models) to draft small parts of the text and check the consistency of notation. 
The authors have reviewed all the content and take full responsibility for it.

\bibliographystyle{amsplain}
\bibliography{refs}

\appendix
\input{sections/invariance.tex}

\input{sections/homogeneous.tex}

\end{document}

%% file: sections/approach.tex
\section{Introduction}
\label{sec:introduction}

\input{sections/introduction}

\subsection{Notation summary}
The following table summarizes the main notation used throughout this paper.

\renewcommand{\arraystretch}{1.25}
\begin{longtable}{l p{0.72\textwidth} }
\caption{Summary of notation}
\label{tab:notation} \\
\toprule
\textbf{Symbol} & \textbf{Description} \\
\midrule
\endfirsthead

\caption[]{Summary of notation (continued)} \\
\toprule
\textbf{Symbol} & \textbf{Description} \\
\midrule
\endhead

\bottomrule
\endfoot

\endlastfoot
$\ell$ & de Rham index ($0, 1, 2$) \\
$k$ & Patch index \\
$d$ & Dimension in the logical domain\\
$i, \bi = (i_1, i_2)$ & Basis index and multi-index \\
\midrule
$\Omega$ & Full multipatch domain \\
$\Omega_k$ & $k$-th patch \\
$F_k$ & Parametrization map for patch $k$ \\
$\cF^\ell_k$ & $\ell$-pushforward under mapping $F_k$ \\
$\tcF^\ell_k$ & Dual $\ell$-pushforward under mapping $F_k$ \\
$\cE, \cV$ & Sets of edges and vertices \\
$\cK$ & Set of patch indices \\
$\cK(e), \cK(\bfv)$ & Sets of patch indices sharing edge $e$ / vertex $\bfv$ \\
$\Omega(e), \Omega(\bfv)$ & $\mathrm{Int}\big(\cup_{k \in \cK(e)} \overline{\Omega_k}\big)$ / $\mathrm{Int}\big(\cup_{k \in \cK(\bfv)} \overline{\Omega_k}\big)$ \\
\midrule
$V^\ell$ & Continuous function space on $\Omega$ of de Rham level $\ell$\\
$V^\ell_k$ & Discrete function space on patch $k$  \\
$V^\ell_\pw$ & Global patchwise discrete function space \\
$V^\ell_\cc$ & $V^\ell \cap V^\ell_\pw$: Globally conforming discrete function space \\
$\Pi^\ell_\pw$ & Patchwise projection onto $V^\ell_\pw$ \\
$\Pi^\ell_k$ & Patch-local projection onto $V^\ell_k$ \\
$\tilde\Pi^\ell_e, \tilde\Pi^\ell_\bfv, \tilde\Pi^\ell_{e,\bfv}$ & Correction operators\\
\midrule
$\bcI^0$ & $\{0, \dots, n\}^2$: Index set of basis functions $\Lambda^{0,k}_\bi$ \\
$\bcI^{1}_d$ 
& $\{\bi \in \bcI^0 \mid i_d \geq 1\}$:
	Index set of basis functions $\bLambda^{1,k}_{d,\bi}$ for fixed $d$\\
$\bcI^{1}$ 
& $\left(\{1\} \times \bcI^{1}_1\right) \cup \left(\{2\} \times \bcI^{1}_2\right)$: 
Index set of basis functions $\bLambda^{1,k}_{d,\bi}$ \\
$\bcI^0_0$ & $\{1,\dots,n-1\}^2$: Patch-interior indices of $\bcI^0$ \\
$\bi^k(\bfv)$ & Unique index in $\bcI^0$ s.t. $\Lambda^{0,k}_{\bi^k(\bfv)}(\bfv) \neq 0$ \\
$\bi^k(e,i)$ & Index in $\bcI^0$ associated with edge index $i$ \\
$i^e(\bfv)$ & Edge index associated with vertex $\bfv$ \\
\midrule
$\lambda^0_i \in W^{1,\infty}((0,1))$ & Basis functions of $\VV$, $i \in \{0,...,n\}$ \\
$\Lambda^{0,k}_{\bi} \in H^1(\Omega_k)$ 
& Patchwise basis function for $V^0_k$, $\bi \in \bcI^0$ \\
$\bLambda^{1,k}_{d,\bi} \in H(\curl;\Omega_k)$ 
& Patchwise basis function for $V^1_k$, $(d,\bi) \in \bcI^1$ \\
$\Lambda^{2,k}_{\bi} \in L^2(\Omega_k)$ & Patchwise basis function for $V^2(\Omega_k)$, $\bi \in \{1,\dots,n\}^2$ \\
$\Lambda^{0,k}_{e,i} \in H^1(\Omega_k)$ & $\Lambda^{0,k}_{\bi^k(e,i)}$: Patchwise functions not vanishing at edge $e$ \\
$\Lambda^{0,k}_\bfv \in H^1(\Omega_k)$ & $\Lambda^{0,k}_{\bi^k(\bfv)}$: Single-patch function taking value $1$ at $\bfv$ \\
$\Lambda^{0,e}_i \in H^1(\Omega(e))$ & Edge-based conforming function, $e \in \cE$, $i \in \{0,\dots,n\}$ \\
$\Lambda^{0,e}_\bfv \in H^1(\Omega(e))$ & $\Lambda^{0,e}_{i^e(\bfv)}$: Edge-based function associated with vertex $\bfv$ \\
$\Lambda^{0,\bfv} \in H^1(\Omega(\bfv))$ & Vertex-based conforming function, $\bfv \in \cV$ \\
\midrule
$\theta_i \in L^2([0,1])$ & Dual functions to $\VV$ \\
$\Theta^{0,k}_{\bi} \in L^2(\Omega_k)$ & Dual functions to $V^0_k$ \\
$\bTheta^{1, k}_{\bi} \in H(\Div;\Omega_k)$ & Basis functions of extended dual space of $V^1_k$ \\
$\Theta^{2,k}_{\bi}  \in H^1(\Omega_k)$ & Basis functions of extended dual space of $V^2_k$ \\
\midrule
$s_i$ & Support of $\lambda^0_i$ \\
$S^k_\bi$ & Support of $\Lambda^{0,k}_\bi$ \\
$S^e_i$ & Multipatch support domain of $\Lambda^{0,e}_i$ \\
$S^\bfv$ & Multipatch support domain of $\Lambda^{0,\bfv}$ \\
$E_k(S^k_\bi), E_e(S^e_i)$ & Patch- and edge-based support extensions \\
$E_\cE(S^k_\bi), E_\cV(S^k_\bi)$ & Local edge and vertex domains overlapping $S^k_\bi$ \\
$E_h(S^k_\bi)$ & Maximal support extension of $S^k_\bi$ \\
\midrule
$\Phi^k_d, \Phi^e_d, \Phi^\bfv$ & Patchwise, edge-based, and vertex-based antiderivative operators \\
$\bGamma^{k}_{d,\bi}, \bGamma^{e,k}_{d,i}, \bGamma^{\bfv}$ & Corresponding weighting functions \\
\midrule
\multicolumn{2}{p{\linewidth}}{
	\textit{Note:} In basis functions, the superscript following the de Rham index denotes the domain of
	conformity, and so does the first superscript in weighting functions. For example, $\Lambda^{0,k}_\bfv \in H^1(\Omega_k)$, $\Lambda^{0,\bfv} \in H^1(\Omega(\bfv))$, 
	and $\bGamma^{k}_{d,\bi} \in H(\Div; \Omega_k)$. 
	All functions defined on a single patch $\Omega_k$ are implicitly extended by zero on $\Omega$. 
	This extension is in general only in $L^2(\Omega)$.
} \\
\midrule
\multicolumn{2}{p{\linewidth}}{
	A "hat" represents an object in the logical domain corresponding to the physical one.
	For example, $\hat \Lambda^{\ell}_\bi$ is the pullback of the physical basis function
	$\Lambda^{\ell,k}_\bi$. $\hat V^\ell$ is the discrete space
	of the pullbacks of $V^\ell_k$.
} \\
\bottomrule
\end{longtable}

\subsection{Setting and overview of the construction}
\label{sec:overview}

In this article, we consider the 2D grad-curl de Rham complex
\begin{equation} \label{dR}
	\RR 
	~ \xrightarrow{ \mathrm{id}}  ~
	V^{0} = H^1(\Omega)
	~ \xrightarrow{ \nabla }  ~
	V^{1} = H(\curl;\Omega) 
	~ \xrightarrow{ \curl}  ~
	V^{2} = L^2(\Omega) 
	~ \xrightarrow{ 0}  ~
	\{ 0 \}.
\end{equation}
The version with homogeneous boundary conditions is treated in Appendix~\ref{sec:hom} and 
the $\bcurl$-$\Div$ complex can be treated by a simple rotation argument that
is explained in detail in \cite{cps_bounded_2025}.
For a presentation of these complexes as $L^2(\Omega)$ Hilbert complexes see \cite{Arnold.Falk.Winther.2006.anum,  Arnold.Falk.Winther.2010.bams}.

Our domain is a multipatch geometry of the form
\begin{equation} \label{Om}
	\Omega = \Int\big(\bigcup_{k \in \cK} \overline{\Omega_k}\big) 
	\quad \text{ with } \quad \Omega_k = F_k(\hat \Omega) 
\end{equation}
consisting of disjoint, geometrically matching subdomains $\Omega_k$ parametrized by smooth maps $F_k$ on the reference domain $\hat\Omega = \openint{0}{1}^2$. Detailed constraints on the geometry and the maps are given in Section~\ref{sec:geom}.
On the discrete level, we consider a sequence of finite element spaces
\begin{equation} \label{dRh}
	V^{0}_\cc 
	~ \xrightarrow{ \nabla }  ~
	V^{1}_\cc 
	~ \xrightarrow{ \curl}  ~
	V^{2}_\cc	
\end{equation}
which is a subcomplex of \eqref{dR}, obtained as follows. 
Each patch $\Omega_k$ carries a local finite element sequence
\begin{equation}
	V^{0}_{k} 
	~ \xrightarrow{ \nabla }  ~
	V^{1}_{k} 
	~ \xrightarrow{ \curl}  ~
	V^{2}_{k} 
\end{equation}
with $V^{\ell}_k = \cF^\ell_k(\hat V^{\ell})$ the $\ell$-pushforward of a logical space $\hat V^{\ell}$ that admits a locally stable tensor-product basis described in the next section. Extending each patch-local function by zero outside its patch and summing over the patches yields the patchwise space
\begin{equation}
	V^{\ell}_\pw \coloneqq \bigoplus_{k \in \cK} V^\ell_k
	= \{ v \in L^2(\Omega) : v|_{\Omega_k} \in V^{\ell}_k  \text{ for } k \in \cK\}
\end{equation}
These spaces enforce no inter-patch continuity, so functions and vector fields in $V^{\ell}_\pw$ may be fully discontinuous across interfaces. We call these 
functions \textit{broken}.
The conforming
subspaces are then 
\begin{equation}\label{eq:Vh}
	V^{\ell}_\cc \coloneqq V^\ell_\pw \cap V^\ell
\end{equation}
where again, the spaces $V^\ell$ are given by \eqref{dR}. 
The conformity requires certain conditions of the broken functions
at patch interfaces, namely continuity for $\ell=0$ and tangential continuity for $\ell=1$.
Since $V^2 = L^2(\Omega)$, there are no interface condition for $\ell=2$.

Our objective is then to design $L^2$ stable projection operators on these discrete spaces, that yield a commuting diagram:
\begin{equation} \label{cd}
	\begin{tikzpicture}[ampersand replacement=\&, baseline] 
	\matrix (m) [matrix of math nodes,row sep=3em,column sep=3em,minimum width=2em] {
		~~ \RR ~ \bbb
			\&	~~ V^0 = H^1(\Omega) ~ \bbb
				\& ~~ V^1 = H(\curl;\Omega) ~ \bbb
					\& ~~ V^2 = L^2(\Omega) ~ \bbb
						\& ~~ \{ 0 \} ~ \bbb
		\\
		~~ \RR ~ \bbb
			\& ~~ V^0_\cc ~ \bbb
				\& ~~ V^1_\cc ~ \bbb
					\& ~~ V^2_\cc ~ \bbb
						\& ~~ \{ 0 \} ~ \bbb
		\\
	};
	\path[-stealth]
	(m-1-1) edge node [above] {$\mathrm{id}$} (m-1-2)
			edge node [right] {} (m-2-1)
	(m-1-2) edge node [above] {$\nabla$} (m-1-3)
			edge node [right] {$\Pi^0$} (m-2-2)
	(m-1-3) edge node [above] {$\curl$} (m-1-4)
					edge node [right] {$\Pi^1$} (m-2-3)
	(m-1-4) edge node [above] {$0$} (m-1-5)
			edge node [right] {$\Pi^2$} (m-2-4)
	(m-2-1) edge node [above] {$\mathrm{id}$} (m-2-2)			
	(m-2-2) edge node [above] {$\nabla$} (m-2-3)
	(m-2-3) edge node [above] {$\curl$} (m-2-4)
	(m-1-5) edge node [right] {} (m-2-5)
	(m-2-4) edge node [above] {$0$} (m-2-5)			
	;
	\end{tikzpicture}
\end{equation}

To define them, we start with patchwise
projection operators $\Pi^\ell_\pw$ onto the patchwise spaces $V^{\ell}_\pw$,
which have a local tensor-product structure and commute with the local (patchwise) differential operators.
For $\ell=0$, the projection is then obtained by composing the patchwise projection 
with a discrete \textit{conforming projection} 
$P: V^0_\pw \to V^0_\cc$, that is,
\begin{equation} \label{Pi0}
\Pi^0 \coloneqq P \Pi^0_\pw.
\end{equation}
The projection $P$ will be defined in Section~\ref{sec:discrete_projections} below,
using a geometric construction that can be split into the identity
plus local corrections at interfaces
\begin{equation}
	P = I + \sum_{e \in \cE} (P^e - I^e) + \sum_{\bfv \in \cV} (P^\bfv - I^\bfv) 
	+ \sum_{e \in \cE, \bfv \in \cV} (I^e_\bfv - P^e_\bfv)
\end{equation}
where $\cE$ are the edges and $\cV$ are the vertices of the multipatch domain
and $P^e$, $P^\bfv$, and $P^e_\bfv$ are discrete averaging operators which project onto local conforming subspaces,
and $I^e$, $I^\bfv$, and $I^e_\bfv$ are discrete restriction operators.
This allows us to rewrite the projection \eqref{Pi0} in the form of the patchwise projection $\Pi^0_\pw$ 
plus correction operators $\tPi^0_g$ associated with geometric entities $g$ of different types: edges, vertices, or 
edge-vertex pairs:
\begin{equation} 
	\Pi^0 = \Pi^0_\pw + \sum_{e \in \cE} \tPi^0_e + \sum_{\bfv \in \cV} \tPi^0_\bfv 
	+ \sum_{e\in \cE, \bfv \in \cV} \tPi^0_{e,\bfv}.
\end{equation}
The same structure appears in the the global projection onto $V^1_\cc$, which has the analogous form
\begin{equation}
	\Pi^1 \coloneqq \Pi^1_\pw 
			+ \sum_{e \in \cE} \tilde \Pi^1_e
					+ \sum_{\bfv \in \cV} \tilde \Pi^1_\bfv
						+ \sum_{e \in \cE, \bfv \in \cV(e)} \tilde \Pi^1_{e,\bfv}.
\end{equation}
Similarly, but without the necessity of vertex corrections, the projection onto $V^2_\cc$ reads
\begin{equation}
	\Pi^2 \coloneqq
		\Pi^2_\pw 
			+ \sum_{e \in \cE} \tilde \Pi^2_e
						+ \sum_{e \in \cE, \bfv \in \cV(e)} \tilde \Pi^2_{e,\bfv}.
\end{equation}

The global structure of $\Pi^1$ and $\Pi^2$ is the same as in \cite{cps_bounded_2025}, 
but here we use a new duality construction instead of path integrals to define them,
which simplifies the analysis and allows us to extend the result 
to multipatch domains with an arbitrary number of patches attached to any vertex.

Let us summarize our results in the following theorem.
\begin{theorem}
	Let assumptions from Section~\ref{sec:broken_multi-patch_spaces}
	on the geometry and discrete function spaces hold.
	Then the operators $\Pi^\ell$ 
	are local projections in the spaces $V^\ell_\cc$, $\ell = 0, 1, 2$.
	They yield a commuting diagram \eqref{cd} and are uniformly $L^2$-stable with
	respect to the size and inner resolution of the patches.
\end{theorem}

%
This theorem will be stated more precisely and proven in Section~\ref{sec:results}.
A precise meaning of the uniform stability will be given by 
listing discretization parameters 
$\kappa_1$, $\kappa_2, \dots$ on which our estimates depend. 

%% file: sections/introduction.tex
\providecommand{\claude}[1]{\textcolor{red}{([Claude] #1)}}

Structure-preserving finite element methods for Maxwell's equations, magnetohydrodynamics or the Vlasov--Maxwell
system rely on discrete spaces $V^\ell_h$ that form a subcomplex of a de Rham sequence
\cite{Nedelec.1980.numa,Bossavit.1988.IEE-A,Hiptmair.2002.anum,Arnold.Falk.Winther.2006.anum,Arnold.Falk.Winther.2010.bams,buffa_isogeometric_2011,hiptmair_splitting-based_2018,carlier_variational_2025};
in particle-in-cell schemes, this structure is also what preserves the discrete Gauss laws and the Hamiltonian structure
\cite{kraus2016gempic,CPKS_variational}.
A key tool for the analysis of these methods are projections $\Pi^\ell$ onto the spaces $V^\ell_h$ that commute with the
differential operators and are bounded in $L^2$, uniformly in the mesh size: they yield stable discrete Poincar\'e
inequalities, well-posedness and convergence for discrete Hodge--Laplace, grad-div and curl-curl problems, spectral correctness
and the correct approximation of harmonic fields \cite{Arnold.Falk.Winther.2006.anum,Arnold.Falk.Winther.2010.bams}.
It is also desirable that these projections be local, as they yield error estimates
in terms of local best approximations and under minimal elementwise regularity
\cite{ern_equivalence_2022,chaumont-frelet_stable_2024}, 
which is important for locally refined meshes and adaptivity \cite{falk_local_2014,cps_bounded_2025}.

Projections that interpolate geometric degrees of freedom (such as point values, edge and face integrals) commute with the
differential operators by Stokes' theorem, but they are not defined on $L^2$ fields: more stable operators are needed.
In one dimension however, the problem is easy: local $L^2$-stable projections $\Pi^0$ onto discrete spaces can be built with local
dual functions, and the projection $\Pi^1 u \coloneqq (\Pi^0\Phi u)'$, where $\Phi$ is an antiderivative, is $L^2$-stable and
commutes with the derivative as long as $\Pi^0$ preserves constants. 
On tensor-product spaces the same construction applies one direction at a time
\cite{buffa_isogeometric_2011}. On unstructured meshes however, there are no coordinate lines along which to take antiderivatives,
and other mechanisms are needed.
A usual one is to smooth the fields before interpolating them: after a correction steps intended to restore the projection property perturbed by the initial smoothing, this leads to commuting projections which are bounded but not local \cite{schoberl_multilevel_2005,schoberl_posteriori_2007,christiansen_smoothed_2007,christiansen_stability_2007,Arnold.Falk.Winther.2006.anum,Arnold.Falk.Winther.2010.bams,ern_mollification_2016}.
Local commuting projections were then constructed using local weight functions: first bounded in the graph norms but not in $L^2$ \cite{falk_local_2014}, then in $L^2$ \cite{arnold_local_2021}, the bound relying on a
conjecture on the right inverses of the exterior derivative on extended stars;
in \cite{ern_local_2026}, the local $L^2$ stability was fully established using discrete weight functions computed on Alfeld splits. All these constructions are for simplicial meshes.

In this article we consider multipatch spaces: the domain is a union of mapped patches $\Omega_k = F_k(\hat\Omega)$, where each patch
carries the pushforward $V^\ell_k$ of a logical tensor-product space of spline type. These patch spaces form local de Rham sequences, 
and the conforming spaces are $V^\ell_\cc = V^\ell_\pw\cap V^\ell$, with $V^\ell_\pw$ the patchwise broken spaces made of the local patch spaces.
Such spaces are used in multipatch isogeometric methods \cite{buffa_isogeometric_2011,Buffa_Doelz_Kurz_Schoeps_Vazquez_Wolf_2019}
and in broken-FEEC schemes \cite{guclu_broken_2022,campos-pinto_broken-feec_2022}.
On these spaces the tensor-product construction above only gives broken projections, which do not map into $V^\ell_\cc$,
and the local operators that restore the interface conformity by interpolation are not $L^2$-stable.
In \cite{cps_bounded_2025}, two of us have constructed local commuting projections on 2D multipatch spaces in the form of a patchwise
projection plus local corrections attached to the interfaces, built with path antiderivatives across the patch edges and
vertices. These projections are $L^p$-stable uniformly in the patch sizes and resolutions, and they allow for non-matching
interfaces with nested resolutions. However, the path antiderivatives must be designed for each edge and vertex configuration,
and the construction requires that every interior vertex be shared by exactly four patches.

In this article we remove this valence condition, for matching interfaces.
We keep the structure of the projections of \cite{cps_bounded_2025}: a patchwise projection $\Pi^\ell_\pw$ plus local corrections
$\tPi^\ell_e$, $\tPi^\ell_\bfv$ and $\tPi^\ell_{e,\bfv}$ attached to the edges, the vertices and the edge-vertex pairs of the
multipatch decomposition, but we define the corrections with a duality construction instead of path integrals.
Our main result, Theorem~\ref{thm:main}, states that the resulting operators are local projections onto the conforming spaces,
that they commute with the differential operators, and that they are locally $L^2$-stable, uniformly in the size and the
resolution of the patches, for any (bounded) number of patches around each vertex.
We only consider $L^2$ bounds here; $L^p$ bounds should also be provable using standard scaling arguments.

In a companion article \cphsdual{}, we present an extension of this work where the same projections are obtained in a direct form
involving dual functions which are biorthogonal to a basis of the conforming space $V^\ell_\cc$. 
This extension 
follows a general strategy which also covers non-matching (edge-nested) patch interfaces, without any condition at the vertices.

The article is organized as follows. The main notations are summarized in Table~\ref{tab:notation} below.
Section~\ref{sec:overview} describes the setting and the structure of the projections, and states our main result in a
simplified form.
Section~\ref{sec:broken_multi-patch_spaces} describes the multipatch geometry and the broken spaces,
Section~\ref{sec:differential_operators} the broken differential operators and the edge- and vertex-based parametrizations, and
in Section~\ref{sec:conforming} we detail the conforming spaces and some local projections on the broken and conforming spaces.
The commuting projections are then defined in Section~\ref{sec:ConstructionCommutingProjections}, before our main result 
is given in Section~\ref{sec:results} using intermediate results which are the topic of Section~\ref{sec:proofs}.

%% file: sections/broken.tex
\section{Broken multipatch spaces}
\label{sec:broken_multi-patch_spaces}

\subsection{Multipatch geometry}

\label{sec:geom}

As described above, we consider a Lipschitz domain $\Omega$ 
of the form \eqref{Om}, made of disjoint open patches
$\Omega_k = F_k(\hat \Omega)$ with smooth mappings
$F_k$, $k \in \cK$ with $\cK$ being the set of patch indices, and $\hat\Omega = (0,1)^2$.
We denote by $H_k$ the diameter of the patch $\Omega_k$, 
and assume that the mappings are diffeomorphisms
with $C^1$-regularity up to the boundary,
and Jacobian matrices satisfying%
\newcounter{kappa}%
\refstepcounter{kappa}\label{kappa:bound_DF}%
\refstepcounter{kappa}\label{kappa:bound_DF_inv}%
\begin{equation} \label{kappa_12}
\norm{DF_k(\hbx)} \le \kappa_\text{\ref*{kappa:bound_DF}} H_k 
\quad \text{ and } \quad
\norm{(DF_k(\hbx))^{-1}} \le \kappa_\text{\ref*{kappa:bound_DF_inv}}  (H_k)^{-1}
\end{equation}
for all $\hbx \in \hat \Omega$ and $k \in \cK$.
In particular, it holds
\begin{equation}  \label{boundsDF}
\norm{DF_k(\hbx)} \sim H_k, 
\quad 
\norm{(DF_k(\hbx))^{-1}} \sim (H_k)^{-1}, 
\quad
\det (DF_k(\hbx)) \sim H_k^2. 
\end{equation}
For the patch diameters we assume local quasi-uniformity in the sense 
that for any two patches $k, k' \in \cK$ 
whose boundaries intersect,
\refstepcounter{kappa}
\begin{equation}\label{eq:local_quasi_uniformity}
    H_k/ H_{k'} \leq \kappa_\thekappa,
\end{equation}
i.e.~$H_{k} \sim H_{k'}$.
We further assume that the patch decomposition is geometrically conforming: the intersection of two closed patches is either empty, a shared vertex, or a shared edge. Moreover, the parametrization of two patches adjacent to an interior edge provide the same parametrization of the edge up to a possible change in orientation.

For a patch vertex $\bfv\in\cV$, we gather the 
indices of the contiguous patches in the set
\begin{equation}\label{eq:index_set_vertex}
\cK(\bfv) = \{k \in \cK: \bfv \in \partial \Omega_k\}. 
\end{equation}
We assume that the number of these patches is bounded, i.e.
\refstepcounter{kappa}
\begin{equation}\label{eq:bounded_valence}
    |\cK(\bfv)| \leq \kappa_\thekappa.
\end{equation}

\subsection{Tensor-product logical spaces}
\label{tensorprodspaces}

Following \cite{Hiptmair.2002.anum,buffa_isogeometric_2011,perse_geometric_2021}, we construct the discrete spaces on each patch by pushing forward the tensor-product de Rham sequence
\begin{equation*}
\hat V^{0}
~ \xrightarrow{ \nabla }  ~
\hat V^{1} 
~ \xrightarrow{ \curl}  ~
\hat V^{2} ,
\end{equation*}
defined on the logical Cartesian domain $\hat\Omega$.
The spaces are given by the tensor-product constructions
\begin{equation} \label{hVk}
\hat V^{0}  \coloneqq \VV^{0} \otimes \VV^{0},
\qquad
\hat V^{1}  \coloneqq \begin{pmatrix}
  \VV^{1} \otimes \VV^{0}
  \\ \noalign{\smallskip}
  \VV^{0}\otimes \VV^{1}
\end{pmatrix},
\qquad
\hat V^{2}  \coloneqq \VV^{1} \otimes \VV^{1},
\end{equation}
where $\VV^0$ and $\VV^1$ are one-dimensional spaces defined in Section~\ref{sec:spaces_1D}.

\subsubsection{One-dimensional spaces}
\label{sec:spaces_1D}

For our construction we consider univariate spaces 
\begin{equation} \label{1D_seq}
\VV^{0} \subset W^{1,\infty}(\openint{0}{1}) \quad \text{and} \quad
\VV^{1} \subset L^\infty(\openint{0}{1})
\end{equation} 
that form an exact de Rham sequence on the reference interval, 
\begin{equation}
	\RR
	~ \xrightarrow{ ~ \imath ~ }  ~
	\VV^0
	~ \xrightarrow{ ~ \frac{d}{d\hat{x}} ~ }  ~
	\VV^1
	~ \xrightarrow{ ~ 0 ~ }  ~
	\{0\}.
\end{equation}
In particular the derivative is surjective, $\VV^0$ contains constants, and
\begin{equation}
	n \coloneqq \dim(\VV^1) = \dim(\VV^0) - 1.
\end{equation}

Here, we follow \cite{cps_bounded_2025} and assume that the first space 
$\VV^0$ is equipped with a basis 
$\{\lambda^0_i : i = 0, \dots, n \}$ 
satisfying locality and 
stability properties which are based on the assumptions in \cite[Section~3.2]{cps_bounded_2025},
and listed below, with parameters $\kappa_i$ independent of $n$, $H_k$ for $k\in \cK$,
and the number of patches.

\begin{assumption}\label{ass:primal_basis}
    The basis 
    of $\VV^0$ satisfies the following properties:
    \begin{itemize}
    \item Endpoint interpolation:
    \begin{equation} \label{eq:interpolation_boundary}
        \lambda^0_i(0) = \delta_{i,0}
        \qquad \text{ and } \qquad
        \lambda^0_i(1) = \delta_{i,n}.
    \end{equation}

    \item Bounded overlapping and quasi-uniformity: 
    the supports
    \begin{equation}\label{eq:support_lambda_i}
        s_i \coloneqq \supp \lambda^0_i =  [a_i,b_i]
    \end{equation}
    are bounded by
    \refstepcounter{kappa}
    \begin{equation} \label{S_size}
            \kappa_\thekappa^{-1} \hat h \le \diam(s_i) \le \kappa_\thekappa \hat h
            \qquad \text{with} \qquad 
            \hat h \coloneqq (n+1)^{-1},
    \end{equation}
    and the number of overlapping supports is bounded:
    \refstepcounter{kappa}
    \begin{equation} \label{eq:overlap}
            \#\big(\{ j : s_j \cap s_i \neq \emptyset \}\big)
            \le \kappa_\thekappa
            \qquad
            \text{ for } i = 0, \dots, n.
    \end{equation}
    Note also that due to the endpoint interpolation property, we have $a_0 = 0$ and $b_n = 1$.

    \item Symmetry:
    \begin{equation}\label{eq:lambda_reparametrized}
            \lambda^0_i(1-\hat x) = \lambda^0_{n-i}(\hat x) 
            \quad \forall \hat x \in [0,1],~ 0 \leq i \leq n,
    \end{equation}

    \item Inverse estimate:%
        \refstepcounter{kappa}
        for all $\vp \in \VV^{0}$
        and all $s_i$, $0 \le i \le n$, it holds
        \begin{equation} \label{eq:inverse_est_new}
            \norm{\frac{d}{d\hat x} \vp}_{L^2(s_i)} 
                \le \kappa_\thekappa \; \hat h^{-1} \norm{\vp}_{L^2(s_i)}.
        \end{equation}

    \item Uniform boundedness:
        \begin{equation}\label{eq:lambda_boundedness}
            \norm{\lambda^0_i}_{L^\infty((0,1))} \le 1 \qquad \text{for } i=0,...,n.
        \end{equation}
    \item Partition of unity:
        \begin{equation}\label{eq:lambda_pu}
            \sum_{i=0}^n \lambda^0_i = 1 \quad \text{on } [0,1].
        \end{equation}
    \end{itemize}
\end{assumption}

Due to \eqref{eq:lambda_pu} the $\lambda^0_i$ functions form a local partition of 
unity as well. For any $0 \leq i \leq n$ we write
\begin{equation}\label{eq:def_relation_sim_1D}
    j \sim i \quad \text{iff} \quad \supp s_j \cap s_i \neq \emptyset
\end{equation}
using the notation~\eqref{eq:support_lambda_i}.
Then we have
\begin{equation}\label{eq:lambda_pu_local}
    \sum_{j\sim i} \lambda^0_j = 1 \quad \text{on } s_i  = [a_i, b_i].
\end{equation}

For the second univariate space 
$\VV^1 \subset L^\infty((0,1))$ 
we consider a basis of the form
\begin{equation}
\lambda^1_j 
	\coloneqq \frac{d}{d\hat{x}}\Big(-\sum_{i=0}^{j-1} \lambda^0_i\Big),
\quad j = 1, ..., n,
\end{equation}
so that the derivatives of the first basis functions read
\begin{equation}\label{eq:derivative_lambda}
	\frac{d \lambda^0_i}{d\hat x} = \lambda^1_i - \lambda^1_{i+1} 
	\quad \text{for} \quad 0 \leq i \leq n,
\end{equation}
with the convention $\lambda^1_j=0$ for $j\notin\{1,\dots,n\}$.

An important particular case is provided by spline spaces 
\begin{equation*}
	\VV^{0} = \mathbbm{S}^p_{\bs\alpha},  \qquad
	\VV^{1} = \mathbbm{S}^{p-1}_{{\bs\alpha} - 1} 
\end{equation*}
where $p$ and $\bs\alpha$ are the degree and regularity vector of the first space, 
as described in \cite{buffa_isogeometric_2011}.
Let $0= \hat x_0 < \hat x_1 < ... < \hat x_m = 1$ be the break points of the spline space.
We assume $p>0$ and
$0 \leq \alpha_j \leq p-1$ for $j=1,...,m-1$,
meaning the splines in $\VV^{0}$ should be continuous, 
and $\alpha_0 = \alpha_m = -1$ at the boundary.
We also assume that the break points are quasi-uniform, i.e.~the ratio between the largest and the
smallest of the lengths $\hat x_{j+1} - \hat x_j$, $j = 0, \dots, m-1$, is bounded.
This also includes the polynomial spaces $\VV^0=\PP^p$, $\VV^1=\PP^{p-1}$. 
The endpoint interpolation \eqref{eq:interpolation_boundary} is obtained from the assumption on the
boundary components of the regularity vector,
symmetry \eqref{eq:lambda_reparametrized} follows from symmetric breakpoints and regularity, i.e.
$\hat x_{m-i} = 1 - \hat x_i$ and $\alpha_{m-i} = \alpha_i$, and the inverse estimate \eqref{eq:inverse_est_new} holds as well, 
see \cite{bazilevs_isogeometric_2006}.
In this case the parameters $\kappa_i$ depend on $p$ and on the quasi-uniformity ratio of the break points.

The next assumption concerns the existence and properties 
of a dual basis to $\{\lambda^0_i\}_{i=0}^n$.
\begin{assumption}\label{ass:dual_basis}
    There exists a family of functions $\{\theta_i\}_{i=0}^n \subseteq L^2([0,1])$ with the following
    properties:
    \begin{itemize}
    \item Duality:
        \begin{equation}
        \sprod{\lambda^0_i}{\theta_j}_{L^2([0,1])} = \delta_{ij}
        \quad \text{for } \quad
        0 \le i,j \le n.
        \end{equation}
    \item Bounded support:
        \begin{equation}\label{eq:theta_support}
        \supp \theta_i \subset s_i = [a_i, b_i].
        \end{equation}
    \item Symmetry:
        \begin{equation}\label{eq:theta_reparametrized}
        \theta_i(1-\hat x) = \theta_{n-i}(\hat x) \quad \forall \hat x \in [0,1].
        \end{equation}
    \item Boundedness:%
        \refstepcounter{kappa}
        \begin{equation}\label{eq:theta_boundedness}
        \norm{\theta_i}_{L^\infty(s_i)} \le \kappa_\thekappa \hat h^{-1}.
        \end{equation}
    \end{itemize}
\end{assumption}

In the spline setting these dual functions are standard constructions (e.g.~obtained from perfect B-splines \cite{de_boor_local_1976} or piecewise polynomials \cite{buffa_quasi-interpolation_2016,campos_pinto_moment_2020}).
We further define $\bar\theta_i \in W^{1,\infty}([0,1])$ as
\begin{equation}
    \label{theta_bar}
    \bar\theta_i(\hat x) \coloneqq \int_{\hat x}^1 \theta_i(\hat x') d\hat x'
    \quad \text{for } 0 \leq i \leq n.
\end{equation}
These functions will be used extensively for the construction of our operators. We will list 
here the most important properties.
The value at the end points are
\begin{equation}
    \bar\theta_i(0) = 1 \quad \text{and} \quad
    \bar\theta_i(1) = 0  \quad \text{for } 0 \leq i \leq n,
\end{equation}
where the first equation follows from the partition of 
unity property of the $\lambda^0_i$ \eqref{eq:lambda_pu}
and the second one from the definition. They are uniformly bounded,
\begin{equation}\label{eq:theta_bar_boundedness}
    \norm{\bar\theta_i}_{L^\infty((0,1))} \le C \quad \text{for } 0 \leq i \leq n,
\end{equation}
due to the norm estimate \eqref{eq:theta_boundedness} and local support \eqref{eq:theta_support} of $\theta_i$,
and their supports are bounded by 
\begin{equation}\label{eq:support_theta_bar}
    \supp(\bar \theta_i) \subset [0,b_i] \quad \text{for } 0 \leq i \leq n,
\end{equation}
which follows from \eqref{eq:theta_support} as well. $b_i$ was defined at \eqref{eq:support_lambda_i}.
By construction, the derivative has the form
\begin{equation}
    \frac{d \bar{\theta}_i}{d\hat x} (\hat x) = -\theta_i(\hat x)
    \quad \text{for } 0 \leq i \leq n.
\end{equation}

\begin{lemma}\label{lem:duality_theta_bar}
    For $i=0,...,n$ and $j=1,...,n$, it holds
    $$
    \sprod{\bar{\theta}_i}{\lambda^1_j}_{(0,1)} = \chi_{i \geq j} ~.
    $$
\end{lemma}
\begin{proof}
We use integration by parts and the interpolation property of the basis functions 
\eqref{eq:interpolation_boundary}
\begin{align*}
        \int_0^1 \bar\theta_i(\hat x) \lambda^1_j d\hat x
        &= \int_0^1 \bar\theta_i(\hat x) \frac{d}{d\hat x}(- \sum_{m=0}^{j-1}\lambda^0_m)(\hat x) d\hat x
        \\ &\quad= \bar\theta_i(1) \Big(- \sum_{m=0}^{j-1}\lambda^0_m\Big)(1)
                - \bar\theta_i(0) \Big(- \sum_{m=0}^{j-1}\lambda^0_m\Big)(0)
            - \int_0^1 -\theta_i(\hat x) (- \sum_{m=0}^{j-1}\lambda^0_m)(\hat x) d\hat x
        \\ &\quad= 1 - \chi_{i \leq j-1}
        \\ &\quad= \chi_{i \geq j}.
\end{align*}
\end{proof}
\begin{remark}
	Lemma~\ref{lem:duality_theta_bar} implies that 
	$\bar \theta_0 \perp \VV^1$.
\end{remark}

\subsubsection{Primal spaces on the logical patch}
\label{sec:logical_tensor_product_spaces}

Using these 1D basis functions, we construct bases for the tensor product spaces 
$\hat V^\ell$. For $\ell=0$, 
we define the index set
\begin{equation}
\bcI^0 \coloneqq \{0,1,...,n\}^2
\end{equation}
and
$\hat\Lambda^0_\bi \coloneqq \lambda^0_{i_1} \otimes \lambda^0_{i_2}$
so that
\begin{equation}
\hat{V}^0 = \Span \{ \hat\Lambda^0_\bi \}_{\bi\in \bcI^0}.
\end{equation}
The functions $\hat\Lambda^0_\bi$ are supported in the Cartesian domains
\begin{equation} \label{hSki}
\hat S_{\bi} = s_{i_1} \times s_{i_2}.
\end{equation}
We know from \eqref{eq:overlap} that the support of basis functions overlap in a bounded way,
that is, given a basis index $\bi$, there is a uniformly bounded number of basis functions whose
support has a non-empty intersection with $\hat S_\bi$. Also, we have
\begin{equation}\label{eq:Lambda_hat_bounded}
    \norm{\hat\Lambda^0_\bi}_{L^2(\hat\Omega)} \leq C \hat h
\end{equation}
due to the boundedness of the $\lambda^0_i$ basis functions \eqref{eq:lambda_boundedness} and their local
support \eqref{S_size}.

For $\ell =1$, we define the index sets
\begin{equation}
\bcI^1_d \coloneqq \{ \bi \in \bcI^0 \, | \, i_d \geq 1 \}, 
\qquad \bcI^1 \coloneqq \left(\{1\} \times \bcI^1_1\right) \cup \left(\{2\} \times \bcI^1_2\right).
\end{equation}
We let $\hat\bLambda^1_{1,\bi} \coloneqq \be_1 \lambda^1_{i_1} \otimes \lambda^0_{i_2}$
for $\bi \in \bcI^1_1$
and $\hat\bLambda^1_{2,\bi} \coloneqq \be_2 \lambda^0_{i_1} \otimes \lambda^1_{i_2}$
for $\bi \in \bcI^1_2$ to get
\begin{equation}
\hat{V}^1 = \Span \{ \hat\bLambda^1_{(d,\bi)} \}_{(d,\bi) \in \bcI^1}
\end{equation}
and at last for $\ell =2$, 
\begin{equation}
	\bcI^2 \coloneqq \{1,...,n\}^2
\end{equation}
so that with
$\hat\Lambda^2_{\bi} \coloneqq \lambda^1_{i_1} \otimes \lambda^1_{i_2}$
for $\bi \in \bcI^2$ we have
\begin{equation}
\hat V^2 = \Span \{ \hat\Lambda^2_\bi \}_{\bi \in \bcI^2}
\end{equation}


\subsubsection{Extended dual spaces on the logical patch}

For $\ell \in \{0,1,2\}$, we define extended dual spaces $\check V^{\ell}$ in the logical domain for 
previously defined spaces $\hat V^\ell$. 
We start with the basis functions of $\check V^0$,
\begin{equation}
	\check\Theta^0_\bi \coloneqq \theta_{i_1} \otimes \theta_{i_2}
    \quad \forall \bi \in \check\bcI^0 \coloneqq \bcI^0.
\end{equation}
The one-dimensional estimates \eqref{eq:theta_support},
\eqref{eq:theta_boundedness}, and \eqref{S_size} imply
\begin{equation}\label{eq:support_scaling_Theta2_hat}
    \supp(\check\Theta^0_\bi)
    \subset [a_{i_1},b_{i_1}]\times[a_{i_2},b_{i_2}],
    \qquad
    \norm{\check\Theta^0_\bi}_{L^2(\hat\Omega)}\le C\hat h^{-1}.
\end{equation}
with the relation
\begin{equation}\label{eq:duality_Theta2_hat}
	\sprod{\check \Theta^0_\bi}{\hat \Lambda^0_\bj} = \delta_{\bi, \bj}
    \quad \forall \bi \in \check\bcI^0,\ \bj \in \bcI^0,
\end{equation}
which follows from the duality of $\theta_i$ and the tensor-product structure,
and then the space
\begin{equation}
    \check V^0 \coloneqq \Span \{\check \Theta^0_\bi\}_{\bi \in \check\bcI^0}.
\end{equation}
Due to \eqref{eq:duality_Theta2_hat}, $\check V^0$ is in duality with $\hat V^0$.

For $\check V^1$,
we define
\begin{equation}\label{eq:Theta1_hat}
	\check \bTheta^{1}_{1,\bi} \coloneqq \be_1 \bar\theta_{i_1} \otimes \theta_{i_2},
	\quad \check \bTheta^{1}_{2,\bi} \coloneqq \be_2 \theta_{i_1} \otimes \bar\theta_{i_2}
	\quad \text{for} \; (d,\bi) \in \check\bcI^1
\end{equation}
with the index set $\check{\bcI}^{1} \coloneqq \{1,2\} \times \bcI^0$.
It follows from \eqref{eq:theta_support} and\eqref{eq:support_theta_bar} that
\begin{align}
    \supp(\check\bTheta^1_{1,\bi})
    &\subset [0,b_{i_1}]\times[a_{i_2},b_{i_2}],
    &
    \supp(\check\bTheta^1_{2,\bi})
    &\subset [a_{i_1},b_{i_1}]\times[0,b_{i_2}].
    \label{eq:support_Theta1_hat}
\end{align}
We use these functions to define
\begin{equation}
    \check V^1 = \Span \big\{\check \bTheta^1_{(d,\bi)}\big\}_{(d,\bi) \in \check\bcI^1}.
\end{equation}

\begin{lemma}\label{lem:duality_Theta1_hat}
    For $(d,\bi) \in \check\bcI^1, (\tilde d,\bj) \in \bcI^1$, $d' = 3-d$, we have
    \begin{equation}
            \sprod{\check \bTheta^1_{d,\bi}}{\hat\bLambda^1_{\tilde d,\bj}}
            = \delta_{d,\tilde d}\chi_{i_d \geq j_d} \delta_{i_{d'}, j_{d'}}
    \end{equation}

    This implies in particular that
    \begin{equation}
    \check \bTheta^1_{1,(0,j)}, \check \bTheta^1_{2,(j,0)} \perp \hat V^1 \quad \forall j \in \{0, ..., n\}.
    \end{equation}
\end{lemma}
\begin{proof}
This follows from the tensor-product structure and Lemma~\ref{lem:duality_theta_bar}.
\end{proof}

We define the mapping
\begin{equation}
    \hat T^1: \hat V^1 \rightarrow \check V^1, 
    \quad\hat\bLambda^1_{1,\bi} \mapsto \check\bTheta^1_{1,\bi} - \check\bTheta^1_{1,(i_1-1,i_2)},
    \quad \hat\bLambda^1_{2,\bi} \mapsto \check\bTheta^1_{2,\bi} - \check\bTheta^1_{2,(i_1,i_2-1)}
\end{equation}
for $\bi \in \bcI^1_d$ and $d = 1,2$. We obtain the duality relation
\begin{equation}\label{eq:duality_T1}
    \sprod{\hat T^1 \hat\bLambda^1_{d,\bi}}{\hat\bLambda^1_{\tilde d,\bj}} 
    = \delta_{d,\tilde d} \delta_{\bi,\bj}
    \quad \text{for } d,\tilde d\in \{1,2\},~ \bi \in \bcI^1_d,~ \bj \in \bcI^1_{\tilde d}.
\end{equation}
Since $\hat T^1$ is an injection, but not surjective,
we call $\check V^1$ the extended dual space of $\hat V^1$.

\paragraph{Some properties.}
The extended dual basis functions $\check\bTheta^1_{d,\bi}$ satisfy for $(d,\bi) \in \check\bcI^1$
\begin{equation}\label{eq:DivTheta1Hat}
\check\bTheta^1_{d, \bi} \in H(\hDiv;\hat\Omega),
\quad \text{ with } \quad 
-\hDiv \check \bTheta^1_{d, \bi} = \check \Theta^0_{\bi},
\end{equation}
with logical fluxes on $\partial \hat \Omega$ given by
\begin{equation}\label{eq:flux_Theta1_hat}
\hat \bn \cdot \check\bTheta^1_{d,\bi}(\hbx) =
\begin{cases}
    - \delta_{d,1} \theta_{i_2}(\hx_2) ~~ &\text{ on } \{\hx_1 = 0\}
    \\
    0 ~~ &\text{ on } \{\hx_1 = 1\}
    \\
    - \delta_{d,2} \theta_{i_1}(\hx_1) ~~ &\text{ on } \{\hx_2 = 0\}
    \\
    0 ~~ &\text{ on } \{\hx_2 = 1 \}
\end{cases}
\end{equation}

At last, we define 
\begin{equation}\label{eq:Theta2_hat}
    \check \Theta^{2}_\bi \coloneqq \bar\theta_{i_1} \otimes \bar\theta_{i_2}
    \quad \forall \bi \in \check\bcI^2 \coloneqq \bcI^0.
\end{equation}
The one-dimensional estimate
\eqref{eq:support_theta_bar} yields
\begin{equation}\label{eq:support_scaling_Theta0_hat}
    \supp(\check\Theta^2_\bi)
    \subset [0,b_{i_1}]\times[0,b_{i_2}],
\end{equation}
and we obtain 
\begin{lemma}\label{lem:duality_theta0_hat}
    For $\bi\in \check\bcI^2, \bj \in \bcI^2$, we have
    \begin{equation}\label{eq:duality_theta2_hat}
            \sprod{\check \Theta^2_\bi}{\hat\Lambda^{2}_{\bj}}
            = \chi_{i_1 \geq j_1} \chi_{i_2 \geq j_2}.
    \end{equation}

    This implies in particular that
    \begin{equation}
    \check\Theta^2_{(i,0)},\check\Theta^2_{(0,i)}  \perp \hat V^2 \quad \forall i \in \{0,...,n\}.
    \end{equation}
\end{lemma}
\begin{proof}
    Similar as the proof of Lemma~\ref{lem:duality_Theta1_hat} by using 
	Lemma~\ref{lem:duality_theta_bar}
    and the tensor-product structure.
\end{proof}

We obtain the space
\begin{equation}
    \check V^2 \coloneqq \Span \{\check \Theta^2_\bi\}_{\bi \in \check\bcI^2}.
\end{equation}
and define the mapping
\begin{equation}
    \hat T^2: \hat V^2 \rightarrow \check V^2,
    \quad \hat \Lambda^2_\bi \mapsto \check \Theta^2_\bi
    - \check \Theta^2_{(i_1 - 1, i_2)} - \check \Theta^2_{(i_1, i_2 - 1)} + \check \Theta^2_{(i_1-1, i_2 - 1)}
\end{equation}
for $\bi \in \bcI^2$ and obtain from Lemma~\ref{lem:duality_theta0_hat}
\begin{equation}\label{eq:duality_T2}
    \sprod{\hat T^2 \hat \Lambda^2_\bi}{\hat \Lambda^2_\bj} = \delta_{\bi,\bj}.
\end{equation}
As $\hat T^1$ before, $\hat T^2$ is an injection as well,
but not surjective, and $\check V^2$ an extended dual space of $\hat V^2$.

\paragraph{Some properties:}

For any $\bi \in \check\bcI^2$, $\check \Theta^2_\bi$ is in $H^1(\hat\Omega)$ and satisfies
\begin{equation} \label{eq:bcurl-theta-2-hat}
\begin{aligned}
    \widehat \bcurl \check  \Theta^2_\bi
    &= \hat\partial_2 \check \Theta^2_\bi \be_1 - \hat \partial_1 \check  \Theta^2_\bi \be_2 \\
    &= - \bar \theta_{i_1} \otimes \theta_{i_2} \be_1 + \theta_{i_1} \otimes \bar \theta_{i_2} \be_2 \\
    &=   \check \bTheta^1_{2, \bi} - \check \bTheta^1_{1, \bi}\\
\end{aligned}
\end{equation}

The traces of $\check \Theta^2_\bi$ on the edges of $\partial \hat \Omega$ are given by
\begin{equation} \label{eq:gamma-k-bd}
	\check \Theta^2_\bi(\hbx) =
    \begin{cases}
         \bar \theta_{i_2}(\hx_2) ~~ &\text{ on } \{\hx_1 = 0\},
        \\
        0 ~~ &\text{ on } \{\hx_1 = 1\},
        \\
        \bar \theta_{i_1}(\hx_1) ~~ &\text{ on } \{\hx_2 = 0\},
        \\
        0 ~~ &\text{ on } \{\hx_2 = 1 \},
    \end{cases}
\end{equation}
note that none of these values depends on both variables. 

For completeness, let us define the mapping 
\begin{equation}
    \hat T^0: \hat V^0 \rightarrow \check V^0, \hat\Lambda^0_\bi \mapsto \check\Theta^0_\bi
    \quad\text{for }\bi \in \bcI^0.
\end{equation}
Now we can summarize the relation between the spaces introduced above with the following (non-commuting) diagram,
\begin{equation}
  \begin{tikzcd}\label{eq:commuting_diagram_duality}
    \hat V^0 \arrow{r}{\hat \nabla} \arrow[<->]{d}{\hat T^0}
    & \hat V^1 \arrow{r}{\hcurl}  \arrow{d}{\hat T^1}
    & \hat V^2 \arrow{d}{\hat T^2}
    \\
    \check V^0 
    & \arrow[swap]{l}{\hDiv} \check V^1 
    & \arrow[swap]{l}{\widehat\bcurl} \check V^2
  \end{tikzcd}
\end{equation}
where the $\leftrightarrow$-arrow for $\hat T^0$ indicates that it is an isomorphism while $\hat T^1$ and $\hat T^2$
are only injections.

\subsection{Broken basis functions on the multipatch domain} 
\label{sec:bbf}

\subsubsection{Primal and dual pushforwards}
In order to define basis functions in the physical domain we use pushforward operators
which we will introduce in the following. Let $\hat U \subset \RR^2$ be an open bounded Lipschitz domain
and $F: \hat U \rightarrow U$ be a diffeomorphism with $C^1$-regularity up to the boundary.
In two dimensions the pushforward operators read
\begin{equation}
  \left\{
  \begin{aligned}
  &\cF^0_F : \hat \phi \mapsto \phi \coloneqq \hat \phi \circ F^{-1}
  \\
  &\cF^1_F : \hat \bu \mapsto \bu \coloneqq  \big(DF^{-T} \hat \bu \big)\circ F^{-1}
  \\
  &\cF^2_F : \hat f \mapsto f \coloneqq  \big(J_{F}^{-1} \hat f \big)\circ F^{-1}
  \end{aligned}
  \right.
\end{equation}
where $DF = \big(\partial_b F_a(\hat \bx)\big)_{1 \le a,b \le 2}$
is the Jacobian matrix of $F$. We assume that $F$ is positively oriented, i.e. 
$\det DF > 0$, and denote $J_F \coloneqq \det DF$
its metric determinant, 
see e.g. \cite{Hiptmair.2002.anum,kreeft2011mimetic,Buffa_Doelz_Kurz_Schoeps_Vazquez_Wolf_2019}. 

These maps induce isomorphisms $L^2(\hat U) \simeq L^2(U)$. 
Crucially, the pushforwards commute with the differential operators, namely
\begin{equation*}
\nabla \cF^0_F \hat \phi = \cF^1_F \hat \nabla \hat \phi,
\qquad 
\curl \cF^1_F \hat \bu = \cF^2_F \widehat \curl \hat \bu
\end{equation*}
which holds for all $\hat \phi \in H^1(\hat U)$ and 
$\hat \bu \in H(\hcurl; \hat U)$. 

We also define the dual pushforwards
\begin{equation}
    \begin{cases}
        \tcF^0_F : \hat f \mapsto (J_F^{-1} \hat f) \circ F^{-1}
        \\ \tcF^1_F : \hat \bv \mapsto (J_F^{-1} DF \hat\bv) \circ F^{-1}
        \\ \tcF^2_F:  \hat\phi \mapsto \hat\phi \circ F^{-1}
    \end{cases}
\end{equation}
which also have commuting properties:
\begin{align}
	\bcurl \tcF^2_F \hat\phi &= \tcF^1_F \widehat{\bcurl} \hat \phi \quad \forall \hat\phi \in H^1(\hat U),
	\label{eq:comm_pushforward_dual01}
	\\ \Div \tcF^1_F \hat\bv &= \tcF^0_F \hDiv \hat\bv \quad \forall \hat\bv \in H(\hDiv;\hat U).
\end{align}
Take $\hat f, \hat g \in L^2(\hat U)$ and $\hat\bu, \hat\bv \in L^2(\hat U)^2$. Then
we have for the $L^2$-inner product 
\begin{align}
    \sprod{\tcF_F^0 \hat f}{ \cF_F^0 \hat g }_U &= \sprod{\hat f}{\hat g}_{\hat U},
	\label{eq:PushforwardInnerProduct20}
    \\ \sprod{\tcF_F^1 \hat\bv}{ \cF_F^1 \hat\bu }_U &= \sprod{\hat\bv}{\hat\bu}_{\hat U},
    \label{eq:PushforwardInnerProduct11}
\end{align}
and note also that $\cF_F^0 = \tcF_F^2$ and $\cF_F^2=\tcF_F^0$. 
These are just a consequence of 
the transformation formula for integrals.

The inverse of the pushforward is referred to as pullback. 
Since the pullback is just the pushforward under the inverse of the mapping
the above properties
carry over to the pullback as well by exchanging $\hat U$ and $U$.
For any function $v$, denote the pullback on patch $\Omega_k$ as $\hat v^k$. The type of 
pullback that was applied to obtain $\hat v^k$ will be clear from the context. 
We will also sometimes just write $\hat v$ if it is obvious which patch 
we refer to.

For the pushforwards and pullbacks using the geometry mappings $F_k$, 
we can specify the stability bounds w.r.t.~the diameter $H_k$.
Specifically, let us choose a subset $\hat\omega \subset \hat\Omega$
and define $\omega \coloneqq F_k(\hat \omega)$.
For all 
$\hat \phi$, $\hat \bu$, $\hat f \in L^2(\hat \Omega)$
the pushforwards
$\phi \coloneqq \cF^0_k \hat \phi$, $\bu \coloneqq \cF^1_k \hat \bu$ and  $f \coloneqq \cF^2_k \hat f$
satisfy
\begin{equation} \label{L2_scale_pushforward}
	\left\{
  \begin{aligned}
  &\norm{\phi}_{L^2(\omega)} \sim H_k \norm{\hat \phi}_{L^2(\hat \omega)},
  \\
  &\norm{\bu}_{L^2(\omega)} \sim \norm{\hat \bu}_{L^2(\hat \omega)},
  \\
  &\norm{f}_{L^2(\omega)} \sim H_k^{-1} \norm{\hat f}_{L^2(\hat \omega)}.
  \end{aligned}
  \right.
\end{equation}

There is also a very useful property of the pushforwards regarding the traces on patch boundaries.
Let $\bn: \partial \Omega_k \rightarrow \RR^2$ be the outward normal field of $\Omega_k$ and $\hat\bn$
of $\hat \Omega$. We have that moments of tangential traces and normal fluxes transform with the 
pushforwards, i.e. for any $\hat \phi \in H^1(\hat\Omega)$,
\begin{align}
    \sprod{\bn \times \cF_k^1\hat \bu}{\tcF_k^2 \hat\phi}_{\partial\Omega_k} 
        &= \sprod{\hat \bn \times \hat \bu}{\hat \phi}_{\partial\hat\Omega} 
        \quad \forall \hat\bu \in H(\hcurl;\hat\Omega)\text{ and}
    \label{eq:transform_trace_tangential}
    \\ \sprod{\bn \cdot \tcF_k^1\hat \bv}{\cF_k^0 \hat\phi}_{\partial\Omega_k} 
        &= \sprod{\hat \bn \cdot \hat \bv}{\hat \phi}_{\partial\hat\Omega} 
        \quad \forall \hat\bv \in H(\hDiv;\hat\Omega).
	\label{eq:transform_trace_normal}
\end{align}
These can be proven by rewriting the traces as
\begin{align}
	\sprod{\bn \times \cF_k^1\hat \bu}{\tcF_k^2 \hat\phi}_{\partial\Omega_k}
	& = \sprod{\curl\cF_k^1\hat \bu}{\tcF_k^2 \hat\phi}_{\Omega_k}
		- \sprod{\cF_k^1\hat \bu}{\bcurl \tcF_k^2 \hat\phi}_{\Omega_k},
	\\ \sprod{\bn \cdot \cF_k^1\hat \bu}{\tcF_k^2 \hat\phi}_{\partial\Omega_k}
	& = \sprod{\cF_k^1\hat \bu}{\nabla \tcF_k^2 \hat\phi}_{\Omega_k} 
		+ \sprod{\Div\cF_k^1\hat \bu}{\tcF_k^2 \hat\phi}_{\Omega_k},
\end{align}
which follows from integration by parts formulas,
then using the commutativity of the differential operators with the pushforward
and \eqref{eq:PushforwardInnerProduct20} or \eqref{eq:PushforwardInnerProduct11} respectively.

Assume additionally, that $\hat\bu \in H(\hcurl;\hat{\Omega})$ has tangential trace
$\hat\bn \times \hat\bu \in L^2(\partial \Omega)$
and $\hat\bv \in H(\hDiv;\hat\Omega)$ has flux $\hat \bn \cdot \hat\bv \in L^2(\partial\Omega)$.
Then
\eqref{eq:transform_trace_tangential} and \eqref{eq:transform_trace_normal} 
also imply for any edge $e \subset \partial \Omega_k$ 
\begin{align}
	&\int_e (\bn \times \cF_k^1\hat \bu) \tcF_k^2 \hat\phi \, d\ell
	= \int_{\hat e} (\hat \bn \times \hat \bu) \, \hat\phi \, d\hat\ell \quad\text{and}
	\label{eq:transform_trace_tangential_edge}
	\\ 	&\int_e (\bn \cdot \tcF_k^1 \hat \bv ) \, \cF_k^0 \hat\phi \, d\ell
	= \int_{\hat e} (\bn \cdot \hat \bv) \, \hat\phi \, d \hat\ell
	\label{eq:transform_trace_normal_edge}
\end{align}
where $\hat e = F_k^{-1} (e)$ and $d\ell$ and $d\hat\ell$ are the line measures
of $e$ and $\hat e$ respectively.

\subsubsection{Primal spaces on the multipatch domain}

On each patch $\Omega_k = F_k(\hat \Omega)$ we obtain the local spaces
by pushing the logical spaces forward under the patch mapping, i.e.
$$
V^{\ell}_k \coloneqq \cF^{\ell}_k (\hat V^{\ell}).
$$

Basis functions for these single-patch spaces
are obtained by pushing forward the reference basis functions, i.e.
we define
\begin{equation}
	\Lambda^{\ell,k}_\bi \coloneqq \cF^\ell_k \hat\Lambda^{\ell}_\bi
\end{equation}
to obtain
\begin{equation}
	V^\ell_k = \Span\{\Lambda^{\ell,k}_\bi\}_{\bi \in \bcI^\ell}.
\end{equation}
As already explained in Section~\ref{sec:overview}, 
we then extend these patch-local functions by zero outside of the patch and sum them up to obtain
\begin{equation}\label{eq:Vpw}
	V^\ell_\pw = \bigoplus_{k\in \cK} V^\ell_k 
	= \Span\{\Lambda^{\ell,k}_\bi\}_{k\in \cK, \bi \in \bcI^\ell}.
\end{equation}

Of particular importance to us is the corresponding basis for $V^{0}_\pw$,
\begin{equation} \label{basis_pw}
\Lambda^{0,k}_{\bi}(\bx) \coloneqq \cF^0_k(\hat \Lambda^0_{\bi})
	=
	\begin{cases}
		\hat \Lambda^0_{\bi}(\hbx^k) ~ &\text{ for } \bx \in \Omega_k
		\\
		0 &\text{ elsewhere}
	\end{cases}
	\quad \text{ for } k \in \cK, ~~ \bi \in \bcI^0 = \{0, \dots, n\}^2
\end{equation} 
where $\hbx^k \coloneqq (F_k)^{-1}(\bx)$.
These functions have local supports mapped from \eqref{hSki},
\begin{equation} \label{eq:Ski}
S^{k}_\bi \coloneqq F_k(\hat S_\bi)  = \supp(\Lambda^{0,k}_{\bi})
\end{equation}
and bounded norm
\begin{equation}\label{eq:Lambda_bounded}
    \norm{\Lambda^{0,k}_\bi}_{L^2(\Omega)} \leq C h_k
\end{equation}
where we define
\begin{equation}
    h_k \coloneqq H_k \, \hat h
\end{equation}
with $\hat h$ from \eqref{S_size}. This follows from boundedness of $\hat\Lambda^0_\bi$ \eqref{eq:Lambda_hat_bounded}
and of the pushforward \eqref{L2_scale_pushforward}.

\subsubsection{Extended dual spaces on the multipatch domain}
\label{sec:extended_dual_spaces_physical}

The physical dual functions are analogously defined using 
the dual pushforwards, so for any $\ell \in \{0,1,2\}$ and $k \in \cK$
\begin{equation}\label{eq:def_theta_ell_k}
    \Theta^{\ell,k}_\bi = \tcF^\ell_k \check\Theta^\ell_\bi \quad \forall \bi \in \check{\bcI}^\ell.
\end{equation}
We also extend these functions by zero outside of $\Omega_k$ and define the spaces
\begin{equation}
    \tilde V^{0}_k = \Span \{\Theta^{0,k}_\bi\}_{\bi \in\check\bcI^0}
    \quad\text{and}\quad
    \tilde V^{\ell,\mathrm{ext}}_k = \Span \{\Theta^{\ell,k}_\bi\}_{\bi \in\check\bcI^\ell}
    \quad\text{for } \ell \in \{1,2\}.
\end{equation}
Using this definition and the properties on the pushforward, 
we obtain $\Theta^{0,k}_\bi \in L^2(\Omega_k)$ 
and the corresponding duality conditions for any $k, k' \in \cK$, 
\begin{equation}
	\sprod{\Theta^{0,k}_\bi}{\Lambda^{0,k'}_\bj} = \delta_{k,k'}\delta_{\bi, \bj}
    \quad \forall \bi \in \check\bcI^0,\ \bj \in \bcI^0
\end{equation}
from \eqref{eq:duality_Theta2_hat}. Then from Lemma~\ref{lem:duality_Theta1_hat},
\begin{align}
    &\sprod{\bTheta^{1,k}_{d,\bi}}{\bLambda^{1,k'}_{\tilde d,\bj}} 
    = \delta_{k,k'}\delta_{d,\tilde d}\chi_{i_d \geq j_d} \delta_{i_{d'}, j_{d'}}
	\quad \forall (d,\bi) \in \check\bcI^1, (\tilde d,\bj)  \in \bcI^1
    \label{eq:duality_Theta1}
	\\ &\bTheta^{1,k}_{1,(0,i)}, \bTheta^{1,k}_{2,(i,0)} \perp V^1_\pw \quad \forall i \in \{0, ..., n\},
    \label{eq:orthogonality_Theta1}
\end{align}
and using \eqref{eq:DivTheta1Hat}
\begin{equation}\label{eq:DivTheta1}
\bTheta^{1,k}_{d, \bi} \in H(\Div;\Omega_k),
\quad \text{ with } \quad 
-\Div \bTheta^{1,k}_{d, \bi} = \Theta^{0,k}_{\bi} \quad\text{in }\Omega_k.
\end{equation}
For $\Theta^{2,k}_\bi$, we obtain from Lemma~\ref{lem:duality_theta0_hat}
\begin{align}
    &\sprod{\Theta^{2,k}_\bi}{\Lambda^{2,k'}_{\bj}} 
    = \delta_{k,k'}\chi_{i_1 \geq j_1} \chi_{i_2 \geq j_2}
    \quad \forall \bi \in \check\bcI^2, \bj \in \bcI^2
    \label{eq:duality_Theta2}
    \\ &\Theta^{2,k}_{(0,i)}, \Theta^{2,k}_{(i,0)} \perp V^2_\pw \quad \forall i \in \{0,...,n\}.
    \label{eq:orthogonality_Theta0}
\end{align}
The commuting property of the pushforward \eqref{eq:comm_pushforward_dual01}
gives $\Theta^{2,k}_\bi \in H^1(\Omega_k)$ and
\eqref{eq:bcurl-theta-2-hat}
implies
\begin{equation} \label{eq:bcurl-gamma-k}
    \bcurl^k \Theta^{2,k}_\bi 
    = \bTheta^{1,k}_{2, \bi} - \bTheta^{1,k}_{1, \bi}
	\quad \forall \bi \in \check\bcI^2
\end{equation}
where $\bcurl^k$ is the $\bcurl$ on $\Omega_k$ and extended by zero.

By defining $T^{\ell}_k \coloneqq \tcF_k^{\ell} \hat T^\ell (\cF_k^\ell)^{-1}$, we obtain the analogous 
duality relation as \eqref{eq:duality_T1} and \eqref{eq:duality_T2},
\begin{equation}\label{eq:duality_Tk}
    \sprod{T^\ell_k \Lambda^{\ell,k}_\bi}{\Lambda^{\ell,k}_\bj} = \delta_{\bi,\bj}
    \quad \forall \bi,\bj \in \bcI^\ell,
\end{equation}
and a non-commuting diagram similar to \eqref{eq:commuting_diagram_duality}
\[
  \begin{tikzcd}
    V^0_k \arrow{r}{\nabla} \arrow[<->]{d}{T^0_k}
    & V^1_k \arrow{r}{\curl}  \arrow{d}{T^1_k}
    & V^2_k \arrow{d}{T^2_k}
    \\
    \tilde V^{0}_k
    & \arrow[swap]{l}{\Div} \tilde V^{1,\mathrm{ext}}_k 
    & \arrow[swap]{l}{\bcurl} \tilde V^{2,\mathrm{ext}}_k
  \end{tikzcd}
\]
Thus, for $\ell \in \{1,2\}$, $\tilde V^{\ell,\mathrm{ext}}_k$ is an extended dual space to $V^\ell_k$,
while $\tilde V^{0}_k$ is exactly dual to $V^0_k$.

%% file: sections/differential_operators.tex
\section{Differential operators on patches and interfaces}
\label{sec:differential_operators}

For the construction of the projection operators $\Pi^\ell$, we will need patchwise or broken differential 
operators which will be defined in this section. We start by
presenting local reparametrizations around edges and vertices 
that are useful for the definition of some local differential operators
in Section~\ref{sec:multipatch_differential_operators}
and other constructions later.
We then move on to introduce special differential operators inside patches and on the neighborhood of an
edge.

\subsection{Edge- and vertex-based parametrizations}
\label{sec:reparametrizations}


For an edge $e\in\cE$ we collect the indices of patches adjacent to the edge in
\begin{equation}
\cK(e) = \{k \in \cK: e \subset \partial \Omega_k\},
\end{equation}
and define the associated domain by
\begin{equation} \label{Omega_e}
	\Omega(e) \coloneqq \Int\Big(\cup_{k \in \cK(e)} \overline{\Omega_k}\Big).
\end{equation}
By geometric conformity of the multipatch decomposition, $\cK(e)$ contains two patches 
for an interior edge
and a single patch for a boundary edge ($e\subset\partial\Omega$). 
For any interior edge $e$, we thus have patch indices $k_+(e)$ and $k_-(e)$ so that
$\cK(e) = \{k_+(e), k_-(e)\}$ and we will sometimes leave out $e$ if the
referenced edge is clear from the context.
In the
boundary case, we set $k_-(e)$ as the unique patch index in $\cK(e)$ and $k_+(e)$ does not
exist.

$\cK(\bfv)$ is the index set of patches attached to the vertex $\bfv \in \cV$, 
defined at \eqref{eq:index_set_vertex}.
We introduce the vertex domain as the union of these contiguous patches,
\begin{equation} \label{Omega_v}
	\Omega(\bfv) \coloneqq \Int\Big(\cup_{k \in \cK(\bfv)} \overline{\Omega_k}\Big).
\end{equation}
We further denote by $\cE(\bfv)$ the edges attached to $\bfv$, and vice versa by
\begin{equation*}
\cV(e) = \{\bfv \in \cV: e \in \cE(\bfv)\}
\end{equation*}
the vertices contiguous to an edge $e\in\cE$.

For any vertex $\bfv$ or edge $e$, we will use local reparametrizations of the
patches of $\Omega(\bfv)$ and $\Omega(e)$ which are given by rotations.
These can be applied without changing the spaces thanks to the following proposition.

\begin{restatable}[Rotational invariance of the spaces]{proposition}{InvarianceSpaces} 
\label{prop:invariance_spaces}
	Define
	$$
	R: (x_1, x_2) \mapsto (1 - x_2, x_1)
	$$
	which rotates the unit square $[0,1]^2$ by 90 degrees in counter-clockwise
	direction. 
	Then for $\ell \in  \{0, 1, 2\}$,
    \begin{equation}\label{eq:invariance_spaces}
	    \cF^\ell_{F_k \circ R} \hat V^{\ell} = \cF^\ell_{F_k} \hat V^{\ell} = V^\ell_k
		\quad \forall k \in \cK.
	\end{equation}
    In other words, the patch-local spaces are invariant under 
    this type of reparametrization. Hence, they are invariant under any rotation that maps
	the unit square to itself.
\end{restatable}
\begin{proof}
    See Appendix~\ref{sec:hom}.
\end{proof}

\begin{figure}
	\begin{center}
		\resizebox{!}{0.4\textwidth}{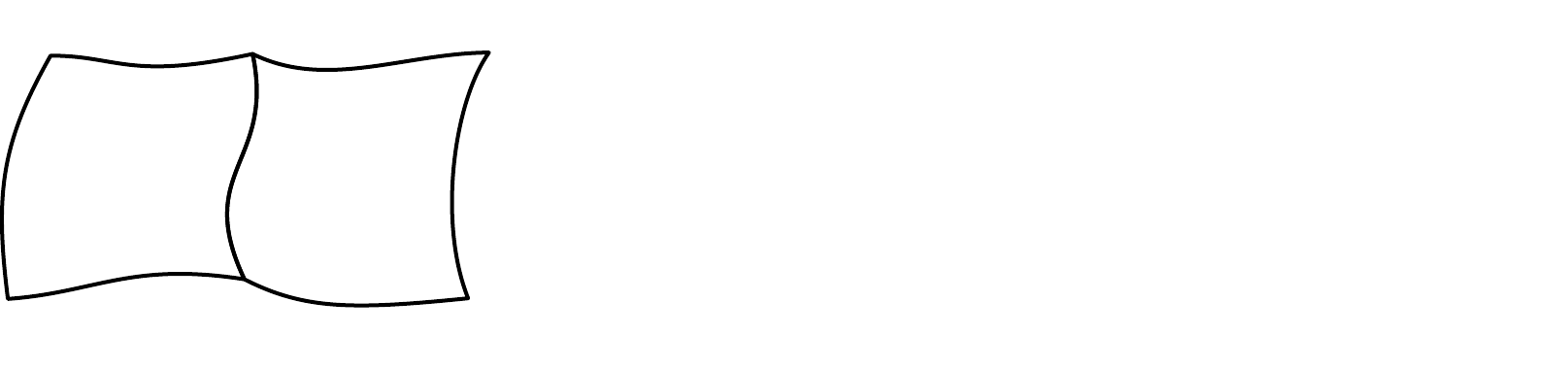}
	\end{center} 

	\caption{
        Example of an edge-based domain $\Omega(e)$ consisting of two patches, for an interior edge (left) and a boundary edge (right).
    }
	\label{fig:sketch_omega_e}

\end{figure}

For an interior edge $e$, 
we use a parametrization of the adjacent patches $\Omega_k$, 
$k \in \cK(e) = \{ k_-(e), k_+(e) \}$, that corresponds to the frames represented in 
Figure~\ref{fig:sketch_omega_e}.
We call this parametrization edge-based. 
In order to simplify notation in an edge-based context, we will often refer to objects 
on patch $k_-$ just with a $-$ and the same for $k_+$. For example, we might refer 
to $\Omega_{k_+}$ as $\Omega_+$ or $F_{k_-}$ as $F_-$.

\begin{figure}
	\begin{center}
		\resizebox{!}{0.4\textwidth}{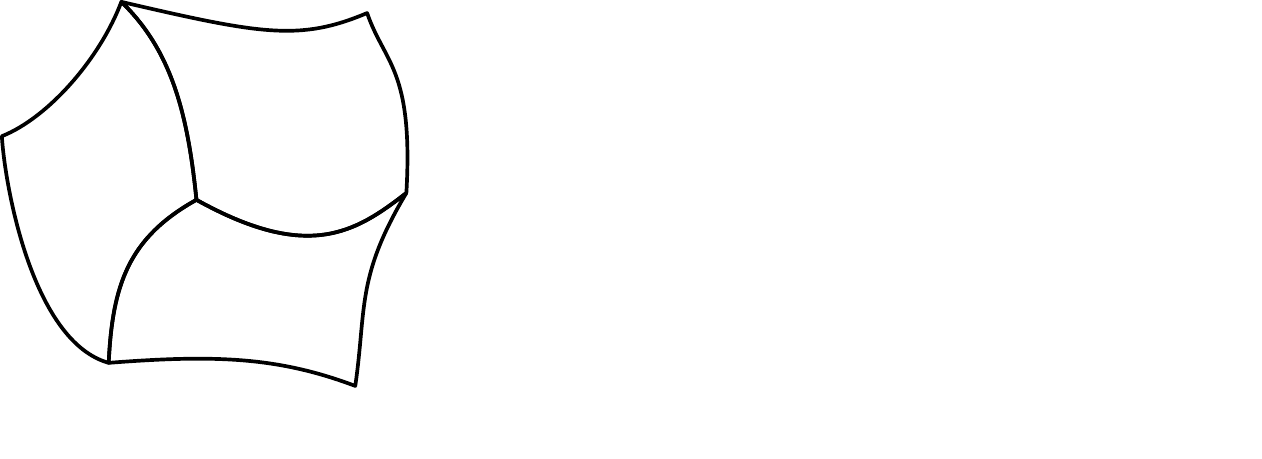}
	\end{center} 

	\caption{
        Example of a vertex-based domain $\Omega(\bfv)$ consisting of three patches, for an inner vertex (left) and a boundary vertex (right).
    }
	\label{fig:sketch_omega_v}

\end{figure}

\begin{figure}
	\begin{center}
		\resizebox{!}{0.35\textwidth}{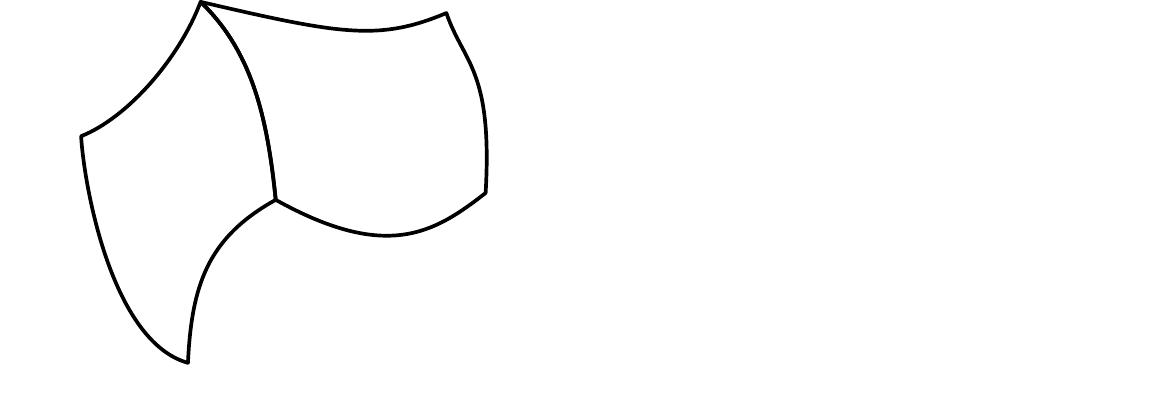}
	\end{center} 

	\caption{
        Alignment and relative agreement of the edge and vertex-based parametrizations: 
        in the aligned case (left), the edge and vertex-based parametrizations of the patches $k_\pm(e)$ are the same, 
        in the unaligned case (right), they differ by a rotation.
        The \textit{relative agreement} between the two parametrizations is captured by the coefficient $\sigma^{e,\bfv}$:
        in the aligned case it is set to $-1$ if $k_0(\bfv) = k_-(e)$ and 0 otherwise. In the unaligned case (right) it is  
        set to $1$ if $k_0(\bfv) = k_+(e)$ and 0 otherwise.
    }
	\label{fig:sketch_sigma_ev}

\end{figure}

For a vertex $\bfv$, we use a parametrization of the adjacent patches $\Omega_k$, $k \in \cK(\bfv)$,
corresponding to the frames represented in Figure~\ref{fig:sketch_omega_v},
and we number these patches counterclockwise around the vertex,
$k = k_r(\bfv)$, $r \in \ZZ_{K}$ with $K = K(\bfv)$ the cardinality of $\cK(\bfv)$.

The choice of the first patch $k_0(\bfv)$ is arbitrary if $\bfv$ is an inner vertex. 
If $\bfv$ is on the boundary, then $k_0(\bfv)$ is the first patch that is entered from the outside 
of $\Omega$ when going around the vertex counterclockwise 
(cf. Figure~\ref{fig:sketch_omega_v}). This parametrization will be called vertex-based.
In the vertex-context we will also use a simplified notation where we might refer 
to an object related to patch $k_r$ simply by its local index $r$. For example,
we might denote $\Omega_{k_r}$ as $\Omega_r$ or $F_{k_r}$ as $F_r$.

Given a vertex $\bfv$ and an edge $e$ with $\bfv \in \cV(e)$, we then say that their respective parametrizations are \textit{aligned} if $\bfv$ is the starting vertex of the edge with respect to its edge-based orientation, otherwise, we say that they are \textit{unaligned}: see Figure~\ref{fig:sketch_sigma_ev} for an illustration.
In the sequel we will use indices $i = 0, \dots, n$ for numbering basis functions that do not vanish
on a given edge:
the edge index associated with a vertex $\bfv$ of that edge is then 
\begin{equation}
    \label{eq:edge-vertex-index}
    i^e(\bfv) = \begin{cases}
        0 & \text{if the parametrizations are aligned,} \\
        n & \text{if the parametrizations are unaligned.}
    \end{cases}
\end{equation}
We further encode the relative agreement of the parametrizations of interior edges $e$ in a coefficient $\sigma^{e,\bfv} \in \{-1, 0, 1\}$ defined as
\begin{equation} \label{eq:sigma-edge-vertex}
    \sigma^{e,\bfv} =
    \begin{cases}
        -1 & \text{if $k_0(\bfv) = k_-(e)$ and the parametrizations are aligned,} \\
        +1 & \text{if $k_0(\bfv) = k_+(e)$ and the parametrizations are unaligned,} \\
        0 & \text{otherwise.}
    \end{cases}
\end{equation}
On boundary edges we set
$\sigma^{e,\bfv} = 0$.

Since all the mappings $F_k$ preserve the logical orientation ($\det DF_k > 0$), we observe that each of these local parametrizations 
can be obtained by rotating the original mappings as $F_k \circ R^m$ for $m\in \{0,1,2,3\}$.
Hence, $F_k$ may refer to different mappings in different contexts (up to
reparametrization by rotations).
We will specify throughout the paper what parametrization we are using, which fixes the mappings.
With this we will also imply, that patch-related objects are defined using the specified
parametrization. 
For example, when we have stated that we use the
vertex-based parametrization around a vertex $\bfv$, we imply that the basis function
$\Lambda^{0,k_0}_\bi$ is defined using the mapping of the vertex-based parametrization.

\subsection{Broken differential operators}
\label{sec:multipatch_differential_operators}

Using pushforwards and pullbacks we next introduce patchwise gradient operators.
For each $k \in \cK$ and $d \in \{1,2\}$ we define the single-patch directional gradients by
\begin{equation} \label{nabla_kd}
	\nabla^k_d : H^1(\Omega_k) \to L^2(\Omega_k)^2, 
	\qquad \phi \mapsto \cF^1_k \big( \be_d \hat \partial_d (\cF^0_k)^{-1}\phi \big).
\end{equation}
On $\Omega_k$ the local gradient decomposes as $\nabla^k = \nabla^k_1 + \nabla^k_2$.
As with $\cF^1_k$, each single-patch gradient is extended by zero outside its patch. The
patchwise (broken) gradient is defined by
\begin{equation} \label{nabla_pw}
	\nabla_\pw : \Big(\bigoplus_{k \in \cK} H^1(\Omega_k) \Big) \to L^2(\Omega)^2, 
	\qquad \phi \mapsto 
	\sum_{k \in \cK} \nabla^k (\phi|_{\Omega_k}).
\end{equation}
Note that $\nabla^k$ maps $V^0_k$ to $V^1_k$ for $k \in \cK$, hence $\nabla_\pw$ maps $V^0_\pw$ to $V^1_\pw$,
and on $H^1(\Omega)$ it
coincides with the standard gradient $\nabla$.

We likewise define the patchwise curl operator by
\begin{equation}
	\curl_\pw :  
	\Big(\bigoplus_{k \in \cK} H(\curl;\Omega_k) \Big) \to L^2(\Omega), 
	\quad \bu \mapsto \sum_{k \in \cK} \curl^k (\bu|_{\Omega_k})
\end{equation}
where $\curl^k$ is the patch-local $\curl$, extended by zero outside $\Omega_k$. The operator
maps $V^1_\pw$ into $V^2_\pw$, and on $H(\curl;\Omega)$ it coincides with the
usual curl operator.

We obtain a first ``broken'' de Rham sequence on $\Omega$ 
\begin{equation} \label{dR_pw}
	V^{0}_\pw
	~ \xrightarrow{ ~ \nabla_\pw ~ }  ~
	V^{1}_\pw 
	~ \xrightarrow{ ~ \curl_\pw ~ }  ~
	V^{2}_\pw
\end{equation}
Of course, the broken sequence \eqref{dR_pw} is not a good discretization of the continuous one \eqref{dR}, 
since any patchwise constant function has vanishing patchwise derivatives. 

To design our commuting projection on $V^2_\cc$, we will need a
broken second order (mixed) derivative operator:
\begin{equation} \label{D2k}
	D^{2,k} \coloneqq \cF_k^2 \hat \partial_1 \hat \partial_2 (\cF_k^0)^{-1}
	: \quad V^0_k \to V^2_k
	, \qquad k \in \cK.
\end{equation}
Just like the patchwise gradient $\nabla^k$, 
it is implicitly extended by zero outside of its patch.

We have the relation for $\psi_1, \psi_2 \in V^0_k$
\begin{equation} \label{curl-D2k}
	\curl^k( \sum_{d \in \{1, 2\}} \nabla^k_d \psi_d) = D^{2, k} (\psi_2 - \psi_1).
\end{equation}

\begin{lemma}\label{lem:DerivativeSumBasisFunctions}
    For $d=1,2$, we have
    \begin{equation}\label{eq:DerivativeSumBasisFunctionsLogical}
        \hat\partial_d \sum_{i_d=0}^n \hat\Lambda^0_\bi = 0.
    \end{equation}
    Which implies in particular for any $k\in \cK$
    \begin{equation}\label{eq:DerivativeSumBasisFunctions}
        \nabla^k_d \sum_{i_d=0}^n \Lambda^{0,k}_\bi = 0
        \quad \text{and} \quad
        D^{2,k}\sum_{i_d=0}^n \Lambda^{0,k}_\bi = 0.
    \end{equation}
\end{lemma}
\begin{proof}
    We set $d' = 3-d$ and use the partition of unity property of the $\lambda^0_i$ 
    \eqref{eq:lambda_pu}
    \begin{equation}
        \sum_{i_d=0}^n \hat\Lambda^0_\bi (\hat\bx)
        = \sum_{i_d=0}^n \lambda^0_{i_d}(\hat x_d) \lambda^0_{i_{d'}}(\hat x_{d'})
        = \lambda^0_{i_{d'}}(\hat x_{d'})
    \end{equation}
    which proves \eqref{eq:DerivativeSumBasisFunctionsLogical}.
    If we plug in the definition of $\nabla^k_d$ from \eqref{nabla_kd} 
    and of $D^{2,k}$ from \eqref{D2k} and then 
    use $\cF_k^0\hat\Lambda^0_\bi = \Lambda^{0,k}_\bi$,
    \eqref{eq:DerivativeSumBasisFunctions} follows.
\end{proof}

For an edge $e\in \cE$ using the edge-based parametrization from Section~\ref{sec:reparametrizations}, we define broken gradients 
in the perpendicular and parallel directions as
\begin{equation}\label{eq:nabla_ed}
\begin{split}
	&\nabla^e_\perp: \Big(\bigoplus_{k \in \cK(e)} H^1(\Omega_k)\Big) \to L^2(\Omega(e))^2,
	\quad \phi \mapsto \nabla^+_1 \left(\phi|_{\Omega_+}\right) + \nabla^-_2 \left(\phi|_{\Omega_-}\right)
	\\ &\nabla^e_\parallel: \Big(\bigoplus_{k \in \cK(e)} H^1(\Omega_k)\Big) \to L^2(\Omega(e))^2,
	\quad \phi \mapsto \nabla^+_2 \left(\phi|_{\Omega_+}\right) + \nabla^-_1 \left(\phi|_{\Omega_-}\right).
\end{split}
\end{equation} 
These will be needed to define correction operators $\tPi^1_e$ at \eqref{eq:tPi1_e}.
Observe that these differential operators satisfy for any $\phi \in \bigoplus_{k \in \cK(e)} H^1(\Omega_k)$
\begin{equation} \label{eq:sum_nabla_ked}
	\nabla^e_\parallel \phi + \nabla^e_\perp \phi
	= \sum_{k \in \cK(e)} \nabla^k \left(\phi|_{\Omega_k}\right) = \nabla_\pw \phi
	\quad 
	\text{ on } \quad \Omega(e).
\end{equation}
where we extended $\phi$ implicitly by zero for the last expression.

In order to build the correction operator $\tPi^2_e$ later in Section~\ref{sec:edge-corr-v2},
we introduce a patchwise second-order operator
associated with any edge $e \in \cE$  by combining the $D^{2,k}$ operators from \eqref{D2k}
on the adjacent patches as
\begin{equation}
D^{2,e} : \bigoplus_{k\in \cK(e)} V^0_k \to \bigoplus_{k\in \cK(e)} V^2_k, \quad \phi \mapsto
\begin{cases}
D^{2,-} \phi
\quad &\text{in}~ \Omega_{-},
\\ - D^{2,+} \phi 
\quad &\text{in}~ \Omega_{+}.
\end{cases}
\end{equation}
The negative sign on $\Omega_+$ allows us to have the following property.
\begin{lemma} \label{lem:D2e}
	Let $\psi_\parallel$, $\psi_\perp$ be functions in 
	$\bigoplus_{k\in \cK(e)} V^0_k$.
	We have
	\begin{equation*}
	\curl_\pw \Big(\sum_{d \in \{\parallel, \perp\}} \nabla^e_d \psi_d \Big)
	= D^{2,e} (\psi_\perp - \psi_\parallel).
	\end{equation*}
\end{lemma}
\begin{proof}
	This follows from a straightforward calculation using the edge-based parametrization.
\end{proof}

\begin{lemma}[Local inverse estimates]\label{lem:inverse_est_physical}
      For every $k\in\cK$, $\bi\in\bcI^0$, and $\phi_h\in V^0_k$,
      \begin{align}
          \norm{\nabla^k_d\phi_h}_{L^2(S^k_\bi)}
          &\le C h_k^{-1}
          \norm{\phi_h}_{L^2(S^k_\bi)},
          \qquad d\in\{1,2\},
          \label{eq:inverse_est_physical_gradient}
          \\
          \norm{D^{2,k}\phi_h}_{L^2(S^k_\bi)}
          &\le C h_k^{-2}
          \norm{\phi_h}_{L^2(S^k_\bi)}.
          \label{eq:inverse_est_physical_D2}
      \end{align}
      Consequently, the corresponding estimates hold patchwise for
      $\nabla_\pw$, $\nabla^e_\parallel$, $\nabla^e_\perp$, and $D^{2,e}$.
  \end{lemma}

  \begin{proof}
      Set
      \[
          \hat\phi_h\coloneqq(\cF^0_k)^{-1}\phi_h.
      \]
      By applying the univariate inverse estimate
      \eqref{eq:inverse_est_new} in each tensor-product direction, we obtain
      \begin{align}
          \norm{\hat\partial_d\hat\phi_h}_{L^2(\hat S_\bi)}
          &\le C\hat h^{-1}
          \norm{\hat\phi_h}_{L^2(\hat S_\bi)},
          \qquad d\in\{1,2\},
          \label{eq:inverse_est_logical_gradient}
          \\
          \norm{\hat\partial_1\hat\partial_2\hat\phi_h}
                _{L^2(\hat S_\bi)}
          &\le C\hat h^{-2}
          \norm{\hat\phi_h}_{L^2(\hat S_\bi)}.
          \label{eq:inverse_est_logical_D2}
      \end{align}

      Using the definitions \eqref{nabla_kd} and \eqref{D2k}, together
      with the scaling relations \eqref{L2_scale_pushforward}, gives
      \begin{align*}
          \norm{\nabla^k_d\phi_h}_{L^2(S^k_\bi)}
          &\le C\hat h^{-1}
          \norm{\hat\phi_h}_{L^2(\hat S_\bi)}
          \le C h_k^{-1}
          \norm{\phi_h}_{L^2(S^k_\bi)}
      \end{align*}
      and
      \begin{align*}
          \norm{D^{2,k}\phi_h}_{L^2(S^k_\bi)}
          &\le C H_k^{-1}\hat h^{-2}
          \norm{\hat\phi_h}_{L^2(\hat S_\bi)}
          \le C h_k^{-2}
          \norm{\phi_h}_{L^2(S^k_\bi)}.
      \end{align*}

      The statements for the broken and edge-based operators follow
      patchwise from their definitions: on every adjacent patch,
      $\nabla^e_\parallel$ and $\nabla^e_\perp$ coincide with one of the
      directional operators $\nabla^k_d$, while $D^{2,e}$ coincides with
      $D^{2,k}$ up to a sign.
  \end{proof}

%% file: img/omega_e.pdf_tex
\begingroup%
  \makeatletter%
  \providecommand\color[2][]{%
    \errmessage{(Inkscape) Color is used for the text in Inkscape, but the package 'color.sty' is not loaded}%
    \renewcommand\color[2][]{}%
  }%
  \providecommand\transparent[1]{%
    \errmessage{(Inkscape) Transparency is used (non-zero) for the text in Inkscape, but the package 'transparent.sty' is not loaded}%
    \renewcommand\transparent[1]{}%
  }%
  \providecommand\rotatebox[2]{#2}%
  \newcommand*\fsize{\dimexpr\f@size pt\relax}%
  \newcommand*\lineheight[1]{\fontsize{\fsize}{#1\fsize}\selectfont}%
  \ifx\svgwidth\undefined%
    \setlength{\unitlength}{775.17281035bp}%
    \ifx\svgscale\undefined%
      \relax%
    \else%
      \setlength{\unitlength}{\unitlength * \real{\svgscale}}%
    \fi%
  \else%
    \setlength{\unitlength}{\svgwidth}%
  \fi%
  \global\let\svgwidth\undefined%
  \global\let\svgscale\undefined%
  \makeatother%
  \begin{picture}(1,0.23473798)%
    \lineheight{1}%
    \setlength\tabcolsep{0pt}%
    \put(0,0){\includegraphics[width=\unitlength,page=1]{omega_e.pdf}}%
    \put(0.14132232,0.01281959){\makebox(0,0)[lt]{\lineheight{1.25}\smash{\begin{tabular}[t]{l}\textbf{\LARGE $\Omega(e)$}\end{tabular}}}}%
    \put(0.06036955,0.13005075){\makebox(0,0)[lt]{\lineheight{1.25}\smash{\begin{tabular}[t]{l}\textbf{\Large $k_-$}\end{tabular}}}}%
    \put(0.22459555,0.12778624){\makebox(0,0)[lt]{\lineheight{1.25}\smash{\begin{tabular}[t]{l}\textbf{\Large $k_+$}\end{tabular}}}}%
    \put(0,0){\includegraphics[width=\unitlength,page=2]{omega_e.pdf}}%
    \put(0.11448904,0.10300518){\makebox(0,0)[lt]{\lineheight{1.25}\smash{\begin{tabular}[t]{l}\textbf{$1= \parallel$}\end{tabular}}}}%
    \put(0.07654953,0.06474884){\makebox(0,0)[lt]{\lineheight{1.25}\smash{\begin{tabular}[t]{l}\textbf{$2 = \perp$}\end{tabular}}}}%
    \put(0,0){\includegraphics[width=\unitlength,page=3]{omega_e.pdf}}%
    \put(0.15410762,0.09759036){\makebox(0,0)[lt]{\lineheight{1.25}\smash{\begin{tabular}[t]{l}\textbf{$2 = \parallel$}\end{tabular}}}}%
    \put(0.19313545,0.04949743){\makebox(0,0)[lt]{\lineheight{1.25}\smash{\begin{tabular}[t]{l}\textbf{$1 = \perp$}\end{tabular}}}}%
    \put(0,0){\includegraphics[width=\unitlength,page=4]{omega_e.pdf}}%
    \put(0.15985288,0.13149233){\makebox(0,0)[lt]{\lineheight{1.25}\smash{\begin{tabular}[t]{l}\textbf{\Large $e$}\end{tabular}}}}%
    \put(0.42272545,0.01883698){\makebox(0,0)[lt]{\lineheight{1.25}\smash{\begin{tabular}[t]{l}\textbf{\LARGE $\Omega(e)$}\end{tabular}}}}%
    \put(0,0){\includegraphics[width=\unitlength,page=5]{omega_e.pdf}}%
    \put(0.40585703,0.12521312){\makebox(0,0)[lt]{\lineheight{1.25}\smash{\begin{tabular}[t]{l}\textbf{\Large $k_-$}\end{tabular}}}}%
    \put(0,0){\includegraphics[width=\unitlength,page=6]{omega_e.pdf}}%
    \put(0.4599765,0.09816754){\makebox(0,0)[lt]{\lineheight{1.25}\smash{\begin{tabular}[t]{l}\textbf{$1= \parallel$}\end{tabular}}}}%
    \put(0.42203706,0.05991122){\makebox(0,0)[lt]{\lineheight{1.25}\smash{\begin{tabular}[t]{l}\textbf{$2 = \perp$}\end{tabular}}}}%
    \put(0,0){\includegraphics[width=\unitlength,page=7]{omega_e.pdf}}%
    \put(0.48913425,0.13100856){\makebox(0,0)[lt]{\lineheight{1.25}\smash{\begin{tabular}[t]{l}\textbf{\Large $e$}\end{tabular}}}}%
    \put(0,0){\includegraphics[width=\unitlength,page=8]{omega_e.pdf}}%
    \put(0.50871563,0.06191435){\makebox(0,0)[lt]{\lineheight{1.25}\smash{\begin{tabular}[t]{l}\textbf{\Large $\mathbb{R}^2 \setminus \Omega$}\end{tabular}}}}%
  \end{picture}%
\endgroup%

%% file: img/omega_v.pdf_tex
\begingroup%
  \makeatletter%
  \providecommand\color[2][]{%
    \errmessage{(Inkscape) Color is used for the text in Inkscape, but the package 'color.sty' is not loaded}%
    \renewcommand\color[2][]{}%
  }%
  \providecommand\transparent[1]{%
    \errmessage{(Inkscape) Transparency is used (non-zero) for the text in Inkscape, but the package 'transparent.sty' is not loaded}%
    \renewcommand\transparent[1]{}%
  }%
  \providecommand\rotatebox[2]{#2}%
  \newcommand*\fsize{\dimexpr\f@size pt\relax}%
  \newcommand*\lineheight[1]{\fontsize{\fsize}{#1\fsize}\selectfont}%
  \ifx\svgwidth\undefined%
    \setlength{\unitlength}{605.7012368bp}%
    \ifx\svgscale\undefined%
      \relax%
    \else%
      \setlength{\unitlength}{\unitlength * \real{\svgscale}}%
    \fi%
  \else%
    \setlength{\unitlength}{\svgwidth}%
  \fi%
  \global\let\svgwidth\undefined%
  \global\let\svgscale\undefined%
  \makeatother%
  \begin{picture}(1,0.3635061)%
    \lineheight{1}%
    \setlength\tabcolsep{0pt}%
    \put(0,0){\includegraphics[width=\unitlength,page=1]{omega_v.pdf}}%
    \put(0.15747467,0.039006){\makebox(0,0)[lt]{\lineheight{1.25}\smash{\begin{tabular}[t]{l}\textbf{{\LARGE $\Omega(\bfv)$}}\end{tabular}}}}%
    \put(0.59505659,0.00282826){\makebox(0,0)[lt]{\lineheight{1.25}\smash{\begin{tabular}[t]{l}\textbf{{\LARGE $\Omega(\bfv)$}}\end{tabular}}}}%
    \put(0.24057285,0.26536621){\makebox(0,0)[lt]{\lineheight{1.25}\smash{\begin{tabular}[t]{l}\textbf{\Large $k_0$}\end{tabular}}}}%
    \put(0.07506413,0.22551338){\makebox(0,0)[lt]{\lineheight{1.25}\smash{\begin{tabular}[t]{l}\textbf{\Large $k_1$}\end{tabular}}}}%
    \put(0.20055357,0.1271697){\makebox(0,0)[lt]{\lineheight{1.25}\smash{\begin{tabular}[t]{l}\textbf{\Large $k_2$}\end{tabular}}}}%
    \put(0,0){\includegraphics[width=\unitlength,page=2]{omega_v.pdf}}%
    \put(0.20419906,0.19431326){\makebox(0,0)[lt]{\lineheight{1.25}\smash{\begin{tabular}[t]{l}\textbf{$1$}\end{tabular}}}}%
    \put(0.16232671,0.26113637){\makebox(0,0)[lt]{\lineheight{1.25}\smash{\begin{tabular}[t]{l}\textbf{$2$}\end{tabular}}}}%
    \put(0.13477536,0.25739183){\makebox(0,0)[lt]{\lineheight{1.25}\smash{\begin{tabular}[t]{l}\textbf{$1$}\end{tabular}}}}%
    \put(0.10117067,0.17966365){\makebox(0,0)[lt]{\lineheight{1.25}\smash{\begin{tabular}[t]{l}\textbf{$2$}\end{tabular}}}}%
    \put(0.11453688,0.15607717){\makebox(0,0)[lt]{\lineheight{1.25}\smash{\begin{tabular}[t]{l}\textbf{$1$}\end{tabular}}}}%
    \put(0.19645983,0.16576443){\makebox(0,0)[lt]{\lineheight{1.25}\smash{\begin{tabular}[t]{l}\textbf{$2$}\end{tabular}}}}%
    \put(0,0){\includegraphics[width=\unitlength,page=3]{omega_v.pdf}}%
    \put(0.12455413,0.2113658){\makebox(0,0)[lt]{\lineheight{1.25}\smash{\begin{tabular}[t]{l}\textbf{\Large $\bfv$}\end{tabular}}}}%
    \put(0.13677235,0.31291135){\makebox(0,0)[lt]{\lineheight{1.25}\smash{\begin{tabular}[t]{l}\textbf{\Large $e_1$}\end{tabular}}}}%
    \put(0.06882315,0.12585901){\makebox(0,0)[lt]{\lineheight{1.25}\smash{\begin{tabular}[t]{l}\textbf{\Large $e_2$}\end{tabular}}}}%
    \put(0.24749925,0.18793456){\makebox(0,0)[lt]{\lineheight{1.25}\smash{\begin{tabular}[t]{l}\textbf{\Large $e_0$}\end{tabular}}}}%
    \put(0,0){\includegraphics[width=\unitlength,page=4]{omega_v.pdf}}%
    \put(0.70978561,0.26536621){\makebox(0,0)[lt]{\lineheight{1.25}\smash{\begin{tabular}[t]{l}\textbf{\Large $k_0$}\end{tabular}}}}%
    \put(0.5386011,0.23654969){\makebox(0,0)[lt]{\lineheight{1.25}\smash{\begin{tabular}[t]{l}\textbf{\Large $k_1$}\end{tabular}}}}%
    \put(0.54349841,0.09139375){\makebox(0,0)[lt]{\lineheight{1.25}\smash{\begin{tabular}[t]{l}\textbf{\Large $k_2$}\end{tabular}}}}%
    \put(0,0){\includegraphics[width=\unitlength,page=5]{omega_v.pdf}}%
    \put(0.67341175,0.19431326){\makebox(0,0)[lt]{\lineheight{1.25}\smash{\begin{tabular}[t]{l}\textbf{$1$}\end{tabular}}}}%
    \put(0.63153943,0.26050573){\makebox(0,0)[lt]{\lineheight{1.25}\smash{\begin{tabular}[t]{l}\textbf{$2$}\end{tabular}}}}%
    \put(0.60398808,0.25739183){\makebox(0,0)[lt]{\lineheight{1.25}\smash{\begin{tabular}[t]{l}\textbf{$1$}\end{tabular}}}}%
    \put(0.56691097,0.18902854){\makebox(0,0)[lt]{\lineheight{1.25}\smash{\begin{tabular}[t]{l}\textbf{$2$}\end{tabular}}}}%
    \put(0,0){\includegraphics[width=\unitlength,page=6]{omega_v.pdf}}%
    \put(0.63038452,0.18148232){\makebox(0,0)[lt]{\lineheight{1.25}\smash{\begin{tabular}[t]{l}\textbf{\Large $\bfv$}\end{tabular}}}}%
    \put(0.605985,0.31291135){\makebox(0,0)[lt]{\lineheight{1.25}\smash{\begin{tabular}[t]{l}\textbf{\Large $e_1$}\end{tabular}}}}%
    \put(0.51494696,0.17390655){\makebox(0,0)[lt]{\lineheight{1.25}\smash{\begin{tabular}[t]{l}\textbf{\Large $e_2$}\end{tabular}}}}%
    \put(0.7296428,0.19622655){\makebox(0,0)[lt]{\lineheight{1.25}\smash{\begin{tabular}[t]{l}\textbf{\Large $e_0$}\end{tabular}}}}%
    \put(0.59632941,0.10501361){\makebox(0,0)[lt]{\lineheight{1.25}\smash{\begin{tabular}[t]{l}\textbf{\Large $e_3$}\end{tabular}}}}%
    \put(0,0){\includegraphics[width=\unitlength,page=7]{omega_v.pdf}}%
    \put(0.70328193,0.11978289){\makebox(0,0)[lt]{\lineheight{1.25}\smash{\begin{tabular}[t]{l}\textbf{\Large $\mathbb{R}^2 \setminus \Omega$}\end{tabular}}}}%
    \put(0,0){\includegraphics[width=\unitlength,page=8]{omega_v.pdf}}%
    \put(0.60242299,0.13762602){\makebox(0,0)[lt]{\lineheight{1.25}\smash{\begin{tabular}[t]{l}\textbf{$2$}\end{tabular}}}}%
    \put(0.56142559,0.16396521){\makebox(0,0)[lt]{\lineheight{1.25}\smash{\begin{tabular}[t]{l}\textbf{$1$}\end{tabular}}}}%
  \end{picture}%
\endgroup%

%% file: img/sigma_ev.pdf_tex
\begingroup%
  \makeatletter%
  \providecommand\color[2][]{%
    \errmessage{(Inkscape) Color is used for the text in Inkscape, but the package 'color.sty' is not loaded}%
    \renewcommand\color[2][]{}%
  }%
  \providecommand\transparent[1]{%
    \errmessage{(Inkscape) Transparency is used (non-zero) for the text in Inkscape, but the package 'transparent.sty' is not loaded}%
    \renewcommand\transparent[1]{}%
  }%
  \providecommand\rotatebox[2]{#2}%
  \newcommand*\fsize{\dimexpr\f@size pt\relax}%
  \newcommand*\lineheight[1]{\fontsize{\fsize}{#1\fsize}\selectfont}%
  \ifx\svgwidth\undefined%
    \setlength{\unitlength}{551.73283615bp}%
    \ifx\svgscale\undefined%
      \relax%
    \else%
      \setlength{\unitlength}{\unitlength * \real{\svgscale}}%
    \fi%
  \else%
    \setlength{\unitlength}{\svgwidth}%
  \fi%
  \global\let\svgwidth\undefined%
  \global\let\svgscale\undefined%
  \makeatother%
  \begin{picture}(1,0.36272489)%
    \lineheight{1}%
    \setlength\tabcolsep{0pt}%
    \put(0,0){\includegraphics[width=\unitlength,page=1]{sigma_ev.pdf}}%
    \put(0.2564482,0.00355329){\makebox(0,0)[t]{\lineheight{1.25}\smash{\begin{tabular}[t]{c}{\Large aligned orientation ($i^{e}(\bfv)=0$)}\end{tabular}}}}%
    \put(0.1170176,0.23061163){\makebox(0,0)[lt]{\lineheight{1.25}\smash{\begin{tabular}[t]{l}\textbf{\Large $k_-(e)$}\end{tabular}}}}%
    \put(0.2896423,0.2573861){\makebox(0,0)[lt]{\lineheight{1.25}\smash{\begin{tabular}[t]{l}\textbf{\Large $k_+(e)$}\end{tabular}}}}%
    \put(0,0){\includegraphics[width=\unitlength,page=2]{sigma_ev.pdf}}%
    \put(0.23989088,0.14574265){\makebox(0,0)[lt]{\lineheight{1.25}\smash{\begin{tabular}[t]{l}\textbf{\Large $\bfv$}\end{tabular}}}}%
    \put(0.21910452,0.30718116){\makebox(0,0)[lt]{\lineheight{1.25}\smash{\begin{tabular}[t]{l}\textbf{\Large $e$}\end{tabular}}}}%
    \put(0,0){\includegraphics[width=\unitlength,page=3]{sigma_ev.pdf}}%
    \put(0.78783379,0.0035333){\makebox(0,0)[t]{\lineheight{1.25}\smash{\begin{tabular}[t]{c}{\Large unaligned orientation ($i^{e}(\bfv)=n$)}\end{tabular}}}}%
    \put(0.64840337,0.23059168){\makebox(0,0)[lt]{\lineheight{1.25}\smash{\begin{tabular}[t]{l}\textbf{\Large $k_+(e)$}\end{tabular}}}}%
    \put(0.82102817,0.25736614){\makebox(0,0)[lt]{\lineheight{1.25}\smash{\begin{tabular}[t]{l}\textbf{\Large $k_-(e)$}\end{tabular}}}}%
    \put(0,0){\includegraphics[width=\unitlength,page=4]{sigma_ev.pdf}}%
    \put(0.77127648,0.14572269){\makebox(0,0)[lt]{\lineheight{1.25}\smash{\begin{tabular}[t]{l}\textbf{\Large $\bfv$}\end{tabular}}}}%
    \put(0.75049012,0.30716121){\makebox(0,0)[lt]{\lineheight{1.25}\smash{\begin{tabular}[t]{l}\textbf{\Large $e$}\end{tabular}}}}%
    \put(0,0){\includegraphics[width=\unitlength,page=5]{sigma_ev.pdf}}%
    \put(0.10741959,0.17276194){\makebox(0,0)[lt]{\lineheight{1.25}\smash{\begin{tabular}[t]{l}\textbf{\Large $=k_0(\bfv)$?}\end{tabular}}}}%
    \put(0.6375352,0.17276194){\makebox(0,0)[lt]{\lineheight{1.25}\smash{\begin{tabular}[t]{l}\textbf{\Large $=k_0(\bfv)$?}\end{tabular}}}}%
  \end{picture}%
\endgroup%

%% file: sections/conforming.tex
\section{Conforming multipatch spaces}
\label{sec:conforming}
In this section, we specify a basis for the conforming first space $V^0_\cc$ and construct
local projection operators on the broken and conforming spaces that will be
used to build the commuting projections.

\subsection{Conforming constraints on patch interfaces}
\label{sec:conformity_constraints}

A better discretization than given by the broken de Rham sequence \eqref{dR_pw} is obtained by 
the spaces $V^\ell_\cc$ defined at \eqref{eq:Vh},
\begin{equation}
	V^{\ell}_\cc 
    = V^{\ell}_\pw \cap V^\ell
    = \{ v \in V^\ell : v|_{\Omega_k} \in V^{\ell}_k  \text{ for } k \in \cK\},
\end{equation}
that is,
\begin{equation*}
	V^0_\cc = V^{0}_\pw \cap H^1(\Omega),
	\qquad 
	V^1_\cc = V^{1}_\pw \cap H(\curl;\Omega),
	\qquad 
	V^2_\cc = V^{2}_\pw \cap L^2(\Omega) = V^2_\pw .
\end{equation*}
This yields a discrete de Rham sequence with the usual differential operators
\begin{equation} \label{dR_h}
V^{0}_\cc
~ \xrightarrow{ ~ \nabla ~ }  ~
V^{1}_\cc 
~ \xrightarrow{ ~ \curl ~ }  ~
V^{2}_\cc.
\end{equation}
Note that \eqref{dR_h} is a subcomplex of both the continuous complex
\eqref{dR} and the broken one \eqref{dR_pw}, because on $V^\ell_\cc$ the
patchwise differential operators agree with the classical ones.

Since each local $V^0_k$ is composed of continuous functions, and each local $V^1_k$ is
contained in $H(\curl;\Omega_k)$ with tangential traces in $L^\infty(\partial\Omega_k)$, conformity
reduces to constraints on the traces at patch interfaces. Concretely,
$\phi\in V^0_\pw$ belongs to $H^1(\Omega)$ (hence to $V^0_\cc$) if and only if
\begin{equation} \label{eq:V0_confcond}
	\phi|_{\Omega_-} = \phi|_{\Omega_+}
	\qquad \text{ on every interior edge } e = \partial \Omega_- \cap \partial \Omega_+.
\end{equation}
This interface conditions can be expressed on pullback fields. Using the
edge-based parametrization, \eqref{eq:V0_confcond} is simply equivalent to
\begin{equation}\label{eq:constraint_H1_logical}
	\hat \phi^+ (0,t) = \hat \phi^- (t,0) \quad \forall t \in [0,1].
\end{equation}

In order to specify the $H(\curl)$-conformity constraint,
we define $\btau_e$ as the unit tangent vector of $\Omega_-$ on $e$. We follow the convention
that the unit tangent vector points in counter-clockwise direction, so $\btau_e$ 
follows the parametrization of the edge given by the edge-based parametrization.
We then obtain the condition, that 
$\bu\in V^1_\pw$ lies in $H(\curl;\Omega)$ (hence in $V^1_\cc$) if and only if
\begin{equation} \label{eq:V1_confcond}
	\btau_e \cdot \bu|_{\Omega_-} = \btau_e \cdot \bu|_{\Omega_+}.
\end{equation}
Expressed on the pullback fields in an edge-based parametrization, this reads
\begin{equation}\label{eq:conformity_Hcurl_e}
	\hat u^+_{2}(0,t) = \hat u^-_{1}(t,0) \quad \text{for a.e. } t \in (0,1)
\end{equation}
There is no interface condition for $V^2_\cc$, since
by definition $V^2_\cc=V^2_\pw$.

For the edge tangent vector $\btau_e$ we observe that for any $\phi \in V^0_\pw$
\begin{equation}\label{eq:btau_orthogonal_nabla_perp}
	\btau_{e} \cdot \nabla^e_\perp \phi = 0 \qquad \text{ on } \text{int}(e)
\end{equation}
as well as for edges $e' \subset \partial\Omega(e)$ adjacent to $e$,
\begin{equation}\label{eq:btau_orthogonal_nabla_parallel}
	\btau_{e} \cdot \nabla^{e'}_\parallel \phi = 0 \qquad \text{ on } \text{int}(e).
\end{equation}
Both of these claims can be proven using the edge-based parametrization with the
transformation of the trace given at \eqref{eq:transform_trace_tangential_edge}.
Note that $\bn_k \times \bu = \btau_k \cdot \bu$ on $\partial \Omega_k$ where $\bn_k$ is the unit
normal of $\Omega_k$ and $\btau_k$ its unit tangent vector field.

We will construct $H(\Div)$-conforming fields on $\Omega(e)$ for any 
edge $e$ and on $\Omega(\bfv)$ for any vertex $\bfv$.
For $\bv \in \bigoplus_{k\in\cK(e)} H(\Div;\Omega_k)$, 
it is known that the normal trace $\bv|_{\Omega_k} \cdot \bn_k \in H^{-1/2}(\partial\Omega_k)$
for $k \in \cK(e)$ 
and that $\bv \in H(\Div;\Omega(e))$ if and only if
\begin{equation}\label{eq:conf_Hdiv}
	\sprod{\bn_+ \cdot \bv|_{\Omega_+}}{\phi} 
	= - \sprod{\bn_- \cdot \bv|_{\Omega_-}}{\phi} \quad \forall \phi \in C^\infty_0(\Omega(e)).
\end{equation}

We will construct $H(\Div)$-conforming fields on $\Omega(e)$ of the form
\begin{equation}
\bv_h = \sum_{k\in \cK(e)}\sum_{(d,\bi) \in \check\bcI^1} v^k_{d,\bi} \bTheta^{1,k}_{d,\bi}
\end{equation}
with $v^k_{d,\bi} \in \RR$ for any 
interior edge $e$. In this case, we know from \eqref{eq:flux_Theta1_hat}
that $\hat \bn \cdot \hat\bv_h^k$ is a function in $L^2(\partial\hat\Omega)$
and the edge-based parametrization gives us now a very simple way to formulate the
conformity condition \eqref{eq:conf_Hdiv} on the pullback fields. 
From \eqref{eq:transform_trace_normal_edge}, we obtain for any $\phi \in C^\infty_0(\Omega(e))$
\begin{equation}
\sprod{\bn_+ \cdot \bv_h|_{\Omega_+}}{\phi}_{\partial \Omega_+}
= \sprod{\hat\bn \cdot \hat\bv_h^+}{\hat\phi^+}_{\partial \hat\Omega}
= \int_0^1 -\be_1 \cdot \hat\bv_h^+(0,t) \hat\phi^+(0,t) dt
\end{equation}
and
\begin{equation}
\sprod{\bn_- \cdot \bv_h|_{\Omega_-}}{\phi}_{\partial \Omega_-} 
= \sprod{\hat\bn \cdot \hat\bv_h^-}{\hat\phi^-}_{\partial \hat\Omega}
= \int_0^1 -\be_2 \cdot \hat\bv_h^-(t,0) \hat\phi^-(t,0) dt.
\end{equation}
Since $\hat\phi^+(0,t) = \hat\phi^-(t,0)$ due to $H^1$-conformity, 
\eqref{eq:conf_Hdiv} holds if and only if 
\begin{equation}\label{eq:conformity_Hdiv_Omega_e}
	\hat v^+_{h,1}(0,t) = -\hat v^-_{h,2}(t,0) \quad \forall t \in (0,1).
\end{equation}

Let us switch now to a vertex $\bfv$ and the corresponding vertex-based parametrization.
We remind of the short-hand notation
of using $r \in \ZZ_{K(\bfv)}$ instead of $k_r$, that was introduced in Section~\ref{sec:reparametrizations}.
We obtain analogously for 
\begin{equation}
	\bv_h = \sum_{k\in \cK(\bfv)}\sum_{(d,\bi) \in \check\bcI^1} v^k_{d,\bi} \bTheta^{1,k}_{d,\bi}
\end{equation}
that
\begin{equation}\label{eq:conformity_Hdiv_Omega_v}
	\bv_h \in H(\Div, \Omega(\bfv)) \quad \text{if and only if}
	\quad \hat v_{h,1}^r(0,t) = - \hat v_{h,2}^{r+1}(t,0) \quad \forall t \in (0,1), \; r\in \ZZ_{K(\bfv)},
\end{equation}
see Figure~\ref{fig:sketch_omega_v}. 
If $\bfv$ is a boundary vertex, then this is not required for 
$r=K(\bfv)-1$.

\subsection{Continuous basis functions}
\label{sec:conf_bf}

A basis for the space $V^0_\cc$,
which consists of the continuous functions in $V^0_\pw$,
can be obtained as a union of
\begin{itemize}
	\item patch-interior functions $\Lambda^{0,k}_\bi$ 
	which are zero outside a single patch $\Omega_k$,
	
	\item edge-local functions $\Lambda^{0,e}_i$ 
	which are zero outside an edge domain $\Omega(e)$,	
	
	\item vertex-local functions $\Lambda^{0,\bfv}$ 
	which are zero outside a vertex domain $\Omega(\bfv)$,	
\end{itemize}
see \eqref{Omega_e} and \eqref{Omega_v}.

\subsubsection{Patch-interior continuous functions.}

The patch-interior functions are the single-patch basis functions $\Lambda^{0,k}_\bi$ whose indices lie in
\begin{equation}\label{cIk0}
	\bcI^0_0 \coloneqq \{1,\dots, n-1\}^2.
\end{equation}
By the interpolation property \eqref{eq:interpolation_boundary} these functions vanish on the patch boundary, and we extend them continuously by zero outside $\Omega_k$ to define the global functions in $\Omega$.

\subsubsection{Edge-based continuous functions.}

For an edge $e \in \cE$,
we define an edge-based function that is continuous in $\Omega(e)$. 
We will use the edge-based parametrization to achieve this.

We introduce first the notation
\begin{equation}\label{eq:Lambda_ke}
	\Lambda^{0,k}_{e,i} = \Lambda^{0,k}_{\bi^k(e,i)} \quad \text{for } k\in\cK(e), 0\leq i \leq n,
\end{equation}
where we define the edge-based patch index
\begin{equation}
    \label{ike}
    \bi^k(e,i) = \begin{cases}
    (i,0)  &\text{ if } k = -
    \\
    (0,i)  &\text{ if } k = +.
\end{cases}
\end{equation}
The corresponding support is then denoted as
\begin{equation}\label{eq:support_edge_basis}
	\supp \Lambda^{0,k}_{e,i} \subset S^k_{e,i} \coloneqq S^k_{\bi^k(e,i)}.
\end{equation}

Then we define for interior edges $e$
\begin{equation}\label{eq:Lambda_e}
	\Lambda^{0,e}_i \coloneqq \Lambda^{0,+}_{e,i} + \Lambda^{0,-}_{e,i} = \Lambda^{0,+}_{(0,i)} + \Lambda^{0,-}_{(i,0)}.
\end{equation}
We have clearly that 
\begin{equation}
\hat\Lambda^{0,+}_{(0,i)}(0,t) = \lambda^0_i(t) = \hat\Lambda^{0,-}_{(i,0)}(t,0) \quad\text{for } t \in [0,1],
\end{equation}
and so $\Lambda^{0,e}_i \in H^1(\Omega(e))$ due to \eqref{eq:constraint_H1_logical}.
For $0 < i < n$, it further vanishes on 
$\partial \Omega(e)$, 
so it is actually continuous on the whole domain $\Omega$.

If $e$ is a boundary edge, then $\Lambda^{0,e}_i = \Lambda^{0,-}_{e,i}$. $\Lambda^{0,e}_i \in H^1(\Omega(e))$
holds trivially, since there is no interface to consider,
and $\Lambda^{0,e}_i$ is continuous on $\Omega$ for $0 < i < n$ as well, since it vanishes
on $\partial \Omega(e) \setminus \partial \Omega$.

These continous basis functions are also locally supported
\begin{equation}\label{eq:def_Sei}
	\supp \Lambda^{0,e}_i \subset S^e_i \coloneqq \bigcup_{k \in \cK(e)} S^k_{\bi^k(e,i)},
\end{equation}
see Figure \ref{fig:Se_Sv}.

\subsubsection{Vertex-based continuous functions.}

We want to find a continuous function in $V^0_\pw$ at a vertex $\bfv \in \cV$.
Let us define $\bi^k(\bfv)$ for $k\in \cK(\bfv)$ 
as the unique index s.t. $\Lambda^{0,k}_{\bi^k(\bfv)} (\bfv) = 1$.
Due to the interpolation property \eqref{eq:interpolation_boundary}, this is indeed well-defined.
Using this index, we define now
\begin{equation}
	\Lambda^{0,k}_\bfv = \Lambda^{0,k}_{\bi^k(\bfv)} \quad\text{for } k\in\cK(\bfv)
\end{equation}
and its support
\begin{equation}\label{eq:support_vertex_basis}
	\supp \Lambda^{0,k}_\bfv \subset S^k_\bfv \coloneqq S^k_{\bi^k(\bfv)}
\end{equation}
and then the continuous function
\begin{equation}\label{eq:Lambda_v}
	\Lambda^{0,\bfv} \coloneqq \sum_{k\in \cK(\bfv)}\Lambda^{0,k}_\bfv.
\end{equation}

In order to show that this function is indeed continuous, we 
switch to the vertex-based parametrization. Then 
$\bi^k(\bfv) = \bm 0$ and we can write
\begin{equation}
	\Lambda^{0,\bfv} = \sum_{r\in\ZZ_K} \Lambda^{0,r}_\bfv = \sum_{r\in\ZZ_K} \Lambda^{0,r}_{\bm 0}
\end{equation}
Assume first, that $\bfv$ is an inner vertex. Since we have for any $r \in \ZZ_K$
\begin{equation}
	\hat\Lambda^{0,r}_{\bm 0}(0,t) = \lambda^0_0(t) = \hat\Lambda^{0,r+1}_{\bm 0}(t,0)
\end{equation}
the pushforward basis functions on two neighboring patches $k_r$ and $k_{r+1}$
share the same values on the edge $e_{r+1}$
(cf. Figure~\ref{fig:sketch_omega_v}) and $\Lambda^{0,\bfv}$ is continuous
in $\Omega(\bfv)$. Because $\hat \Lambda^{0,r}_{\bm 0}(\hbx)$ is zero if 
$\hat x_1 = 1$ or $\hat x_2 = 1$, $\Lambda^{0,r}_\bfv$ is zero on $\partial \Omega(\bfv)$ and 
so $\Lambda^{0,\bfv}$ is continuous in the whole domain $\Omega$.

If $\bfv$ is a boundary vertex, there is no edge between patches
$k_{K-1}$ and $k_0$. But because the argument above holds for the interior edges, 
and $\Lambda^{0,\bfv}$ vanishes on $\partial \Omega(\bfv) \cap \Omega$, the continuity
remains valid.

\begin{figure}
	\begin{center}
		\resizebox{!}{0.32\textwidth}{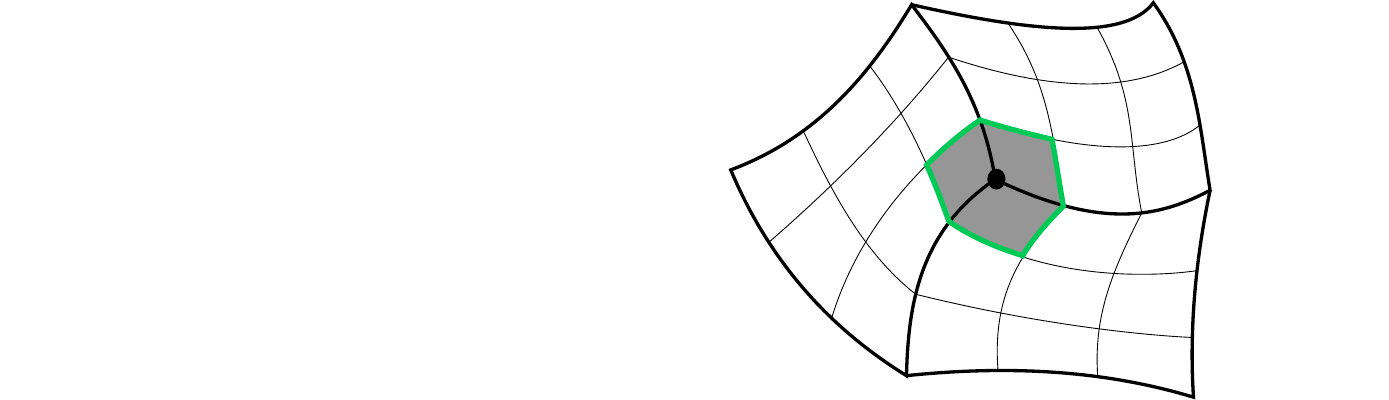}
	\end{center} 
    \caption{Sketch of the support $S^e_i$ of an edge-based conforming function $\Lambda^{0,e}_i$ (left) and 
	of $S^\bfv$ of the conforming vertex-based function $\Lambda^{0,\bfv}$ (right) in the case
	of piecewise linear splines. Both are marked with a green
	boundary. 
    }
	\label{fig:Se_Sv}
\end{figure}

The vertex functions also have local support
\begin{equation}\label{eq:def_Sv}
	\supp \Lambda^{0,\bfv} \subset S^\bfv \coloneqq \bigcup_{k\in \cK(\bfv)} S^k_{\bi^k(\bfv)},
\end{equation}
see Figure \ref{fig:Se_Sv}.

Let us also define a notation for the continuous functions on an edge $e$
that does not vanish on a given vertex $\bfv \in \cV(e)$. 
In order to do that, we switch to the edge-based parametrization and,
using the index $i^e(\bfv)$ defined in \eqref{eq:edge-vertex-index}, 
we set 
\begin{equation}
	\Lambda^{0,e}_\bfv := \Lambda^{0,e}_{i^e(\bfv)}.
\end{equation}
Observe that $i^e(\bfv)$ is the unique index s.t.
\begin{equation}
	\Lambda^{0,+}_{e,i^e(\bfv)}(\bfv) = \Lambda^{0,-}_{e,i^e(\bfv)}(\bfv) = 1.
\end{equation}

The resulting collection indeed forms a basis of $V^0_\cc$.
\begin{lemma}
The continuous functions defined above, namely
\begin{equation} \label{cont-basis}
	\{ \Lambda^{0,k}_{\bi} : k \in \cK,  \bi \in \bcI^0_0 \}
	\cup 		
	\{ \Lambda^{0,e}_{i} : e \in \cE,\; 0 < i < n \}
	\cup
	\{ \Lambda^{0,\bfv} : \bfv \in \cV \},
\end{equation}
form a basis for the conforming space $V^0_\cc = V^0_\pw \cap V^0$.
\end{lemma}
\begin{proof}
	The functions correspond to the equally named ones
	in the case of matching grids in \cite{cps_bounded_2025} where the proof can be found.
\end{proof}

\subsection{Multipatch support extensions}

In order to specify the local stability properties of operators used throughout this paper,
we need properly defined support extensions and local domains, possibly intersecting multiple
patches which we introduce now. These are the same as in \cite{cps_bounded_2025}.

\begin{figure}
	\begin{center}
		\resizebox{!}{0.32\textwidth}{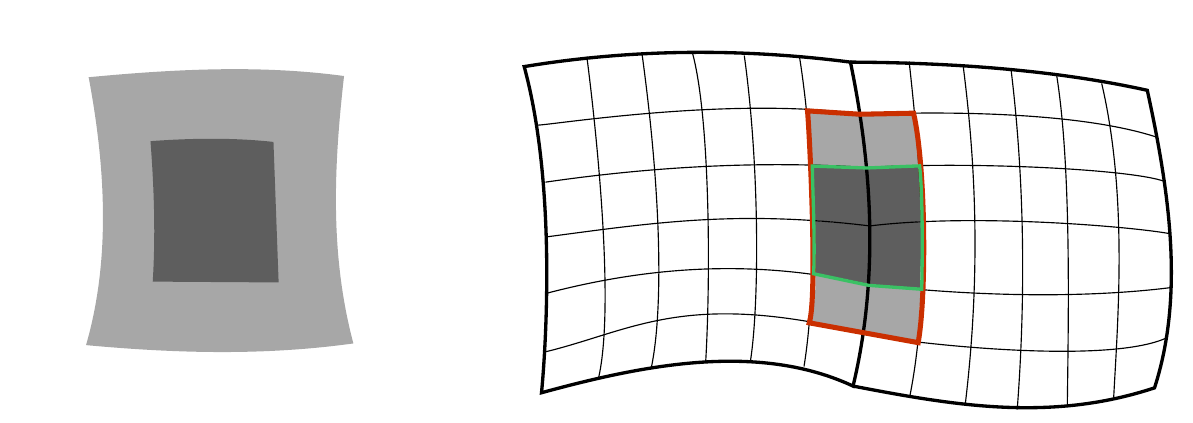}
	\end{center} 
    \caption{Single patch and edge support extension in the case of piecewise linear splines. 
	The supports $S^k_\bi$ (left) and $S^e_i$ (right) are marked with a green boundary.
	The single patch support extension $E_k(S^k_\bi)$ on the left and the edge support
	$E_e(S^e_i)$ on the right have a red boundary.
    }
	\label{fig:support_extensions}
\end{figure}

\begin{definition}  \label{def:support_extension}
	Define a single patch support extension for $k\in \cK$ and $\bi \in \bcI^0$ as 
	\begin{equation}\label{eq:extension_patch}
		E_k(S^k_\bi) = \bigcup \left\{S^k_\bj 
		\mid \bj \in \bcI^0 ~ \text{s.t. }S^k_\bj \cap S^k_\bi \neq \emptyset \right\},
	\end{equation}
	and also edge support extensions for $S^e_i$, $e\in \cE$, $i\in \{0,...,n\}$, defined at \eqref{eq:def_Sei},
	\begin{equation}\label{eq:extension_edge_def}
		E_e(S^e_i) = \bigcup \left\{S^e_j 
		\mid 0 \leq j \leq n \text{ s.t. } S^e_j \cap S^e_i \neq \emptyset \right\}.
	\end{equation}
	
\end{definition}
Let us further investigate the form of these extensions. To do that, introduce the short-hand notation
\begin{equation}\label{eq:def_relation_sim_2D}
	\bi \sim \bj \quad \Longleftrightarrow  \quad i_1 \sim j_1 \text{ and } i_2 \sim j_2
\end{equation}
see \eqref{eq:def_relation_sim_1D}. Then we have
\begin{equation}
	E_k(S^k_\bi) = \bigcup_{\bj \sim \bi} S^k_\bj = F_k\big(\bigcup_{\bj \sim \bi} \hat S_\bj\big)
	= F_k([\ua_{i_1}, \ub_{i_1}] \times [\ua_{i_2},\ub_{i_2}])
\end{equation}
with
$\underline a_i \coloneqq \min_{j \sim i} a_j$ and $\underline b_i \coloneqq \max_{j \sim i} b_j$
for $0 \leq i \leq n$, see Figure \ref{fig:support_extensions}.

In the edge-case with the edge-based parametrization
\begin{equation}\label{eq:extension_edge}
	E_e(S^e_i)
	= F_-([\ua_i,\ub_i] \times [0,b_0])
	\cup
	\begin{cases}
		F_+([0,b_0] \times [\ua_i,\ub_i]), & e\text{ interior},\\
		\emptyset, & e\text{ on }\partial\Omega,
	\end{cases}
\end{equation}
see also Figure~\ref{fig:support_extensions}.

\begin{definition}\label{def:local_domains}
	By using the support extensions, we define for supports $S^k_\bi$, $k\in \cK$, $\bi \in \bcI^0$,
	local overlapping domains for edges as
	\begin{equation}\label{eq:local_domain_edges}
		E_\cE(S^k_\bi) = \bigcup \left\{E_e(S^e_j) 
		\mid e \in \cE,  ~0 \leq j \leq n \text{ s.t.} ~ S^e_j \cap S^k_\bi \neq \emptyset \right\}
	\end{equation}
	and for vertices as
	\begin{equation}\label{eq:local_domain_vertices}
		E_\cV(S^k_\bi) = \bigcup \left\{S^\bfv 
		\mid \bfv \in \cV ~\text{s.t.}~ S^\bfv \cap S^k_\bi \neq \emptyset \right\}
	\end{equation}
	where $S^\bfv$ is defined at \eqref{eq:def_Sv}.
	The maximal support extension is finally defined as
	\begin{equation}\label{eq:maximal_support_extension}
		E_h(S^k_\bi) = E_k(S^k_\bi) \cup E_\cE(S^k_\bi) \cup E_\cV(S^k_\bi).
	\end{equation}
\end{definition}

\subsection{Discrete projections}
\label{sec:discrete_projections}
We will introduce discrete projection operators 
$I^k_0$ for $k\in \cK$, as well as $I^e$, $I^\bfv$ and $I^e_\bfv$ 
for $e \in \cE$, $\bfv\in\cV$ that will allow us to split the identity geometrically as
\begin{equation}\label{eq:splitting_identity}
	I = \sum_{k\in \cK} I^k_0 + \sum_{e \in \cE} I^e + \sum_{\bfv\in\cV} I^\bfv 
	- \sum_{e \in \cE,\bfv\in\cV} I^e_\bfv
\end{equation}
and $P^e$, $P^\bfv$ and $P^e_\bfv$ to obtain a conforming projection $P$ of the same form
\begin{equation}\label{eq:splitting_P}
	P = \sum_{k\in \cK} I^k_0 + \sum_{e \in \cE} P^e + \sum_{\bfv\in\cV} P^\bfv 
	- \sum_{e \in \cE,\bfv\in\cV} P^e_\bfv,
\end{equation}
which will be defined below.
We have a projection on the homogeneous single-patch space $V^0_k \cap H^1_0(\Omega_k)$
(implicitly extended by zero),
\begin{equation} \label{eq:Ik0}
	I^k_0 : \Lambda^{0,k}_\bi \mapsto \begin{cases}
		\Lambda^{0,k}_\bi & \text{ if } \bi \in \bcI^0_0
		\\
		0 & \text{ otherwise}
	\end{cases}	
\end{equation}
where we remind 
that the set $\bcI^0_0 = \{1, \dots, n-1\}^2$ corresponds to patch-interior indices. \\

\noindent 
We assume that we choose edge-based parametrizations $F_+$ and $F_-$ for 
the edge-adjacent patches $\Omega_{k_+}$ and $\Omega_{k_-}$, denoted by 
$\Omega_+$ and $\Omega_-$,
to achieve the standard edge-based configuration as in Figure~\ref{fig:sketch_omega_e}.
We define the edge-based projection, 
\begin{equation} \label{eq:def-Ie}
	I^e : \Lambda^{0,k}_\bi \mapsto \begin{cases}
		\Lambda^{0,k}_\bi \qquad & \text{if}~k \in \cK(e) ~ \text{and there exists} ~ 0 \leq j \leq n
			\text{ s.t. } \bi = \bi^k(e,j)
		\\
		0 \qquad & \text{ otherwise}
	\end{cases}
\end{equation}
where $\bi^+(e,j) = (0,j)$ and $\bi^-(e,j) = (j,0)$. 

We also define the edge-based projection
\begin{equation} \label{eq:def-Pe}
P^e : \Lambda^{0,k}_\bi \mapsto \begin{cases}
	\Lambda^{0,e}_j  & \text{ if } k = k_-
	\text{ and } \bi = (j,0) 
	\\
	0 & \text{ otherwise}.
\end{cases}
\end{equation}
which is conforming in the sense that $P^e\phi \in H^1(\Omega(e))$ for any $\phi\in V^0_\pw$.
\\
For each vertex $\bfv \in \cV$ we define projection operators on 
different subspaces of $V^0_\pw$:
\begin{equation} \label{Iv}	
I^\bfv :
\Lambda^{0,k}_\bi \mapsto \begin{cases}
	\Lambda^{0,k}_\bi & \text{ if } k \in \cK(\bfv) \text{ and } \bi = \bi^k(\bfv)
	\\
	0 & \text{ else}
\end{cases}
\end{equation}
where we remind that $\bi^k(\bfv)$ is the local index of the patch-unique basis function 
$\Lambda^{0,k}_{\bi^k(\bfv)}$ s.t. $\Lambda^{0,k}_{\bi^k(\bfv)} (\bfv) \neq 0$

We also have a projection on the single continuous vertex basis function
\begin{equation} \label{Pv}
P^\bfv : \Lambda^{0,k}_\bi \mapsto \begin{cases}
	\Lambda^{0,\bfv} \qquad & \text{ if } k = k_*(\bfv) \text{ and } \bi = \bi^k(\bfv)
	\\
	0 \qquad & \text{ otherwise},
\end{cases}
\end{equation}
where $k_*(\bfv) \in \cK(\bfv)$ is arbitrary, but fixed for every $\bfv \in \cV$. 
\\

Define projection operators on different spaces spanned by 
edge--vertex functions
\begin{equation} \label{Iev}
I^e_{\bfv} : 
	\Lambda^{0,k}_\bi \mapsto \begin{cases}
	\Lambda^{0,k}_\bi \qquad & \text{ if } \bfv \in \cV(e), ~ k \in \cK(e) \text{ and } \bi = \bi^k(\bfv)
	\\
	0 \qquad & \text{ otherwise}
\end{cases}
\end{equation}
and on the edge-continuous functions which do not vanish on a given vertex
\begin{equation} \label{Pev}
	P^e_{\bfv} : \Lambda^{0,k}_\bi \mapsto \begin{cases}
		\Lambda^{0,e}_{\bfv} \qquad & \text{ if } \bfv \in \cV(e), ~ k = k_-(e) \text{ and } \bi = \bi^k(\bfv)
		\\
		0 \qquad & \text{ otherwise}
	\end{cases}
\end{equation}
In particular, $I^e_\bfv = P^e_\bfv = 0$ if $\bfv$ is not a vertex of $e$.
Note that $\bfv \in \cV(e)$ implies $\cK(e) \subset \cK(\bfv)$.
\\

In order to see now the geometric splitting \eqref{eq:splitting_identity}, 
observe that any broken function $\phi \in V^0_\pw$ can be written as
\begin{equation} \label{V0pw_dec}
	\phi = \Big(\sum_{k \in \cK} I^k_0
		+ \sum_{e \in \cE} I^e_{0} 
		+ \sum_{\bfv \in \cV} I^{\bfv}\Big)  \phi
\end{equation}
where we have set 
\begin{equation}
I^e_{0} \coloneqq I^{e} - \sum_{\bfv \in \cV} I^e_{\bfv}.
\end{equation} 
By using the fact that the functions \eqref{cont-basis} form a basis 
for the conforming space $V^0_\cc = V^0_\pw \cap V^0$, 
we also define a local projection on the conforming subspace,
\begin{equation} \label{P}
	P: V^0_\pw \to V^0_\cc, \quad \phi \mapsto \Big(\sum_{k \in \cK} I^k_0 + \sum_{e \in \cE} P^e_0 + \sum_{\bfv \in \cV} P^\bfv\Big) \phi.
\end{equation}
where we have set 
\begin{equation}
	P^e_0 \coloneqq P^e - \sum_{\bfv \in \cV} P^e_{\bfv}.
\end{equation}
and hence also obtain the geometric splitting \eqref{eq:splitting_P}.

Combining the $I^g$ and $P^g$ operators for $g\in\{e,\bfv, (e,\bfv)\}$,
we find another useful splitting of the conforming projection as
the identity plus localized corrections
\begin{equation}\label{eq:P_as_identity_plus_corrections}
	P = I + \sum_{e\in\cE} (P^e - I^e) + \sum_{\bfv\in\cV} (P^\bfv - I^\bfv)
	+ \sum_{e\in\cE, \bfv\in\cV} (I^e_\bfv - P^e_\bfv).
\end{equation}

\begin{lemma} \label{lem:proj_P}
	The operators $Q = I^k_0, \dots, I^e_\bfv$ defined in 
	\eqref{eq:Ik0}--\eqref{Iev} are all projection operators in the sense that 
	$Q = Q^2$, and $P$ defined in \eqref{P} is a projection operator 
	onto the continuous space $V^0_\cc$.
\end{lemma}
\begin{proof}
	See \cite{cps_bounded_2025}.
\end{proof}

\begin{lemma}\label{lem:DerivativeProjectedSumEdgeFunctions}
    Let $e$ be any edge and $k\in \{k_+, k_-\}$. Then
    $$
    \nabla^e_\parallel \sum_{i=0}^n \Lambda^{0,k}_{e,i} 
    =  \nabla^e_\parallel P^e \sum_{i=0}^n \Lambda^{0,k}_{e,i}
    =  \nabla^e_\parallel I^e \sum_{i=0}^n \Lambda^{0,k}_{e,i}
    = 0.
    $$
\end{lemma}

\begin{proof}
	Using Lemma~\ref{lem:DerivativeSumBasisFunctions}, we obtain immediately
    \begin{equation}\label{eq:DerivativeSumEdgeBasisFunctions}
        \nabla^e_\parallel \sum_{i=0}^n \Lambda^{0,k}_{e,i} = 0.
    \end{equation}
    Note that $I^e \Lambda^{0,k}_{e,i} = \Lambda^{0,k}_{e,i}$. 
    If $k = k_+$, then $P^e \Lambda^{0,k}_{e,i} = 0$ and 
    if $k=k_-$, then we insert the definition of $\Lambda^{0,e}_i$ and exchange sums
    $$
    P^e \sum_{i=0}^n \Lambda^{0,-}_{e,i}
    = \sum_{k\in \cK(e)} \sum_{i=0}^n \Lambda^{0,k}_{e,i}
    $$
    and then just apply \eqref{eq:DerivativeSumEdgeBasisFunctions}.
\end{proof}

%% file: img/Sv_Se.pdf_tex
\begingroup%
  \makeatletter%
  \providecommand\color[2][]{%
    \errmessage{(Inkscape) Color is used for the text in Inkscape, but the package 'color.sty' is not loaded}%
    \renewcommand\color[2][]{}%
  }%
  \providecommand\transparent[1]{%
    \errmessage{(Inkscape) Transparency is used (non-zero) for the text in Inkscape, but the package 'transparent.sty' is not loaded}%
    \renewcommand\transparent[1]{}%
  }%
  \providecommand\rotatebox[2]{#2}%
  \newcommand*\fsize{\dimexpr\f@size pt\relax}%
  \newcommand*\lineheight[1]{\fontsize{\fsize}{#1\fsize}\selectfont}%
  \ifx\svgwidth\undefined%
    \setlength{\unitlength}{666.33394275bp}%
    \ifx\svgscale\undefined%
      \relax%
    \else%
      \setlength{\unitlength}{\unitlength * \real{\svgscale}}%
    \fi%
  \else%
    \setlength{\unitlength}{\svgwidth}%
  \fi%
  \global\let\svgwidth\undefined%
  \global\let\svgscale\undefined%
  \makeatother%
  \begin{picture}(1,0.2877508)%
    \lineheight{1}%
    \setlength\tabcolsep{0pt}%
    \put(0,0){\includegraphics[width=\unitlength,page=1]{Sv_Se.pdf}}%
    \put(0.69591926,0.16154768){\color[rgb]{0,0,0}\makebox(0,0)[lt]{\lineheight{1.25}\smash{\begin{tabular}[t]{l}{\Large$\bfv$}\end{tabular}}}}%
    \put(0,0){\includegraphics[width=\unitlength,page=2]{Sv_Se.pdf}}%
    \put(0.22485285,0.23825743){\color[rgb]{0,0,0}\makebox(0,0)[lt]{\lineheight{1.25}\smash{\begin{tabular}[t]{l}{\Large $e$}\end{tabular}}}}%
  \end{picture}%
\endgroup%

%% file: img/support_extensions.pdf_tex
\begingroup%
  \makeatletter%
  \providecommand\color[2][]{%
    \errmessage{(Inkscape) Color is used for the text in Inkscape, but the package 'color.sty' is not loaded}%
    \renewcommand\color[2][]{}%
  }%
  \providecommand\transparent[1]{%
    \errmessage{(Inkscape) Transparency is used (non-zero) for the text in Inkscape, but the package 'transparent.sty' is not loaded}%
    \renewcommand\transparent[1]{}%
  }%
  \providecommand\rotatebox[2]{#2}%
  \newcommand*\fsize{\dimexpr\f@size pt\relax}%
  \newcommand*\lineheight[1]{\fontsize{\fsize}{#1\fsize}\selectfont}%
  \ifx\svgwidth\undefined%
    \setlength{\unitlength}{572.26247412bp}%
    \ifx\svgscale\undefined%
      \relax%
    \else%
      \setlength{\unitlength}{\unitlength * \real{\svgscale}}%
    \fi%
  \else%
    \setlength{\unitlength}{\svgwidth}%
  \fi%
  \global\let\svgwidth\undefined%
  \global\let\svgscale\undefined%
  \makeatother%
  \begin{picture}(1,0.3541024)%
    \lineheight{1}%
    \setlength\tabcolsep{0pt}%
    \put(0,0){\includegraphics[width=\unitlength,page=1]{support_extensions.pdf}}%
    \put(0.69914255,0.27360013){\color[rgb]{0,0,0}\makebox(0,0)[lt]{\lineheight{1.25}\smash{\begin{tabular}[t]{l}{\Large $e$}\end{tabular}}}}%
    \put(0,0){\includegraphics[width=\unitlength,page=2]{support_extensions.pdf}}%
  \end{picture}%
\endgroup%

%% file: sections/construction.tex
\section{Construction of the commuting projections}
\label{sec:ConstructionCommutingProjections}

The goal of this article is to design $L^2$ stable projection operators onto the conforming discrete spaces, that yield the commuting diagram \eqref{cd}.

\subsection{Projections onto the patchwise spaces}
\label{sec:Pipw}

\subsubsection{Patchwise projection onto $V^0_\pw$}
\label{sec:Pipw0}

On a single patch $\Omega_k$,
following the approach of \cite{buffa_isogeometric_2011},
we define the tensor-product projection
\begin{equation} \label{eq:Pi0k}
	\Pi^0_k : L^2(\Omega) \to V^0_k, \quad \phi \mapsto \sum_{\bi \in \bcI^0} \sprod{\Theta^{0,k}_{\bi}}{\phi} \Lambda^{0,k}_\bi
\end{equation}
involving the basis and dual functions $\Lambda^{0,k}_\bi$ and $\Theta^{0,k}_{\bi}$
defined in Section~\ref{sec:extended_dual_spaces_physical}.

On the global domain the patchwise projection is then defined by simply summing the single-patch operators,
\begin{equation} \label{Pipw}
    \Pi^0_\pw: L^2(\Omega) \to V^{0}_\pw,
    \quad 
    \phi \mapsto \Big(\sum_{k \in \cK} \Pi^0_k \Big) \phi 
\end{equation}
For later purposes, we also define the logical projection
\begin{equation} \label{eq:hatPi0}
	\hat \Pi^0 : L^2(\hat \Omega) \to \hat V^0, \quad \hat\phi \mapsto \sum_{\bi \in \bcI^0} \sprod{\check \Theta^0_{\bi}}{\hat\phi} \hat \Lambda^0_\bi
\end{equation}
involving the logical basis and dual functions $\hat \Lambda^0_\bi$ and $\check \Theta^0_{\bi}$
defined in Section~\ref{sec:logical_tensor_product_spaces}.
Since $\Theta^{0,k}_\bi = \tcF^0_k \check\Theta^0_\bi$ and $\Lambda^{0,k}_\bi = \cF^0_k \hat\Lambda^0_\bi$,
identity \eqref{eq:PushforwardInnerProduct20} shows that the
local projection is obtained through pullbacks and pushforwards,
\begin{equation} \label{Pik}
	\Pi^{0}_k = \cF^0_k \hat \Pi^{0} (\cF^0_k)^{-1}.
\end{equation}

\subsubsection{Patchwise projection onto $V^1_\pw$}
\label{sec:Pipw1}

We let $\Pi^1_\pw: L^2(\Omega)^2 \to V^1_\pw$ be the patchwise projection defined as
\begin{equation} \label{eq:Pi1PW}
	\Pi^1_\pw :~
	\bu \mapsto \sum_{k \in \cK} \Pi^1_k \bu
	\qquad \text{ with } \qquad
	\Pi^1_k \bu \coloneqq \sum_{d \in \{1, 2\}} \nabla^k_d \Phi^k_d(\bu).
\end{equation}
Here, 
$\nabla^k_d$ are the directional differential operators introduced in \eqref{nabla_kd} and 
$\Phi^k_d$ are patchwise antiderivative operators defined as follows. 
\begin{definition}[$\Phi^k_d$] \label{def:Phi-k}
    The patchwise antiderivative operators are defined as
    \begin{align}
        \Phi^k_d( \bu) &\coloneqq \sum_{i_1, i_2 = 0}^{n} \langle  
            \bTheta^{1, k}_{d, \bi},  \bu \rangle \Lambda^{0,k}_\bi,
    \end{align}
    with weighting fields $\bTheta^{1, k}_{d, \bi}$ defined at \eqref{eq:def_theta_ell_k}.
\end{definition}
For later purposes, we also define the logical projection
\begin{equation} \label{eq:hatPi1}
	\hat \Pi^1 : L^2(\hat \Omega)^2 \to \hat V^1, \quad
	\hat\bu \mapsto \sum_{d \in \{1,2\}} \sum_{\bi \in \bcI^0}
	\sprod{\check \bTheta^1_{d,\bi}}{\hat\bu} \hat\nabla_d \hat \Lambda^0_\bi
	\qquad \text{ with } \qquad \hat\nabla_d \coloneqq \be_d \hat\partial_d.
\end{equation}
Since $\bTheta^{1,k}_{d,\bi} = \tcF^1_k \check\bTheta^1_{d,\bi}$ and
$\nabla^k_d \Lambda^{0,k}_\bi = \cF^1_k \hat\nabla_d \hat\Lambda^0_\bi$ by \eqref{nabla_kd},
identity \eqref{eq:PushforwardInnerProduct11} gives
\begin{equation} \label{eq:Pi1k_logical}
	\Pi^1_k = \cF^1_k \hat \Pi^1 (\cF^1_k)^{-1}.
\end{equation}

\begin{remark}
    $\Pi^1_\pw$ corresponds to the equally named projection in \cite{cps_bounded_2025}. 
    This duality form is 
    obtained by integration by parts and using the partition of unity property of the univariate basis functions $\lambda^0_i$.
\end{remark}

\subsubsection{Patchwise projection onto $V^2_\pw$}
\label{sec:Pipw2}

A patchwise projection 
$\Pi^2_\pw: L^2(\Omega) \to V^2_\pw$ 
is then defined on the last space as
\begin{equation} \label{eq:PiTwoPW}
	\Pi^2_\pw :~
	f \mapsto \sum_{k \in \cK} \Pi^2_k f
	\qquad \text{ with } \qquad
	\Pi^2_k f \coloneqq D^{2, k} \Psi^k(f)
\end{equation}
where $D^{2, k}$ is the second-order patchwise derivative defined in \eqref{D2k} and $\Psi^k$ is a patchwise antiderivative operator defined as follows.
\begin{definition}[$\Psi^k$] 
	\label{def:Psi-k}
    The patchwise antiderivative operators are defined as
    \begin{equation} \label{eq:Psi-patch}
    \Psi^k(f) \coloneqq \sum_{i_1, i_2 = 0}^{n} \sprod{\Theta^{2, k}_\bi}{f} \Lambda^{0,k}_\bi
    \end{equation}
    where the $\Theta^{2, k}_\bi$ are defined at \eqref{eq:def_theta_ell_k}.
\end{definition}
For later purposes, we also define the logical projection
\begin{equation} \label{eq:hatPi2}
	\hat \Pi^2 : L^2(\hat \Omega) \to \hat V^2, \quad
	\hat f \mapsto \sum_{\bi \in \bcI^0}
	\sprod{\check \Theta^2_{\bi}}{\hat f} \hat\partial_1 \hat\partial_2 \hat \Lambda^0_\bi.
\end{equation}
Since $\Theta^{2,k}_\bi = \tcF^2_k \check\Theta^2_\bi$ and
$D^{2,k} \Lambda^{0,k}_\bi = \cF^2_k \hat\partial_1 \hat\partial_2 \hat\Lambda^0_\bi$ by \eqref{D2k},
identity \eqref{eq:PushforwardInnerProduct20} together with $\cF^2_k = \tcF^0_k$ gives
\begin{equation} \label{eq:Pi2k_logical}
	\Pi^2_k = \cF^2_k \hat \Pi^2 (\cF^2_k)^{-1}.
\end{equation}

\begin{remark}
    $\Pi^2_\pw$ corresponds to the equally named operator in \cite{cps_bounded_2025}. 
    As for $\Pi^1_\pw$, this duality
    formulation can be obtained by integration by parts and using the partition of unity
    property of the $\lambda^0_i$ basis functions.
\end{remark}

The following proposition is an important addition to Proposition~\ref{prop:invariance_spaces}.
\begin{restatable}[Invariance of patchwise projections]{proposition}{invarianceProjections} 
    \label{prop:invarianceProjections}
	If we reparametrize the mapping $F_k$ using the rotation $R$ from 
    Proposition~\ref{prop:invariance_spaces},
	then the projections $\Pi^\ell_k$, $\ell \in \{0,1,2\}$ do not change. More precisely,
	$$
	\Pi^\ell_k= \cF^\ell_{F_k\circ R} \hat\Pi^\ell (\cF^\ell_{F_k\circ R})^{-1}
    \quad \forall k \in \cK.
	$$
\end{restatable}
\begin{proof}
    See Appendix~\ref{sec:invariance}.
\end{proof}
So we know that not only are the patch-local spaces invariant to reparametrizations by rotation,
but also the patch-local projections.

\subsection{Edge correction operators}
\label{sec:edge_corr}

In this section we introduce correction operators 
associated with an arbitrary edge $e \in \cE$,
and for this we use the edge-based parametrization described in Section~\ref{sec:reparametrizations}.
We remind of the short-hand notation introduced in Section~\ref{sec:reparametrizations} where
we refer to objects related to $k_+$ by $+$ and to $k_-$ by $-$.

\subsubsection{Edge correction for $V^1_\cc$}
\label{sec:edge_corr1}

To project onto $V^1_\cc$, we define a correction operator

\begin{equation}\label{eq:tPi1_e}
    \tilde \Pi^1_e = \sum_{d \in \{\parallel, \perp\}} \nabla^e_d (P^e - I^e)\Phi^e_d
\end{equation}
that involves antiderivative operators
$$
\Phi^e_d : L^2(\Omega)^2 \to V^0_\pw
$$
defined as follows.

\begin{definition}[$\bGamma^{e,k}_{\parallel,i}$] \label{def:Gamma-edge-parallel}
    For $k\in \cK(e)$ and $i \in \{0, \dots, n\}$, we define
    \begin{equation}
        \bGamma^{e,k}_{\parallel,i} \coloneqq \bTheta^{1,k}_{\parallel,i}.
    \end{equation}
    where we introduce the short-hand notation 
    \begin{equation} \label{eq:bTheta-edge-par}
    \bTheta^{1, -}_{\parallel, i} \coloneqq  \bTheta^{1,-}_{1,(i,0)} ,
	\qquad     
	\bTheta^{1, +}_{\parallel,i} \coloneqq \bTheta^{1,+}_{2,(0,i)}.
	\end{equation}
    and $\bTheta^{1,k}_{d,\bi}$ being defined at \eqref{eq:def_theta_ell_k}.

\end{definition}


\begin{definition}[$\bGamma^{e,k}_{\perp,i}$] \label{def:Gamma-edge-perp}
   For $i \in \{0, \dots, n\}$, we set 
    $$
    \bGamma^{e,-}_{\perp,i} \coloneqq 
    \begin{cases}
        \bTheta^{1, -}_{\perp,i} - \tilde\cF^1_-(\be_2 \theta_i \otimes 1)
        ~~ &\text{ on } \Omega_-
        \\
        0 ~~ &\text{ on } \Omega_+
    \end{cases}
    $$
    and  
    $$
    \bGamma^{e,+}_{\perp,i} \coloneqq
    \begin{cases}
        - \tilde\cF^1_-(\be_2 \theta_i \otimes 1) ~~ &\text{ on } \Omega_-
        \\
        \bTheta^{1, +}_{\perp,i} ~~ &\text{ on } \Omega_+
    \end{cases}
    $$
    with the single-patch fields from the patchwise case defined in \eqref{eq:def_theta_ell_k}, where we introduce the short-hand notation
    \begin{equation} \label{eq:bv-edge-perp}
	\bTheta^{1, -}_{\perp,i} \coloneqq \bTheta^{1,-}_{2,(i,0)},
	\qquad     
	\bTheta^{1, +}_{\perp,i} \coloneqq \bTheta^{1,+}_{1,(0,i)}.
	\end{equation}
\end{definition}

Using these fields we define edge-based antiderivative operators as follows.
\begin{definition}[$\Phi^e_d$] \label{def:Phi-e-d}
    For $d \in  \{\parallel, \perp\}$, and an interior edge $e$, 
    the edge-based antiderivative operators are defined as
    \begin{align}
            \Phi^e_d(\bu) &\coloneqq \sum_{k \in \cK(e)} \sum_{j = 0}^{n} \langle  \bGamma^{e, k}_{d, j},  \bu \rangle \Lambda^{0,k}_{e,j}.
    \end{align}

    If $e$ is a boundary edge, there is no $k_+$-patch and we only have 
    \begin{equation}
        \Phi^e_d(\bu) = \sum_{j = 0}^{n} \langle  
            \bGamma^{e, -}_{d, j},  \bu \rangle \Lambda^{0,-}_{e,j}.
    \end{equation}
\end{definition}

For $d \in \{\perp, \parallel\}$, these fields satisfy
\begin{equation}\label{eq:regularity_gamma_edge}
    \bGamma^{e,k}_{d,i} \in H(\Div;\Omega(e))
    \quad \text{ and } \quad
    -\Div \bGamma^{e,k}_{d,i} = \Theta^{0,k}_{\bi^k(e, i)},
\end{equation}
where we remind that $\bi^k(e,i)$ is the patch multi-index defined at
\eqref{ike}.
The $H(\Div)$-regularity follows directly
from the logical fluxes of $\hat\bTheta^1_{d,\bi}$ \eqref{eq:flux_Theta1_hat} and 
\begin{equation}
    \hat \bn \cdot (\be_2 \theta_i \otimes 1)(\hbx) = 
    \begin{cases}
        - \theta_{i}(\hx_1)  &\text{ on } \{\hx_2 = 0\}
        \\
        + \theta_{i}(\hx_1)  &\text{ on } \{\hx_2 = 1\}
        \\
        0  &\text{ elsewhere} 
    \end{cases},\label{eq:flux_theta_otimes_one}
\end{equation}
together with condition \eqref{eq:conformity_Hdiv_Omega_e}. The value of the divergence
is obtained by using $-\Div \bTheta^{1,k}_{d,\bi} = \Theta^{0,k}_\bi$ and the fact that
$\tcF^1_- (e_2 \theta_i \otimes 1)$ is divergence-free.
Notice also that 
\begin{equation}
    \bGamma^{e,+}_{\perp,i} - \bGamma^{e,-}_{\perp,i}
    \in H_0(\Div;\Omega(e)).
\end{equation}

\begin{figure}[ht!]
	\begin{center}
		\resizebox{!}{0.32\textwidth}{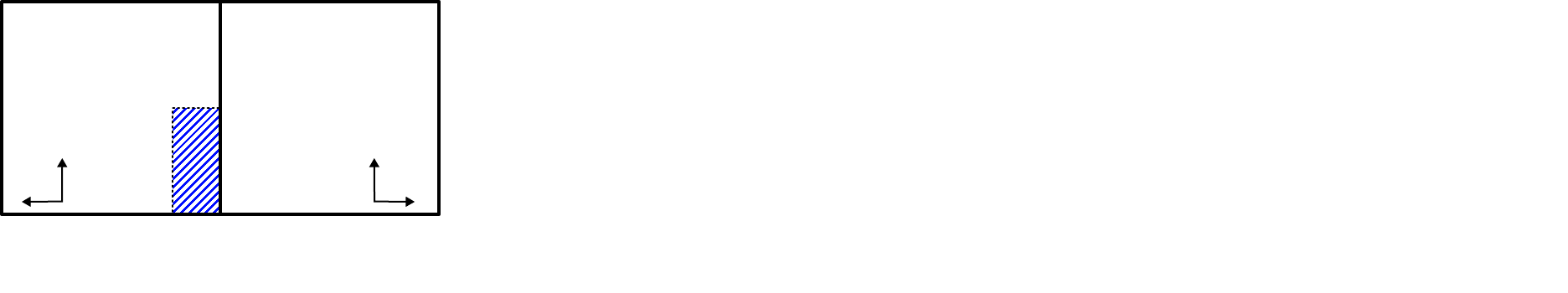}
	\end{center} 

    \caption{
        Sketch of $\bGamma^-_{\parallel,i}$ (left) and $\bGamma^+_{\parallel,i}$ (right). 
        The black arrow indicates the alignment of the vector field with the logical axes. 
        The direction can be opposite or zero, depending on the value of the component.
    }
	\label{fig:sketch_e_parallel}

\end{figure}


\begin{figure}[ht!]
	\begin{center}
		\resizebox{!}{0.32\textwidth}{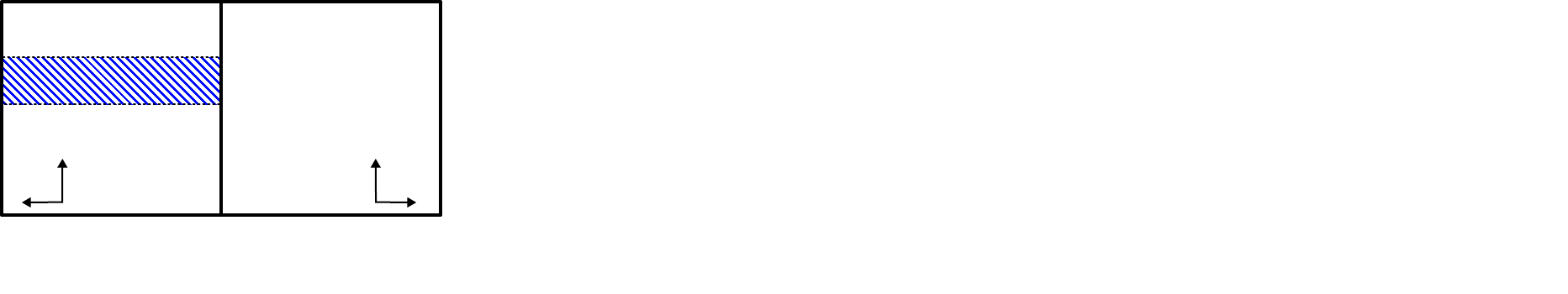}
	\end{center} 

    \caption{
        Sketch of 
		the fields $\bGamma^{e,-}_{\perp,i}$ (left) and $\bGamma^{e,+}_{\perp,i}$ (right).
        As in Figure~\ref{fig:sketch_e_parallel}, the black arrows only show the alignment
        with logical axes.
    }
	\label{fig:sketch_e_perp}

\end{figure}


\subsubsection{Edge correction for $V^2_\cc$}
\label{sec:edge-corr-v2}

To project onto $V^2_\cc$, we define a correction operator
$$
\tilde \Pi^2_e  = D^{2,e} (P^e - I^e)\Psi^e
$$
where $\Psi^e$ is an antiderivative operator defined as follows.

\begin{definition}[$\Xi^{e, k}_i$] \label{def:Gamma2-edge}
    For $i \in \{ 0, \dots, n\}$, we define 
    \begin{equation} \label{eq:Gamma2-edge}
        \Xi^{e,-}_i = \Theta^{2,-}_{(i, 0)}
        \qquad 
        \Xi^{e,+}_i = -\Theta^{2,+}_{(0, i)}
    \end{equation}   
    where we remind that $\Theta^{2,k}_\bi$ is given by \eqref{eq:def_theta_ell_k}.
\end{definition}

\begin{definition}[$\Psi^e$] \label{def:Psi-edge}
    The edge-based antiderivative operator $\Psi^e : L^2(\Omega) \to V^0_\pw$ is defined as
    \begin{equation} \label{eq:Psi-edge}
    \Psi^e(f) \coloneqq \sum_{k \in \{-, +\}} \sum_{i = 0}^{n} \sprod{\Xi^{e,k}_i}{f} \Lambda^{0,k}_{e, i},
    \end{equation}
    where we remind that $\Lambda^{0,k}_{e, i}$ is defined in \eqref{eq:Lambda_ke}.
\end{definition}

The functions $\Xi^{e,k}_i$ can be seen as special cases of the patchwise ones, and using \eqref{eq:bcurl-gamma-k}, we can calculate 
\begin{align}
    \bcurl^- \Xi^{e,-}_i 
    = \bTheta^{1,-}_{2,(i,0)} - \bTheta^{1,-}_{1,(i,0)}
    =  \bTheta^{1, -}_{\perp, i} - \bTheta^{1, -}_{\parallel, i} ,
\end{align}
and 
\begin{align}
    \bcurl^+ \Xi^{e,+}_i 
    = - \left(\bTheta^{1,+}_{2,(0,i)} - \bTheta^{1,+}_{1,(0,i)}\right)
    = \bTheta^{1, +}_{\perp, i} - \bTheta^{1, +}_{\parallel, i}   ,
\end{align}
where the fields $ \bTheta^1_{\perp, i}$ are defined in \eqref{eq:bv-edge-perp} and $ \bTheta^1_{\parallel, i}$  in \eqref{eq:bTheta-edge-par}. We can also relate them to the $\bGamma$ fields defined in Definition~\ref{def:Gamma-edge-parallel} and Definition~\ref{def:Gamma-edge-perp} as
\begin{equation} \label{eq:b-curl-gamma-e}
    \begin{aligned}
    \bcurl_\pw \left( \Xi^{e,+}_i - \Xi^{e,-}_i   \right) &= \bTheta^{1, +}_{\perp, i}-\bTheta^{1, +}_{\parallel, i}  - \bTheta^{1, -}_{\perp, i} +\bTheta^{1, -}_{\parallel, i}  \\
    &= (\bTheta^{1, +}_{\perp, i} - \tilde \cF^1_-( \be_2 \theta_i \otimes 1)) -\bTheta^{1, +}_{\parallel, i}  - (\bTheta^{1, -}_{\perp, i} - \tilde \cF^1_-( \be_2 \theta_i \otimes 1)) +\bTheta^{1, -}_{\parallel, i} \\
    &= \left( \bGamma^{e, +}_{\perp, i} - \bGamma^{e, +}_{\parallel, i} \right)- \left(\bGamma^{e, -}_{\perp, i} - \bGamma^{e, -}_{\parallel, i} \right) .
    \end{aligned}
\end{equation}

\subsection{Vertex correction operators}

\label{sec:vertex_corr}

In this section we define the correction operators associated with a vertex $\bfv$.
For this we use the vertex-based parametrization of the adjacent patches as described 
in Section~\ref{sec:reparametrizations}.
In the sequel, a patch index $k_r(\bfv)$ may be simply referred to by its local index  $r \in \ZZ_{K}$ as it was already explained in Section~\ref{sec:reparametrizations} if its dependence on the vertex $\bfv$ is clear from the context. 

The vertex correction operator is only required for $\ell = 1$ and has the form
\begin{equation}\label{eq:tPi1VertexDef}
    \tPi^1_\bfv \bu = \nabla_\pw (P^\bfv - I^\bfv ) \Phi^\bfv \bu
\end{equation}
where $\Phi^\bfv$ is defined below.

\begin{definition}[$\bGamma^\bfv_r$]\label{def:gamma_vertex}
    Let $\beta^r = \beta^r(\bfv)$, $r = 0, ..., K(\bfv)-1$ be coefficients associated 
    with the vertex $\bfv$, such that
    $0 \le \beta^r \le 1$ for all $r$ and $\sum_r \beta^r = 1$.
    For $r\in \ZZ_K$, we define $\bGamma^\bfv_{r}$ patchwise as
    $$
    \bGamma^\bfv_{r} = \sum_{s \in \ZZ_K} \alpha^{r,s}_1  \bTheta^{1, s}_{1,\bfv} + \alpha^{r,s}_2  \bTheta^{1, s}_{2, \bfv},
    $$
    with the short-hand notation for single-patch fields 
	\begin{equation}\label{eq:bv-vertex}
    \bTheta^{1, s}_{d, \bfv} \coloneqq \bTheta^{1, k_s(\bfv)}_{d, \bi^s(\bfv)} = \bTheta^{1, k_s}_{d, \bm 0},
    \end{equation}
    where the $\bTheta^{1, k}_{d,\bi}$ fields are defined at \eqref{eq:def_theta_ell_k} 
	and coefficients recursively as follows: we set 
    $\alpha_1^{r,K-1} = 0$ and, if $K \geq 2$, for $s = 0, 1, ..., K-2 \in \ZZ_K$
    $$
    \alpha_1^{r,s} 
    = \begin{cases*}
      \alpha_1^{r,s-1} + 1 - \beta^{s} &\text{ for } $s = r$,
      \\  \alpha_1^{r,s-1} - \beta^s &  \text{ else.}
      \end{cases*}
    $$
    The second coefficient is defined as
    \begin{equation}
        \label{eq:alpha2}
        \alpha^{r,s}_2 = -\alpha^{r,s-1}_1
        \quad \text{ for }~s \in \ZZ_K.
    \end{equation}
\end{definition}
Unrolling the recursion gives
$\alpha^{r,s}_1 = \chi_{r \le s} - \sum_{t=0}^{s} \beta^t$ for $s \in \ZZ_K$,
where $\chi_{r\le s} = 1$ if $r \le s$ and $0$ otherwise.
Since $0 \le \beta^t \le 1$ and $\sum_t \beta^t = 1$, it follows that
\begin{equation}\label{eq:alpha_bounded}
    |\alpha^{r,s}_d| \le 1
    \qquad \text{for all } r, s \in \ZZ_K \text{ and } d \in \{1,2\}.
\end{equation}

\begin{lemma} \label{lem:alpha_diff}
    For all $r,s \in \ZZ_K$, it holds
    \begin{equation}\label{eq:alpha_diff_s}
        \alpha_1^{r,s} + \alpha_2^{r,s}
        = \alpha_1^{r,s} - \alpha_1^{r,s-1}
        = \delta_{r,s} - \beta^s
    \end{equation}
    as well as
    \begin{equation} \label{eq:alpha_diff_r}
        \alpha^{r,s}_1 - \alpha^{r-1,s}_1 = \delta_{r,0} - \delta_{r,s+1}
    \end{equation}    
\end{lemma}
\begin{proof}
The two equalities in \eqref{eq:alpha_diff_s} follow immediately from the definition. 
By induction, one has then
$$
\begin{aligned}
    \alpha_1^{r,s} - \alpha_1^{r-1,s}
    &= (\alpha_1^{r,s-1} + \delta_{r,s} - \beta^s) 
    - (\alpha_1^{r-1,s-1} + \delta_{r-1,s} - \beta^s)
    = \alpha_1^{r,s-1} - \alpha_1^{r-1,s-1} + \delta_{r,s} - \delta_{r,s+1}
    \\
    &= \cdots 
    = \alpha_1^{r,-1} - \alpha_1^{r-1,-1} + \sum_{t=0}^{s} (\delta_{r,t} - \delta_{r,t+1}) = 0 + \delta_{r,0} - \delta_{r,s+1}
\end{aligned}
$$
where the last equality uses the definition again 
($\alpha_1^{r,K-1} = 0$ for all $r$) and a telescopic sum.
\end{proof}

\begin{definition}[$\Phi^\bfv$]  \label{def:Phi-v}
    For $\bu \in L^2(\Omega)^2$, we define the vertex-based antiderivative operator as
    $$
    \Phi^\bfv \bu \coloneq \sum_{r\in \ZZ_K} \sprod{\bGamma^\bfv_r}{\bu} \Lambda^{0,r}_\bfv
    $$
    where we remind of the shorthand notation $\Lambda^{0,r}_\bfv$ instead of writing
    $\Lambda^{0,k_r(\bfv)}_{\bs 0}$, the (broken) basis function associated with the vertex $\bfv$ 
    on the patch $k_r(\bfv)$.
\end{definition}

\paragraph{Properties...}
We obtain from \eqref{eq:DivTheta1Hat} and \eqref{eq:DivTheta1}
\begin{equation}
    -\hDiv \check \bTheta^1_{d,\bm 0} = \check\Theta^0_{\bm 0}
    \quad \text{and} \quad
    -\Div \bTheta^{1, r}_{d,\bm 0} = \Theta^{0,r}_\bfv
\end{equation}
where the latter term is a shorthand for
$\Theta^{0,k_r(\bfv)}_{\bi^r(\bfv)}$, the dual function associated with the vertex $\bfv$ 
on the patch $k_r(\bfv)$.

\begin{figure}[ht!]
	\begin{center}
		\resizebox{!}{0.4\textwidth}{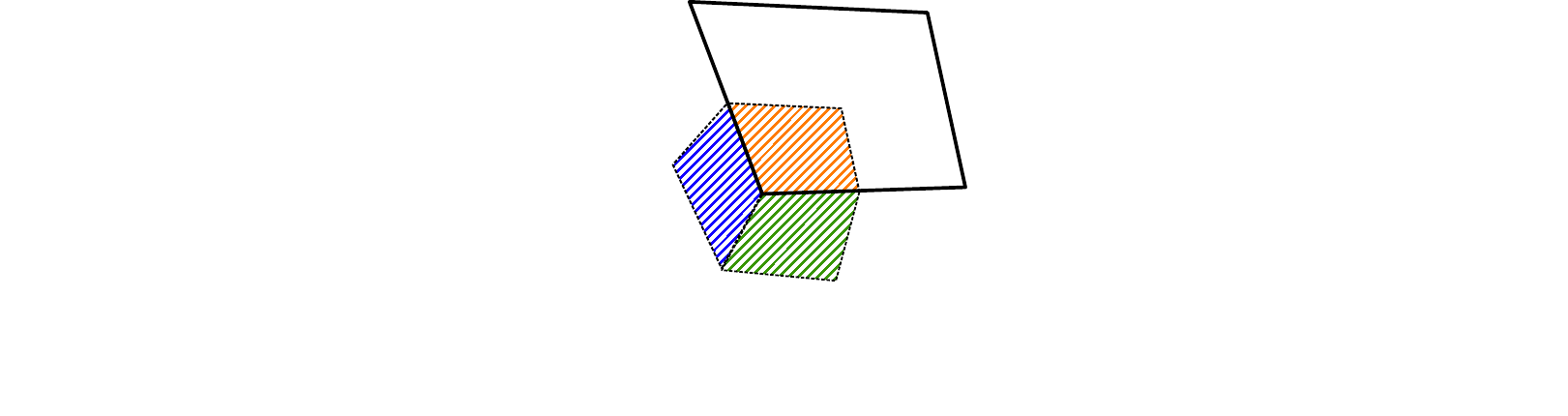}
	\end{center} 

    \caption{
        Sketch of $\bTheta_{1, \bfv}^ {1, s}$ and $\bTheta_{2, \bfv}^ {1, s}$ fields around a vertex.
    }
	\label{fig:sketch_v_fields_vertex}

\end{figure}

\subsection{Edge--vertex correction operators}

\subsubsection{Edge--vertex correction for $V^1_\cc$}

To project onto $V^1_\cc$, we further define an ``edge--vertex'' 
correction operator
$$
\tilde \Pi^1_{e,\bfv} \bu 
	\coloneqq -\sum_{d \in \{\parallel, \perp\}} 
	\nabla^e_d ( P^e_{\bfv} - I^e_{\bfv}) \Phi^{e, \bfv}_{d}(\bu).
$$
that involves antiderivative operators defined as follows.

\begin{definition}[$\Phi^{e,\bfv}_d$]  \label{def:Phi-e-v}
    The edge--vertex correction terms are based on the following antiderivative operators:
    $$
    \Phi^{e,\bfv}_\parallel \coloneqq \Phi^{\bfv}, 
    \quad \Phi^{e,\bfv}_\perp \coloneqq \Phi^{e}_\perp 
    $$
\end{definition}

\subsubsection{Edge--vertex correction for $V^2_\cc$}
\label{sec:edge-vertex-corr-v2}

To project onto $V^2_\cc$, we further define an ``edge--vertex'' 
correction operator
$$
	\tilde \Pi^2_{e,\bfv} f \coloneqq -D^{2, e} (P^e_{\bfv} - I^e_{\bfv}) \Psi^{e, \bfv}(f)
$$
which vanishes on boundary edges and involves antiderivative operators on interior edges, defined as follows.

\begin{definition}[$\Psi^{e,\bfv}$, $\Xi^{e, \bfv, +}$] \label{def:Psi-edge-vertex}
    The edge--vertex-based antiderivative operator is defined on interior edges as
    \begin{equation} \label{eq:Psi-edge-vertex}
    \Psi^{e,\bfv}(f) \coloneqq  \sprod{\Xi^{e, \bfv, +}}{f} \Lambda^{0,+}_{\bfv},
    \end{equation}
    with a function $\Xi^{e, \bfv, +}$ defined as
    \begin{equation} \label{eq:Xi-edge-vertex}
        \Xi^{e, \bfv, +} \coloneqq \sigma^{e,\bfv}
        \sum_{s\in\ZZ_K} \Theta^{2, s}_{\bm 0}.
    \end{equation}
    Here the functions $\Theta^{2, s}_{\bm 0}$ correspond to the 
    $\Theta^{2, k_s}_{\bi}$ defined in \eqref{eq:def_theta_ell_k},
    using here a vertex-based parametrization of the adjacent patches
    as described in Section~\ref{sec:reparametrizations},
    and the coefficient $\sigma^{e,\bfv} \in \{-1, 0, +1\}$ encodes the relative agreement of the edge and vertex parametrizations, 
    see \eqref{eq:sigma-edge-vertex} and Figure~\ref{fig:sketch_sigma_ev}.
\end{definition}

\begin{remark} \label{rem:Xi-e-v-bc}
    If $\bfv$ is an inner vertex, 
    since the traces of $\Theta^{2, s}_{\bm 0}$ and $\Theta^{2, s+1}_{\bm 0}$ coincide on their common edge, and since they are locally supported close to the vertex, their sum $\sum_s \Theta^{2, s}_{\bm 0}$ is in $H_0(\bcurl; \Omega(\bfv))$. 
    
    If $\bfv$ is a boundary vertex and $e$ an interior edge, $\sigma^{e,\bfv}$ and hence $\Xi^{e,\bfv, +}$ is zero which follows 
    immediately from \eqref{eq:sigma-edge-vertex}.    
\end{remark}

\subsection{Definition of the commuting projections}
\label{sec:commuting_projections}

We are now in position to define the projection operators that appear in the 
diagram \eqref{cd}. 

\subsubsection{Projection onto $V^0_\cc$}

On the first space, our projection is of the form
\begin{equation}
\label{Pi0_intro}
\Pi^0 \coloneqq P \Pi^0_\pw : L^2(\Omega) \to V^0_\cc
\end{equation}
where 
$\Pi^0_\pw: L^2(\Omega) \to V^0_\pw$ 
is the patchwise projection defined in 
Section~\eqref{sec:Pipw}, and
$P: V^0_\pw \to V^0_\cc$ is the discrete projection onto the conforming subspace
defined \eqref{eq:splitting_P}.

Obviously this yields a projection onto $V^0_\cc$,
and we note that using the decomposition of $P$ given at
\eqref{eq:P_as_identity_plus_corrections}
$\Pi^0$ can be rewritten
as a patchwise projection plus interface correction terms:
\begin{equation}
\label{Pi0_dec}
\Pi^0 = \Pi^0_\pw + \sum_{e \in \cE} \tilde \Pi^0_e  
        + \sum_{e \in \cE, \bfv \in \cV(e)} \tilde \Pi^0_{e,\bfv} 
        + \sum_{\bfv \in \cV} \tilde \Pi^0_\bfv 
\qquad \text{with} \qquad
\left\{\begin{aligned}
\tilde \Pi^0_e &\coloneqq (P^e - I^e) \Pi^0_\pw
\\[4pt]
\tilde \Pi^0_{e,\bfv} &\coloneqq - (P^e_\bfv - I^e_\bfv) \Pi^0_\pw
\\[4pt]
\tilde \Pi^0_\bfv &\coloneqq (P^\bfv - I^\bfv) \Pi^0_\pw.
\end{aligned}\right.
\end{equation}

\subsubsection{Projection onto $V^1_\cc$}

For the second space, we follow \cite{cps_bounded_2025} and 
consider a projection of the form
\begin{equation}
	\label{Pi1_intro}
	\Pi^1 \coloneqq \Pi^1_\pw
			+ \sum_{e \in \cE} \tilde \Pi^1_e					
					+ \sum_{e \in \cE, \bfv \in \cV(e)} \tilde \Pi^1_{e,\bfv}
						+ \sum_{\bfv \in \cV} \tilde \Pi^1_\bfv
\end{equation}
where we remind that $\Pi^1_\pw$ is the patchwise projection defined 
in Section~\ref{sec:Pipw1}, and the other terms are interface correction operators of the form
\begin{equation}
	\label{tPi1_intro}
	\left\{\begin{aligned}
	\tilde \Pi^1_e \bu &\coloneqq \sum_{d \in \{\parallel, \perp\}} \nabla^e_d (P^e - I^e) \Phi^e_{d}(\bu)
	\\[5pt]
	\tilde \Pi^1_{e,\bfv} \bu &\coloneqq -\sum_{d \in \{\parallel, \perp\}} 
						\nabla^e_d ( P^e_{\bfv} - I^e_{\bfv}) \Phi^{e, \bfv}_{d}(\bu)
	\\
	\tilde \Pi^1_\bfv \bu &\coloneqq \nabla_\pw (P^{\bfv} -  I^{\bfv})\Phi^\bfv(\bu).
	\end{aligned}
\right.
\end{equation}

\subsubsection{Projection onto $V^2_\cc$}

For the last space we define
\begin{equation}
	\label{Pi2_intro}
	\Pi^2 \coloneqq \Pi^2_\pw
			+ \sum_{e \in \cE} \tilde \Pi^2_e
						+ \sum_{\bfv \in \cV, e \in \cE(\bfv)} \tilde \Pi^2_{e,\bfv}
\end{equation}
where we remind that $\Pi^2_\pw$ is the patchwise projection defined 
in Section~\ref{sec:Pipw2}, and the other terms are interface correction operators
of the form
\begin{equation}
	\label{tPi2_intro}
	\left\{\begin{aligned}
	\tilde \Pi^2_e f &\coloneqq D^{2,e} (P^e - I^e) \Psi^e(f)
	\\
	\tilde \Pi^2_{e,\bfv} f &\coloneqq -D^{2, e} (P^e_{\bfv} - I^e_{\bfv}) \Psi^{e, \bfv}(f)
	\\
	(\tilde \Pi^2_\bfv f &\coloneqq 0).
	\end{aligned}
\right.
\end{equation}



%% file: img/Gamma_parallel.pdf_tex
\begingroup%
  \makeatletter%
  \providecommand\color[2][]{%
    \errmessage{(Inkscape) Color is used for the text in Inkscape, but the package 'color.sty' is not loaded}%
    \renewcommand\color[2][]{}%
  }%
  \providecommand\transparent[1]{%
    \errmessage{(Inkscape) Transparency is used (non-zero) for the text in Inkscape, but the package 'transparent.sty' is not loaded}%
    \renewcommand\transparent[1]{}%
  }%
  \providecommand\rotatebox[2]{#2}%
  \newcommand*\fsize{\dimexpr\f@size pt\relax}%
  \newcommand*\lineheight[1]{\fontsize{\fsize}{#1\fsize}\selectfont}%
  \ifx\svgwidth\undefined%
    \setlength{\unitlength}{898.1731332bp}%
    \ifx\svgscale\undefined%
      \relax%
    \else%
      \setlength{\unitlength}{\unitlength * \real{\svgscale}}%
    \fi%
  \else%
    \setlength{\unitlength}{\svgwidth}%
  \fi%
  \global\let\svgwidth\undefined%
  \global\let\svgscale\undefined%
  \makeatother%
  \begin{picture}(1,0.18687953)%
    \lineheight{1}%
    \setlength\tabcolsep{0pt}%
    \put(0,0){\includegraphics[width=\unitlength,page=1]{Gamma_parallel.pdf}}%
    \put(0.01360962,0.16405463){\makebox(0,0)[lt]{\lineheight{1.25}\smash{\begin{tabular}[t]{l}\textbf{\Large $k_-$}\end{tabular}}}}%
    \put(0.25658152,0.16464509){\makebox(0,0)[lt]{\lineheight{1.25}\smash{\begin{tabular}[t]{l}\textbf{\Large $k_+$}\end{tabular}}}}%
    \put(0.03575165,0.0893622){\makebox(0,0)[lt]{\lineheight{1.25}\smash{\begin{tabular}[t]{l}\textbf{$1$}\end{tabular}}}}%
    \put(0.00622894,0.05688721){\makebox(0,0)[lt]{\lineheight{1.25}\smash{\begin{tabular}[t]{l}\textbf{$2$}\end{tabular}}}}%
    \put(0.24122971,0.09024786){\makebox(0,0)[lt]{\lineheight{1.25}\smash{\begin{tabular}[t]{l}\textbf{$2$}\end{tabular}}}}%
    \put(0.27045716,0.05806811){\makebox(0,0)[lt]{\lineheight{1.25}\smash{\begin{tabular}[t]{l}\textbf{$1$}\end{tabular}}}}%
    \put(0.13612886,0.0058129){\makebox(0,0)[lt]{\lineheight{1.25}\smash{\begin{tabular}[t]{l}\textbf{\LARGE $\Omega(e)$}\end{tabular}}}}%
    \put(0.14793794,0.1581501){\makebox(0,0)[lt]{\lineheight{1.25}\smash{\begin{tabular}[t]{l}\textbf{$e$}\end{tabular}}}}%
    \put(0.07590253,0.12803693){\makebox(0,0)[lt]{\lineheight{1.25}\smash{\begin{tabular}[t]{l}\textbf{\Large $\mathrm{supp} \bGamma^{e,-}_{\parallel, i}$}\end{tabular}}}}%
    \put(0,0){\includegraphics[width=\unitlength,page=2]{Gamma_parallel.pdf}}%
    \put(0.31974278,0.16405463){\makebox(0,0)[lt]{\lineheight{1.25}\smash{\begin{tabular}[t]{l}\textbf{\Large $k_-$}\end{tabular}}}}%
    \put(0.56271472,0.16464509){\makebox(0,0)[lt]{\lineheight{1.25}\smash{\begin{tabular}[t]{l}\textbf{\Large $k_+$}\end{tabular}}}}%
    \put(0.34188479,0.0893622){\makebox(0,0)[lt]{\lineheight{1.25}\smash{\begin{tabular}[t]{l}\textbf{$1$}\end{tabular}}}}%
    \put(0.31236211,0.05688721){\makebox(0,0)[lt]{\lineheight{1.25}\smash{\begin{tabular}[t]{l}\textbf{$2$}\end{tabular}}}}%
    \put(0.54854382,0.09024786){\makebox(0,0)[lt]{\lineheight{1.25}\smash{\begin{tabular}[t]{l}\textbf{$2$}\end{tabular}}}}%
    \put(0.57718082,0.05806811){\makebox(0,0)[lt]{\lineheight{1.25}\smash{\begin{tabular}[t]{l}\textbf{$1$}\end{tabular}}}}%
    \put(0.43990025,0.00404154){\makebox(0,0)[lt]{\lineheight{1.25}\smash{\begin{tabular}[t]{l}\textbf{\LARGE $\Omega(e)$}\end{tabular}}}}%
    \put(0.45407115,0.1581501){\makebox(0,0)[lt]{\lineheight{1.25}\smash{\begin{tabular}[t]{l}\textbf{$e$}\end{tabular}}}}%
    \put(0.47798453,0.12597033){\makebox(0,0)[lt]{\lineheight{1.25}\smash{\begin{tabular}[t]{l}\textbf{\Large $\mathrm{supp} \bGamma^{e,+}_{\parallel, i}$}\end{tabular}}}}%
    \put(0,0){\includegraphics[width=\unitlength,page=3]{Gamma_parallel.pdf}}%
  \end{picture}%
\endgroup%

%% file: img/Gamma_perp.pdf_tex
\begingroup%
  \makeatletter%
  \providecommand\color[2][]{%
    \errmessage{(Inkscape) Color is used for the text in Inkscape, but the package 'color.sty' is not loaded}%
    \renewcommand\color[2][]{}%
  }%
  \providecommand\transparent[1]{%
    \errmessage{(Inkscape) Transparency is used (non-zero) for the text in Inkscape, but the package 'transparent.sty' is not loaded}%
    \renewcommand\transparent[1]{}%
  }%
  \providecommand\rotatebox[2]{#2}%
  \newcommand*\fsize{\dimexpr\f@size pt\relax}%
  \newcommand*\lineheight[1]{\fontsize{\fsize}{#1\fsize}\selectfont}%
  \ifx\svgwidth\undefined%
    \setlength{\unitlength}{894.85046099bp}%
    \ifx\svgscale\undefined%
      \relax%
    \else%
      \setlength{\unitlength}{\unitlength * \real{\svgscale}}%
    \fi%
  \else%
    \setlength{\unitlength}{\svgwidth}%
  \fi%
  \global\let\svgwidth\undefined%
  \global\let\svgscale\undefined%
  \makeatother%
  \begin{picture}(1,0.18757343)%
    \lineheight{1}%
    \setlength\tabcolsep{0pt}%
    \put(0,0){\includegraphics[width=\unitlength,page=1]{Gamma_perp.pdf}}%
    \put(0.01366016,0.16466379){\makebox(0,0)[lt]{\lineheight{1.25}\smash{\begin{tabular}[t]{l}\textbf{\Large $k_-$}\end{tabular}}}}%
    \put(0.25753423,0.16525644){\makebox(0,0)[lt]{\lineheight{1.25}\smash{\begin{tabular}[t]{l}\textbf{\Large $k_+$}\end{tabular}}}}%
    \put(0.0358844,0.08969401){\makebox(0,0)[lt]{\lineheight{1.25}\smash{\begin{tabular}[t]{l}\textbf{$1$}\end{tabular}}}}%
    \put(0.00625207,0.05709844){\makebox(0,0)[lt]{\lineheight{1.25}\smash{\begin{tabular}[t]{l}\textbf{$2$}\end{tabular}}}}%
    \put(0.24212542,0.09058296){\makebox(0,0)[lt]{\lineheight{1.25}\smash{\begin{tabular}[t]{l}\textbf{$2$}\end{tabular}}}}%
    \put(0.2714614,0.05828373){\makebox(0,0)[lt]{\lineheight{1.25}\smash{\begin{tabular}[t]{l}\textbf{$1$}\end{tabular}}}}%
    \put(0.13663432,0.00583448){\makebox(0,0)[lt]{\lineheight{1.25}\smash{\begin{tabular}[t]{l}\textbf{\LARGE $\Omega(e)$}\end{tabular}}}}%
    \put(0.14848725,0.15873732){\makebox(0,0)[lt]{\lineheight{1.25}\smash{\begin{tabular}[t]{l}\textbf{$e$}\end{tabular}}}}%
    \put(0.1447014,0.12809328){\makebox(0,0)[lt]{\lineheight{1.25}\smash{\begin{tabular}[t]{l}\textbf{\Large $\mathrm{supp} \bGamma^{e,-}_{\perp, i}$}\end{tabular}}}}%
    \put(0,0){\includegraphics[width=\unitlength,page=2]{Gamma_perp.pdf}}%
    \put(0.32093002,0.16466379){\makebox(0,0)[lt]{\lineheight{1.25}\smash{\begin{tabular}[t]{l}\textbf{\Large $k_-$}\end{tabular}}}}%
    \put(0.56480414,0.16525644){\makebox(0,0)[lt]{\lineheight{1.25}\smash{\begin{tabular}[t]{l}\textbf{\Large $k_+$}\end{tabular}}}}%
    \put(0.34315424,0.08969401){\makebox(0,0)[lt]{\lineheight{1.25}\smash{\begin{tabular}[t]{l}\textbf{$1$}\end{tabular}}}}%
    \put(0.31352194,0.05709844){\makebox(0,0)[lt]{\lineheight{1.25}\smash{\begin{tabular}[t]{l}\textbf{$2$}\end{tabular}}}}%
    \put(0.55058062,0.09058296){\makebox(0,0)[lt]{\lineheight{1.25}\smash{\begin{tabular}[t]{l}\textbf{$2$}\end{tabular}}}}%
    \put(0.57932395,0.05828373){\makebox(0,0)[lt]{\lineheight{1.25}\smash{\begin{tabular}[t]{l}\textbf{$1$}\end{tabular}}}}%
    \put(0.44153364,0.00405655){\makebox(0,0)[lt]{\lineheight{1.25}\smash{\begin{tabular}[t]{l}\textbf{\LARGE $\Omega(e)$}\end{tabular}}}}%
    \put(0.45575716,0.15873732){\makebox(0,0)[lt]{\lineheight{1.25}\smash{\begin{tabular}[t]{l}\textbf{$e$}\end{tabular}}}}%
    \put(0.50198358,0.12643808){\makebox(0,0)[lt]{\lineheight{1.25}\smash{\begin{tabular}[t]{l}\textbf{\Large $\mathrm{supp} \bGamma^{e,+}_{\perp, i}$}\end{tabular}}}}%
    \put(0,0){\includegraphics[width=\unitlength,page=3]{Gamma_perp.pdf}}%
  \end{picture}%
\endgroup%

%% file: img/Gamma_v.pdf_tex
\begingroup%
  \makeatletter%
  \providecommand\color[2][]{%
    \errmessage{(Inkscape) Color is used for the text in Inkscape, but the package 'color.sty' is not loaded}%
    \renewcommand\color[2][]{}%
  }%
  \providecommand\transparent[1]{%
    \errmessage{(Inkscape) Transparency is used (non-zero) for the text in Inkscape, but the package 'transparent.sty' is not loaded}%
    \renewcommand\transparent[1]{}%
  }%
  \providecommand\rotatebox[2]{#2}%
  \newcommand*\fsize{\dimexpr\f@size pt\relax}%
  \newcommand*\lineheight[1]{\fontsize{\fsize}{#1\fsize}\selectfont}%
  \ifx\svgwidth\undefined%
    \setlength{\unitlength}{777.48756228bp}%
    \ifx\svgscale\undefined%
      \relax%
    \else%
      \setlength{\unitlength}{\unitlength * \real{\svgscale}}%
    \fi%
  \else%
    \setlength{\unitlength}{\svgwidth}%
  \fi%
  \global\let\svgwidth\undefined%
  \global\let\svgscale\undefined%
  \makeatother%
  \begin{picture}(1,0.26413492)%
    \lineheight{1}%
    \setlength\tabcolsep{0pt}%
    \put(0,0){\includegraphics[width=\unitlength,page=1]{Gamma_v.pdf}}%
    \put(0.48720171,0.00220333){\makebox(0,0)[lt]{\lineheight{1.25}\smash{\begin{tabular}[t]{l}\textbf{{\LARGE $\Omega(\bfv)$}}\end{tabular}}}}%
    \put(0.56408059,0.23489496){\makebox(0,0)[lt]{\lineheight{1.25}\smash{\begin{tabular}[t]{l}\textbf{\Large $k_0$}\end{tabular}}}}%
    \put(0.41155831,0.21407644){\makebox(0,0)[lt]{\lineheight{1.25}\smash{\begin{tabular}[t]{l}\textbf{\Large $k_1$}\end{tabular}}}}%
    \put(0.55549979,0.04291887){\makebox(0,0)[lt]{\lineheight{1.25}\smash{\begin{tabular}[t]{l}\textbf{\Large $k_2$}\end{tabular}}}}%
    \put(0.52630039,0.14817632){\makebox(0,0)[lt]{\lineheight{1.25}\smash{\begin{tabular}[t]{l}\textbf{$1$}\end{tabular}}}}%
    \put(0.47614239,0.18269747){\makebox(0,0)[lt]{\lineheight{1.25}\smash{\begin{tabular}[t]{l}\textbf{$2$}\end{tabular}}}}%
    \put(0.45906289,0.17843127){\makebox(0,0)[lt]{\lineheight{1.25}\smash{\begin{tabular}[t]{l}\textbf{$1$}\end{tabular}}}}%
    \put(0.45615389,0.10573593){\makebox(0,0)[lt]{\lineheight{1.25}\smash{\begin{tabular}[t]{l}\textbf{$2$}\end{tabular}}}}%
    \put(0.47162567,0.09680409){\makebox(0,0)[lt]{\lineheight{1.25}\smash{\begin{tabular}[t]{l}\textbf{$1$}\end{tabular}}}}%
    \put(0.52566725,0.12930795){\makebox(0,0)[lt]{\lineheight{1.25}\smash{\begin{tabular}[t]{l}\textbf{$2$}\end{tabular}}}}%
    \put(0,0){\includegraphics[width=\unitlength,page=2]{Gamma_v.pdf}}%
    \put(0.51817038,0.2028654){\makebox(0,0)[lt]{\lineheight{1.25}\smash{\begin{tabular}[t]{l}\textbf{$\mathrm{supp} \bTheta^{1, 0}_{2, \bfv}$}\end{tabular}}}}%
    \put(0.53132336,0.07285292){\makebox(0,0)[lt]{\lineheight{1.25}\smash{\begin{tabular}[t]{l}\textbf{$\mathrm{supp} \bTheta^{1, 2}_{2, \bfv}$}\end{tabular}}}}%
    \put(0.37702903,0.16895894){\makebox(0,0)[lt]{\lineheight{1.25}\smash{\begin{tabular}[t]{l}\textbf{$\mathrm{supp} \bTheta^{1, 1}_{2, \bfv}$}\end{tabular}}}}%
    \put(0,0){\includegraphics[width=\unitlength,page=3]{Gamma_v.pdf}}%
    \put(0.12234328,0.00220333){\makebox(0,0)[lt]{\lineheight{1.25}\smash{\begin{tabular}[t]{l}\textbf{{\LARGE $\Omega(\bfv)$}}\end{tabular}}}}%
    \put(0.19922213,0.23489496){\makebox(0,0)[lt]{\lineheight{1.25}\smash{\begin{tabular}[t]{l}\textbf{\Large $k_0$}\end{tabular}}}}%
    \put(0.04669985,0.21407644){\makebox(0,0)[lt]{\lineheight{1.25}\smash{\begin{tabular}[t]{l}\textbf{\Large $k_1$}\end{tabular}}}}%
    \put(0.19064132,0.04291887){\makebox(0,0)[lt]{\lineheight{1.25}\smash{\begin{tabular}[t]{l}\textbf{\Large $k_2$}\end{tabular}}}}%
    \put(0.16144196,0.14817632){\makebox(0,0)[lt]{\lineheight{1.25}\smash{\begin{tabular}[t]{l}\textbf{$1$}\end{tabular}}}}%
    \put(0.11128395,0.18269747){\makebox(0,0)[lt]{\lineheight{1.25}\smash{\begin{tabular}[t]{l}\textbf{$2$}\end{tabular}}}}%
    \put(0.09420445,0.17843127){\makebox(0,0)[lt]{\lineheight{1.25}\smash{\begin{tabular}[t]{l}\textbf{$1$}\end{tabular}}}}%
    \put(0.09129545,0.10573593){\makebox(0,0)[lt]{\lineheight{1.25}\smash{\begin{tabular}[t]{l}\textbf{$2$}\end{tabular}}}}%
    \put(0.10676724,0.09680409){\makebox(0,0)[lt]{\lineheight{1.25}\smash{\begin{tabular}[t]{l}\textbf{$1$}\end{tabular}}}}%
    \put(0.16080881,0.12930795){\makebox(0,0)[lt]{\lineheight{1.25}\smash{\begin{tabular}[t]{l}\textbf{$2$}\end{tabular}}}}%
    \put(0,0){\includegraphics[width=\unitlength,page=4]{Gamma_v.pdf}}%
    \put(0.1533119,0.20286539){\makebox(0,0)[lt]{\lineheight{1.25}\smash{\begin{tabular}[t]{l}\textbf{$\mathrm{supp} \bTheta^{1, 0}_{1, \bfv}$}\end{tabular}}}}%
    \put(0.16646491,0.07285291){\makebox(0,0)[lt]{\lineheight{1.25}\smash{\begin{tabular}[t]{l}\textbf{$\mathrm{supp} \bTheta^{1, 2}_{1, \bfv}$}\end{tabular}}}}%
    \put(0.01217059,0.16895895){\makebox(0,0)[lt]{\lineheight{1.25}\smash{\begin{tabular}[t]{l}\textbf{$\mathrm{supp} \bTheta^{1, 1}_{1, \bfv}$}\end{tabular}}}}%
  \end{picture}%
\endgroup%

%% file: sections/results.tex
\section{Main results}
\label{sec:results}

Let us state our main result.
A proof will be given at the end of this section, after the main properties
of the different patchwise projections and correction operators have been listed.
Recall the patch extension $E_k(S^k_\bi)$, the overlapping edge and vertex domains
$E_\cE(S^k_\bi)$ and $E_\cV(S^k_\bi)$, and the maximal extension
$E_h(S^k_\bi)$ from Definitions~\ref{def:support_extension} and
\ref{def:local_domains}, which are needed
to formulate the local stability result.


\begin{theorem}\label{thm:main}
    Let the multipatch geometry satisfy the assumptions of
    Section~\ref{sec:geom}, and let the univariate spaces satisfy
    Assumptions~\ref{ass:primal_basis} and~\ref{ass:dual_basis}.
    Then the operators $\Pi^\ell$ defined in Section~\ref{sec:commuting_projections} are projection operators onto $V^\ell_\cc$ and commute with the differential operators, in the sense that 
    \begin{equation}
        \label{cp-grad}
        \Pi^1 \nabla \phi = \nabla \Pi^0 \phi,
        \qquad \phi \in H^1(\Omega),
    \end{equation}
    and
    \begin{equation}
        \label{cp-curl}
        \Pi^2 \curl \bu = \curl \Pi^1 \bu,
        \qquad \bu \in H(\curl;\Omega).
    \end{equation}
    Furthermore, they are locally stable in the sense that for any patch $k \in \cK$ and index $\bi \in \bcI^0$, the estimate
    \begin{equation}
        \Norm{ \Pi^\ell u}_{L^2(S^k_\bi)} \le C \Norm{u}_{L^2(E_h(S^k_\bi))},
        \qquad u \in L^2(\Omega),
    \end{equation}
    holds on the basis support $S^k_\bi$, with a constant $C$ that depends only on the parameters
    $\kappa_1, \dots, \kappa_{\thekappa}$ introduced in Section~\ref{sec:broken_multi-patch_spaces}.
    Note that here $u$ is vector-valued for $\ell=1$ and scalar-valued otherwise.
\end{theorem}

\subsection{Lemmas for the main proof}
\label{sec:lemmas}

We first list all the lemmas that are needed for the proof of theorem~\ref{thm:main}.
These are proven later in Section~\ref{sec:proofs}, unless the proof is a few lines and is given here.
We start with the lemmas for the local stability property.

\begin{lemma}\label{lem:stabPi0}
    $\Pi^0$ is locally stable in the sense that for $k \in \cK$ and $\bi \in \bcI^0$, we have
    \begin{equation}
        \norm{\Pi^0 \phi}_{L^2(S^k_\bi)} \leq C \norm{\phi}_{L^2(E_h(S^k_\bi))}
        \quad \forall \phi \in L^2(\Omega).
    \end{equation}
    Furthermore, it is a projection onto $V^0_\cc$.
\end{lemma}
\noindent $\Pi^0$ is the same operator as in \cite{cps_bounded_2025} where the stability
is stated in Lemma 7.1. The proof does not use the stricter assumptions on the geometry,
that were made in this previous paper, and so it is valid under our assumptions from 
Section \ref{sec:geom}.
Note that the projection property follows simply from the
fact that $P:V^0_\pw \rightarrow V^0_\cc$ is a projection and $\Pi^0_\pw$ as well
(see Lemma~\ref{lem:projPiPw}).

\begin{lemma}\label{lem:stability_ingredients}
    For $\ell\in\{1,2\}$ and $g\in\{e,\bfv,(e,\bfv)\}$, the patchwise projections $\Pi^\ell_\pw$
    and correction operators $\tPi^\ell_g$ are locally stable in the sense that,
    for $k\in\cK$ and $\bi\in\bcI^0$, we have
    \begin{align}
        \norm{\Pi^\ell_\pw u}_{L^2(S^k_\bi)}
        &\leq C\norm{u}_{L^2(E_h(S^k_\bi))},
        \qquad
        \norm{\tPi^\ell_g u}_{L^2(S^k_\bi)}
        \leq C\norm{u}_{L^2(E_h(S^k_\bi))}
    \end{align}
    for every scalar- or vector-valued $u\in L^2(\Omega)$, as appropriate.
\end{lemma}
\begin{proof}
    The local stability of the patchwise projections $\Pi^\ell_\pw$ is shown in 
    Lemmas~\ref{lem:stabPiOnePw} and \ref{lem:stabPiTwoPw}. 
    The estimates on edge and vertex supports are proven in
    Lemmas~\ref{lem:stabPiOneE} – \ref{lem:stabPiOneEV} and 
    \ref{lem:stabPiTwoE} – \ref{lem:stabPiTwoEV}.
    Since $E_k(S^k_\bi)\subset E_h(S^k_\bi)$, the patchwise estimates have
    the asserted form. If an edge, vertex, or edge--vertex correction meets $S^k_\bi$, its
    corresponding stability domain $E_e(S^e_j)$ or $S^\bfv$ is contained in
    $E_h(S^k_\bi)$ by Definition~\ref{def:local_domains}. Combining the cited
    estimates over the uniformly bounded number of overlapping supports and
    adjacent patches proves the result.
\end{proof}

We move on to the lemmas for the projection property.

\begin{restatable}%
    {lemma}{projPiPw}
    \label{lem:projPiPw}
    For $\ell \in \{0, 1, 2\}$,
    $\Pi^\ell_\pw$ is a projection onto $V^\ell_\pw$.
\end{restatable}


\begin{restatable}%
    {lemma}{projTPi}
    \label{lem:projTPi}
    For $\ell \in \{1, 2\}$ and $g\in\{e,\bfv,(e,\bfv)\}$,
    the interface correction operators $\tilde{\Pi}^\ell_g$
    vanish on $V^\ell_\cc$.
\end{restatable}

\begin{restatable}[conforming range of $\Pi^1$]%
    {lemma}{rangePiOne}
    \label{lem:rangePiOne}
    The operator $\Pi^1$ maps to the curl-conforming space $V^1_\cc$.
\end{restatable}
\noindent The three lemmas above will be proven in Section~\ref{sec:proof_proj}.
The following ones will be useful to prove the commuting property.
First the commutativity of the patchwise projections:

\begin{restatable}%
    {lemma}{commPiPw}
    \label{lem:commPiPw}
The patchwise projection operators satisfy
\begin{equation}\label{eq:CommPiPw1}
\nabla_\pw \Pi^0_\pw \phi = \Pi^1_\pw \nabla \phi
\quad 
\text{ for all } ~  \phi \in H^1(\Omega),
\end{equation}
and 
\begin{equation}\label{eq:CommPiPw2}
\curl_\pw \Pi^1_\pw \bu = \Pi^2_\pw \curl \bu
\quad 
\text{ for all } ~ \bu \in H(\curl;\Omega).
\end{equation}
\end{restatable}
\noindent Regarding the commutativity of the correction operators, the following holds.


\begin{restatable}%
    {lemma}{commTPi}
    \label{lem:commTPi}
    For $g\in\{e,\bfv,(e,\bfv)\}$,
    the interface correction operators satisfy
    \begin{equation}\label{eq:commTPi1}
    \nabla_\pw \tilde{\Pi}^0_g \phi = \tilde{\Pi}^1_g \nabla \phi
    \quad 
    \text{ for all } ~  \phi \in H^1(\Omega),    
    \end{equation}
    and 
    \begin{equation}\label{eq:commTPi2}
    \curl_\pw \tilde{\Pi}^1_g \bu = \tilde{\Pi}^2_g \curl \bu
    \quad 
    \text{ for all } ~ \bu \in H(\curl;\Omega).
    \end{equation}
\end{restatable}
\noindent These two lemmas will be proven in Section~\ref{sec:proof_comm}.


\subsection{Proof of the main theorem}

We decompose the proof into different parts.

\paragraph{Proof of the local stability.}
The local stability of $\Pi^0$ comes from Lemma~\ref{lem:stabPi0}.
From Lemma~\ref{lem:stability_ingredients}, we have local stability for all
ingredients of $\Pi^\ell$, $\ell\in\{1,2\}$, on the common domain
$E_h(S^k_\bi)$. Since only a uniformly bounded number of edge, vertex, and
edge--vertex corrections have support intersecting $S^k_\bi$, summing these
estimates proves the assertion.

\paragraph{Proof of the projection property.}
For $\ell = 0$, the fact that $\Pi^0 = P\Pi^0_\pw$ is a projection onto 
$V^0_\cc$ is easily inferred from the projection properties 
of $\Pi^0_\pw$ (onto the patchwise space $V^0_\pw$) and $P$ (onto its conforming subspace).
For $\ell = 1$, the range property follows from Lemma~\ref{lem:rangePiOne}
and the projection property 
($\Pi^1 \bu = \bu$ for all $\bu \in V^1_\cc$) 
follows from Lemmas~\ref{lem:projPiPw} and \ref{lem:projTPi}.
For $\ell = 2$, the range property and the equality $\Pi^2 f = f$ for all $f \in V^2_\cc$ 
follows from Lemmas~\ref{lem:projPiPw} and \ref{lem:projTPi} as well.

\paragraph{Proof of the commuting property.}
Using the form 
$\Pi^\ell = \Pi^\ell_\pw 
    + \sum_{e} \tilde{\Pi}^\ell_e
    + \sum_{\bfv} \tilde{\Pi}^\ell_\bfv
    + \sum_{e, \bfv} \tilde{\Pi}^\ell_{e,\bfv}$
of the projection operators and 
Lemmas~\ref{lem:commPiPw}--\ref{lem:commTPi}, we obtain
$$
\nabla_\pw \Pi^0 \phi = \Pi^1 \nabla \phi 
$$
and 
$$
\curl_\pw \Pi^1 \bu = \Pi^2 \curl \bu.
$$
The result then follows from the fact that $\Pi^0$ (resp. $\Pi^1$)
maps into the conforming space $V^0_\cc$ (resp. $V^1_\cc$),
where the patchwise gradient (resp. curl) coincides with the regular one. 
For $\Pi^0$, this is due to $P$ being a conforming projection 
(Lemma~\ref{lem:proj_P}) and for $\Pi^1$ it is shown in Lemma~\ref{lem:rangePiOne}.\qed

%% file: sections/proofs.tex
\section{Proofs of the intermediate results}
\label{sec:proofs}

We now prove the lemmas stated in Section~\ref{sec:lemmas}.

\subsection{Proofs of local stability estimates}
\label{subsec:loc_stab_est}

The stability of $\Pi^0$ (Lemma~\ref{lem:stabPi0}) can be proven exactly as in
\cite{cps_bounded_2025} since the definition is the same
and the assumption on the geometry from this article is not used
in the proof. 

We move on to $\Pi^1$, where
we start by proving locality properties of the different ingredients in Section~\ref{subsec:loc_pi1}, 
provide stability estimates of the dual fields in Section~\ref{subsec:dual_field_pi1},
and conclude with the stability of the ingredients of $\Pi^1$ in Section~\ref{subsec:stab_pi1}.
In total, this shows Lemma~\ref{lem:stability_ingredients} for $\ell=1$.

\subsubsection{Locality of $\Pi^1$}
\label{subsec:loc_pi1}
\begin{lemma}[Locality of $\Pi^1_k$]\label{lem:Pi^1_k_locality}
    For every $k\in\cK$, $\bi\in\bcI^0$, and $\bu\in L^2(\Omega)^2$, we have
    \begin{equation}
        \left.\Pi^{1}_k(\bu)\right|_{S^k_\bi}
        = \left.\Pi^1_k\bigl(\bu\chi_{E_k(S^k_\bi)}\bigr)\right|_{S^k_\bi}.
    \end{equation}
    Here, $S^k_\bi$ is the basis function support defined in \eqref{eq:Ski}, and
    $E_k(S^k_\bi)$ is its extension from
    Definition~\ref{def:support_extension}.

    \begin{proof}

        By definition of $ \Pi^1_k$, we have for $\bi = (i,j)$ 
        \begin{equation} \label{pi_k_def}
             \left. \Pi^1_k(\bu) \right|_{S^k_\bi} = \sum_{d \in \{1,2\}} \nabla^k_d
             \sum_{(m,n) \sim (i,j)} \langle \bTheta^{1,k}_{d,(m,n)},\bu\rangle
             \Lambda^{0,k}_{(m,n)},
        \end{equation}
        where we remind that $(m,n) \sim (i,j)$ is the relation in Definition~\ref{def:support_extension}.
        We work on the logical patch and write
        $\hat\bu=(\cF_k^1)^{-1}(\bu|_{\Omega_k})$.
%
        Looking at the case $d=1$, we use the pushforward identity \eqref{eq:PushforwardInnerProduct11} and the supports of \eqref{eq:support_Theta1_hat} to write
        \begin{align}
            \langle  \bTheta^{1,k}_{1, (m,n)}, \bu \rangle 
            =& \langle\check\bTheta^1_{1,(m,n)},\hat\bu\rangle_{L^2(\hat\Omega)}
            = \int_0^{b_m} \int_{a_n}^{b_n} \bar\theta_m(x_1) \theta_n(x_2) \hat\bu_1(x_1, x_2) \, \dd x_2 \dd x_1 \\
            =& \underbrace{\int_{\underline a_i}^{b_m} \int_{a_n}^{b_n} \bar\theta_m(x_1) \theta_n(x_2) \hat\bu_1(x_1, x_2) \, \dd x_2 \dd x_1}_{\eqqcolon \gamma_{m, n}(\bu)} 
            + \underbrace{\int_{a_n}^{b_n} \theta_n(x_2) \int_0^{\underline a_i} \hat\bu_1(x_1, x_2) \, \dd x_1 \dd x_2}_{ \eqqcolon \nu_n(\bu)},
            \label{eq:integral_split} 
        \end{align}
        where $\underline a_i = \min_{m \sim i} a_m$.
        The first term $\gamma_{m,n}$ only depends on the values of $\bu$ on
        $ E_k( S_{\bi})$.
        The contribution of the second term $\nu_n$ vanishes when inserted into
        \eqref{pi_k_def}:
          \begin{align}
      \nabla_1^k
      \sum_{(m,n)\sim(i,j)}
      \nu_n(\bu)\Lambda^{0,k}_{(m,n)}
      =
      \cF_k^1
      \left[
         \partial_1
            \underbrace{\left(\sum_{m\sim i}\lambda^0_m\right)}_{=1\text{ on }s_i}
            \left(\sum_{n\sim j}\nu_n(\bu)\lambda^0_n\right) \be_1
      \right]
      =0.
      \label{eq:nabla_cancel_Pi_k}
  \end{align}

     The case $d=2$ follows by exchanging the two
        coordinate directions, which concludes the proof.
    \end{proof}
\end{lemma}

  \begin{lemma}[Locality of $\tilde\Pi^1_e$]
  \label{lem:Pi^1_e_locality}
      For every $e\in\cE$, $k\in\cK(e)$, $i\in\{0,\dots,n\}$, and
      $\bu\in L^2(\Omega)^2$, we have
      \begin{equation}
          \left.\tilde\Pi^1_e(\bu)\right|_{S^k_{e,i}}
          =
          \left.
          \tilde\Pi^1_e
          \bigl(\bu\chi_{E_e(S^e_i)}\bigr)
          \right|_{S^k_{e,i}}.
      \end{equation}
      Here, $S^k_{e,i}$ is the patch-local support close to an edge defined in
      \eqref{eq:support_edge_basis}, $S^e_i$ is its multipatch counterpart
      from \eqref{eq:def_Sei}, and $E_e(S^e_i)$ is the extension from
      Definition~\ref{def:support_extension}.

      \begin{proof}
          If $e$ is a boundary edge, then $P^e=I^e$ 
          and
          hence $\tilde\Pi^1_e=0$. We may therefore assume that $e$ is an
          interior edge and use the edge-based parametrization.

          By Definitions~\eqref{eq:tPi1_e} and \ref{def:Phi-e-d} of $\tilde\Pi^1_e$ and $\Phi^e_d$, we have
          \begin{align}
              \tilde\Pi^1_e(\bu)
              =
              \sum_{d\in\{\parallel,\perp\}}
              \nabla_d^e
              \sum_{l\in\{-,+\}}\sum_{m=0}^n
              \left\langle\bGamma^{e,l}_{d,m},\bu\right\rangle
              (P^e-I^e)\Lambda^{0,l}_{e,m}.
          \end{align}

          From \eqref{eq:def-Pe}, \eqref{eq:def-Ie}, and \eqref{eq:Lambda_e},
          we obtain
          \begin{equation}
              (P^e-I^e)\Lambda^{0,-}_{e,m}=\Lambda^{0,+}_{e,m},
              \qquad
              (P^e-I^e)\Lambda^{0,+}_{e,m}=-\Lambda^{0,+}_{e,m}.
              \label{eq:Pe-Ie}
          \end{equation}
          Consequently, $\tilde\Pi^1_e(\bu)$ is only supported on $\Omega_+$,
          and the assertion is immediate on $S^-_{e,i}$. On $S^+_{e,i}$,
          we write
          \begin{equation}
              \left.\tilde\Pi^1_e(\bu)\right|_{S^+_{e,i}}
              =
              \sum_{d\in\{\parallel,\perp\}}
              \nabla_d^e
              \sum_{m\sim i}
              \left\langle
                  \bGamma^{e,-}_{d,m}-\bGamma^{e,+}_{d,m},
                  \bu
              \right\rangle
              \Lambda^{0,+}_{e,m},
              \label{eq:expr_Pi^1_e_plus}
          \end{equation}
          where the relation $\sim$ is defined in
          \eqref{eq:def_relation_sim_1D}.
          We first consider $d=\parallel$ and write
          $
              \hat\bu^\pm
              =(\cF_\pm^1)^{-1}(\bu|_{\Omega_\pm}).
          $
          By \eqref{eq:PushforwardInnerProduct11} and
          Definition~\ref{def:Gamma-edge-parallel}, using the supports from \eqref{eq:support_Theta1_hat}, we calculate
          \begin{align}
              \left\langle
                  \bGamma^{e,-}_{\parallel,m},\bu
              \right\rangle
              &=
              \int_0^{b_m}\int_{a_0}^{b_0}
              \bar\theta_m(x_1)\theta_0(x_2)
              \hat\bu^-_1(x_1,x_2)
              \,\dd x_2\dd x_1,
              \\
              \left\langle
                  \bGamma^{e,+}_{\parallel,m},\bu
              \right\rangle
              &=
              \int_{a_0}^{b_0}\int_0^{b_m}
              \theta_0(x_1)\bar\theta_m(x_2)
              \hat\bu^+_2(x_1,x_2)
              \,\dd x_2\dd x_1,
          \end{align}
          We split both integrals at $\underline a_i$, exactly as in
          \eqref{eq:integral_split}. The resulting local terms depend only
          on the values of $\bu$ in $E_e(S^e_i)$, as defined in
          Definition~\ref{def:support_extension},
          cf.~\eqref{eq:extension_edge}.
          The remaining terms are
          independent of $m$ and vanish after applying
          $\nabla_\parallel^e$ to the sum in
          \eqref{eq:expr_Pi^1_e_plus}, by the same local partition-of-unity
          argument as in \eqref{eq:nabla_cancel_Pi_k}. 

          For $d=\perp$, Definition~\ref{def:Gamma-edge-perp} yields the
          direct cancellation
          \begin{equation}
              \bGamma^{e,-}_{\perp,m}
              -
              \bGamma^{e,+}_{\perp,m}
              =
              \bTheta^{1,-}_{\perp,m}
              -
              \bTheta^{1,+}_{\perp,m}.
          \end{equation}
          Hence, using \eqref{eq:PushforwardInnerProduct11},
          \begin{align} \label{eq:Gamma_perp_diff_int}
              &\left\langle
                  \bGamma^{e,-}_{\perp,m}
                  -
                  \bGamma^{e,+}_{\perp,m},
                  \bu
              \right\rangle
              \\
              &=
              \int_{a_m}^{b_m}\int_0^{b_0}
              \theta_m(x_1)\bar\theta_0(x_2)
              \hat\bu^-_2(x_1,x_2)
              \,\dd x_2\dd x_1
              \notag
              -
              \int_0^{b_0}\int_{a_m}^{b_m}
              \bar\theta_0(x_1)\theta_m(x_2)
              \hat\bu^+_1(x_1,x_2)
              \,\dd x_2\dd x_1.
          \end{align}
          For $m\sim i$, these integrals depend only on the values of $\bu$
          in $E_e(S^e_i)$. Thus both directional contributions in
          \eqref{eq:expr_Pi^1_e_plus} have the claimed locality.
      \end{proof}
  \end{lemma}

    \begin{lemma}[Locality of $\tilde\Pi^1_\bfv$]
  \label{lem:Pi^1_v_locality}
      For every $\bfv\in\cV$, $k\in\cK(\bfv)$, and
      $\bu\in L^2(\Omega)^2$, we have
      \begin{equation}
          \tilde\Pi^1_\bfv(\bu)
          =
          \tilde\Pi^1_\bfv
          \bigl(\bu\chi_{S^\bfv}\bigr).
      \end{equation}
      Here, $S^k_\bfv$ is the patch-local support at a vertex defined in
      \eqref{eq:support_vertex_basis}, and $S^\bfv$ is the associated
      multipatch counterpart defined in \eqref{eq:def_Sv}.

      \begin{proof}
          We use the vertex-based parametrization around $\bfv$. Definition~\ref{def:Phi-v} and
          \eqref{eq:tPi1VertexDef} read
          \begin{align}
              \tilde\Pi^1_\bfv(\bu)
              =
              \nabla_\pw(P^\bfv-I^\bfv)\Phi^\bfv(\bu)
              =
              \nabla_\pw
              \sum_{r\in\ZZ_K}
              \left\langle\bGamma^\bfv_r,\bu\right\rangle
              (P^\bfv-I^\bfv)\Lambda^{0,r}_\bfv.
          \end{align}
          Thus, for $s\in\ZZ_K$, write
          $
              \hat\bu^s
              =
              (\cF^1_{k_s(\bfv)})^{-1}
              \bigl(\bu|_{\Omega_{k_s(\bfv)}}\bigr), 
          $
          and use
          Definition~\ref{def:gamma_vertex} and
          \eqref{eq:PushforwardInnerProduct11} to write
          \begin{align}
              \left\langle\bGamma^\bfv_r,\bu\right\rangle
              =
              \sum_{s\in\ZZ_K}
              \bigg(
              &\alpha^{r,s}_1
              \int_0^{b_0}\int_0^{b_0}
              \bar\theta_0(x_1)\theta_0(x_2)
              \hat\bu^s_1(x_1,x_2)
              \,\dd x_2\dd x_1
              \notag\\
              {}+
              &\alpha^{r,s}_2
              \int_0^{b_0}\int_0^{b_0}
              \theta_0(x_1)\bar\theta_0(x_2)
              \hat\bu^s_2(x_1,x_2)
              \,\dd x_2\dd x_1
              \bigg).
          \end{align}
          Indeed, \eqref{eq:support_Theta1_hat} and $a_0=0$ imply
          \begin{equation}
              \supp\bGamma^\bfv_r
              \subset
              \bigcup_{s\in\ZZ_K}S^{k_s(\bfv)}_\bfv
              =
              S^\bfv,
          \end{equation}
          where the last identity follows from
          \eqref{eq:def_Sv}. Consequently,
          \[
              \left\langle\bGamma^\bfv_r,\bu\right\rangle
              =
              \left\langle
                  \bGamma^\bfv_r,
                  \bu\chi_{S^\bfv}
              \right\rangle
              \qquad\text{for every }r\in\ZZ_K.
          \]
          Inserting these identities into the definition of
          $\tilde\Pi^1_\bfv$ proves the claim.
      \end{proof}
  \end{lemma}

\subsubsection{Dual-field bounds for $\Pi^1$}
\label{subsec:dual_field_pi1}
  \begin{lemma}[Local bounds for the dual vector fields]
  \label{lem:Theta1-extension-estimates}
      Let $d\in\{1,2\}$. The physical dual fields defined in
      \eqref{eq:def_theta_ell_k} satisfy the following estimates.

      For patch-local supports,
  \begin{equation}
      \norm{\bTheta^{1,k}_{d,\bj}}_{L^2(E_k(S^k_\bi))}
      \le C
      \qquad
      k\in\cK,\quad \bi\in\bcI^0,\quad
      (d,\bj)\in\check\bcI^1.
      \label{eq:Theta1-extension-patch}
  \end{equation}

  For edge-local supports,
  \begin{equation}
      \norm{\bTheta^{1,k'}_{d,\bj}}_{L^2(E_e(S^e_i))}
      \le C
      \qquad
      \begin{aligned}
          &e\in\cE,\quad k,k'\in\cK(e),\\
          &i\in\{0,\dots,n\},\quad (d,\bj)\in\check\bcI^1.
      \end{aligned}
      \label{eq:Theta1-extension-edge}
  \end{equation}

  For vertex-local supports,
  \begin{equation}
      \norm{\bTheta^{1,k'}_{d,\bj}}_{L^2(S^\bfv)}
      \le C
      \qquad
      \bfv\in\cV,\quad k,k'\in\cK(\bfv),\quad
      (d,\bj)\in\check\bcI^1.
      \label{eq:Theta1-extension-vertex}
  \end{equation}
      Here, the patch, edge, and vertex supports are defined in \eqref{eq:Ski},
      \eqref{eq:def_Sei}, and \eqref{eq:def_Sv}, respectively; the first two
      extensions are defined in Definition~\ref{def:support_extension}.

  \begin{proof}
      We first consider the corresponding logical fields.
      From \eqref{eq:Theta1_hat},
      \eqref{eq:theta_boundedness}, and
      \eqref{eq:theta_bar_boundedness}, we obtain
      \begin{equation}
          \norm{\check\bTheta^1_{d,\bj}}_{L^\infty(\hat\Omega)}
          \le C\hat h^{-1},
          \qquad (d,\bj)\in\check\bcI^1.
          \label{eq:Theta1-Linfty}
      \end{equation}
      Consider any one of the domains occurring in
      \eqref{eq:Theta1-extension-patch}--%
      \eqref{eq:Theta1-extension-vertex}, and denote it by $\mathcal D$.
      For every patch $k' \in \cK$ intersecting $\mathcal D$, set
      \begin{equation}
          \widehat{\mathcal D}^{k'}
          \coloneqq
          F_{k'}^{-1}\bigl(\mathcal D\cap\Omega_{k'}\bigr).
      \end{equation}
      The definitions of the supports and
      Definition~\ref{def:support_extension}, together with the bounded
      overlap of the univariate basis supports and bounded valence of vertices
      \eqref{eq:bounded_valence}, imply
      \begin{equation}
          \bigl|\widehat{\mathcal D}^{k'}\bigr|
          \le C\hat h^2.
          \label{eq:extension-measure}
      \end{equation}
      Consequently, for every $(d,\bj)\in\check\bcI^1$,
      \begin{align}
          \norm{
              \check\bTheta^1_{d,\bj}
          }_{L^2(\widehat{\mathcal D}^{k'})}
          \le
          \norm{
              \check\bTheta^1_{d,\bj}
          }_{L^\infty(\hat\Omega)}
          \bigl|\widehat{\mathcal D}^{k'}\bigr|^{1/2}
          \le
          C\hat h^{-1}\hat h
          \le C.
      \end{align}
      Finally, the change-of-variables estimate for the dual pushforward
      $\tcF^1_{k'}$, analogous to the second relation in
      \eqref{L2_scale_pushforward}, gives
      \begin{align}
          \norm{
              \bTheta^{1,k'}_{d,\bj}
          }_{L^2(\mathcal D)}
          =
          \norm{
              \tcF^1_{k'}\check\bTheta^1_{d,\bj}
          }_{L^2(\mathcal D\cap\Omega_{k'})}
          \le
          C
          \norm{
              \check\bTheta^1_{d,\bj}
          }_{L^2(\widehat{\mathcal D}^{k'})}
          \le C.
      \end{align}
      Applying this argument to the patch-, edge-, and vertex-local
      domains proves the three estimates.
  \end{proof}
  \end{lemma}

\subsubsection{Local stability of $\Pi^1$}
\label{subsec:stab_pi1}
\begin{lemma}[Local stability of $\Pi^1_k$]
  \label{lem:stabPiOnePw}
      For every $k\in\cK$, $\bi\in\bcI^0$, and
      $\bu\in L^2(\Omega)^2$, we have
      \begin{equation}
          \norm{\Pi^1_k\bu}_{L^2(S^k_\bi)}
          \le
          C\norm{\bu}_{L^2(E_k(S^k_\bi))}.
          \label{eq:stabPiOnePw}
      \end{equation}
      Here, $S^k_\bi$ is the basis function support defined in \eqref{eq:Ski},
      and $E_k(S^k_\bi)$ is its extension from
      Definition~\ref{def:support_extension}.

      \begin{proof}
          Throughout this proof, set $h\coloneqq h_k$.
          Using Lemma~\ref{lem:Pi^1_k_locality}, Definition~\eqref{eq:Pi1PW}, and
          Definition~\ref{def:Phi-k}, we obtain
          \begin{align}
              \norm{\Pi^1_k\bu}_{L^2(S^k_\bi)}
              &=
              \norm{
                  \Pi^1_k
                  \bigl(\bu\chi_{E_k(S^k_\bi)}\bigr)
              }_{L^2(S^k_\bi)}
              \notag\\
              &=
              \norm{
                  \sum_{d\in\{1,2\}}
                  \nabla_d^k
                  \sum_{\bj\sim\bi}
                  \left\langle
                      \bTheta^{1,k}_{d,\bj},
                      \bu
                  \right\rangle_{L^2(E_k(S^k_\bi))}
                  \Lambda^{0,k}_\bj
              }_{L^2(S^k_\bi)}.
          \end{align}
          Applying Lemma~\ref{lem:inverse_est_physical},
          the triangle inequality, and estimate
          \eqref{eq:Lambda_bounded} gives
          \begin{align}
              \norm{\Pi^1_k\bu}_{L^2(S^k_\bi)}
              &\le
              C h^{-1}
              \sum_{d\in\{1,2\}}
              \sum_{\bj\sim\bi}
              \left|
                  \left\langle
                      \bTheta^{1,k}_{d,\bj},
                      \bu
                  \right\rangle_{L^2(E_k(S^k_\bi))}
              \right|
              \norm{\Lambda^{0,k}_\bj}_{L^2(S^k_\bi)}
              \notag\\
              &\le
              C
              \sum_{d\in\{1,2\}}
              \sum_{\bj\sim\bi}
              \left|
                  \left\langle
                      \bTheta^{1,k}_{d,\bj},
                      \bu
                  \right\rangle_{L^2(E_k(S^k_\bi))}
              \right|.
          \end{align}
          By the Cauchy--Schwarz inequality and
          \eqref{eq:Theta1-extension-patch},
          \begin{align}
              \norm{\Pi^1_k\bu}_{L^2(S^k_\bi)}
              &\le
              C
              \sum_{d\in\{1,2\}}
              \sum_{\bj\sim\bi}
              \norm{
                  \bTheta^{1,k}_{d,\bj}
              }_{L^2(E_k(S^k_\bi))}
              \norm{\bu}_{L^2(E_k(S^k_\bi))}
              \notag\\
              &\le
              C\norm{\bu}_{L^2(E_k(S^k_\bi))},
          \end{align}
          where the last step also uses the uniformly bounded number of
          indices $\bj\sim\bi$.
      \end{proof}
  \end{lemma}

  \begin{lemma}[Local stability of $\tilde\Pi^1_e$]
  \label{lem:stabPiOneE}
      For every $e\in\cE$, $k\in\cK(e)$,
      $i\in\{0,\dots,n\}$, and $\bu\in L^2(\Omega)^2$, we have
      \begin{equation}
          \norm{\tilde\Pi^1_e\bu}_{L^2(S^k_{e,i})}
          \le
          C\norm{\bu}_{L^2(E_e(S^e_i))}.
          \label{eq:stabPiOneE}
      \end{equation}
      Here, $S^k_{e,i}$ is the patch-local support at an edge defined in
      \eqref{eq:support_edge_basis}, $S^e_i$ is its multipatch counterpart
      from \eqref{eq:def_Sei}, and $E_e(S^e_i)$ is the extension from
      Definition~\ref{def:support_extension}.

      \begin{proof}
          If $e$ is a boundary edge, then $\tilde\Pi^1_e=0$, and the
          estimate is immediate. We may therefore assume that $e$ is an
          interior edge and use the edge-based parametrization.
          Set $h\coloneqq \max_{k'\in\cK(e)}h_{k'}$.
          By the local quasi-uniformity assumption
          \eqref{eq:local_quasi_uniformity},
          $h_{k'}\sim h$ uniformly for all $k'\in\cK(e)$.

          By \eqref{eq:Pe-Ie}, $\tilde\Pi^1_e\bu$ is supported on
          $\Omega_+$. Hence the estimate is immediate for $k=-$, and it
          remains to consider $k=+$.

          Using Lemma~\ref{lem:Pi^1_e_locality} and
          \eqref{eq:expr_Pi^1_e_plus}, we obtain
          \begin{align}
              \norm{\tilde\Pi^1_e\bu}_{L^2(S^+_{e,i})}
              &=
              \norm{
                  \tilde\Pi^1_e
                  \bigl(\bu\chi_{E_e(S^e_i)}\bigr)
              }_{L^2(S^+_{e,i})}
              \notag\\
              &=
              \norm{
                  \sum_{d\in\{\parallel,\perp\}}
                  \nabla_d^e
                  \sum_{m\sim i}
                  \left\langle
                      \bGamma^{e,-}_{d,m}
                      -
                      \bGamma^{e,+}_{d,m},
                      \bu
                  \right\rangle_{L^2(E_e(S^e_i))}
                  \Lambda^{0,+}_{e,m}
              }_{L^2(S^+_{e,i})}.
          \end{align}
          Definitions~\ref{def:Gamma-edge-parallel} and
          \ref{def:Gamma-edge-perp} directly give
          \begin{equation}
              \bGamma^{e,-}_{d,m}
              -
              \bGamma^{e,+}_{d,m}
              =
              \bTheta^{1,-}_{d,m}
              -
              \bTheta^{1,+}_{d,m},
              \qquad d\in\{\parallel,\perp\}.
              \label{eq:Gamma-edge-difference}
          \end{equation}

          Applying \eqref{eq:Gamma-edge-difference},
          Lemma~\ref{lem:inverse_est_physical},
          the triangle inequality, and \eqref{eq:Lambda_bounded}, we obtain
          \begin{align}
              \norm{\tilde\Pi^1_e\bu}_{L^2(S^+_{e,i})}
              &\le
              C h^{-1}
              \sum_{d\in\{\parallel,\perp\}}
              \sum_{m\sim i}
              \left|
                  \left\langle
                      \bTheta^{1,-}_{d,m}
                      -
                      \bTheta^{1,+}_{d,m},
                      \bu
                  \right\rangle_{L^2(E_e(S^e_i))}
              \right|
              \norm{\Lambda^{0,+}_{e,m}}_{L^2(S^+_{e,i})}
              \notag\\
              &\le
              C
              \sum_{d\in\{\parallel,\perp\}}
              \sum_{m\sim i}
              \left|
                  \left\langle
                      \bTheta^{1,-}_{d,m}
                      -
                      \bTheta^{1,+}_{d,m},
                      \bu
                  \right\rangle_{L^2(E_e(S^e_i))}
              \right|.
          \end{align}
          The Cauchy--Schwarz inequality, together with the estimate in
          \eqref{eq:Theta1-extension-edge} now yields
          \begin{align}
              \norm{\tilde\Pi^1_e\bu}_{L^2(S^+_{e,i})}
              &\le
              C
              \sum_{d\in\{\parallel,\perp\}}
              \sum_{m\sim i}
              \left(
                  \norm{\bTheta^{1,-}_{d,m}}_
                  {L^2(E_e(S^e_i))}
                  +
                  \norm{\bTheta^{1,+}_{d,m}}_
                  {L^2(E_e(S^e_i))}
              \right)
              \norm{\bu}_{L^2(E_e(S^e_i))}
              \notag\\
              &\le
              C\norm{\bu}_{L^2(E_e(S^e_i))},
          \end{align}
          where the last step also uses the uniformly bounded number of
          indices $m\sim i$.
      \end{proof}
  \end{lemma}

  \begin{lemma}[Local stability of $\tilde\Pi^1_\bfv$]
  \label{lem:stabPiOneV}
      For every $\bfv\in\cV$, $k\in\cK(\bfv)$, and
      $\bu\in L^2(\Omega)^2$, we have
      \begin{equation}
          \norm{\tilde\Pi^1_\bfv\bu}_{L^2(S^k_\bfv)}
          \le
          C\norm{\bu}_{L^2(S^\bfv)}.
          \label{eq:stabPiOneV}
      \end{equation}
      Here, $S^k_\bfv$ is the patch-local support at a vertex defined in
      \eqref{eq:support_vertex_basis}, and $S^\bfv$ is its associated
      multipatch counterpart defined in \eqref{eq:def_Sv}.

      \begin{proof}
          Set $h\coloneqq \max_{k'\in\cK(\bfv)}h_{k'}$.
          By the local quasi-uniformity assumption
          \eqref{eq:local_quasi_uniformity},
          $h_{k'}\sim h$ uniformly for all $k'\in\cK(\bfv)$.
          We use the vertex-based parametrization around $\bfv$. By
          Lemma~\ref{lem:Pi^1_v_locality}, Definition~\eqref{eq:tPi1VertexDef}, and
          Definition~\ref{def:Phi-v}, we obtain
          \begin{align}
              \norm{\tilde\Pi^1_\bfv\bu}_{L^2(S^k_\bfv)}
              =
              \norm{
                  \tilde\Pi^1_\bfv
                  \bigl(\bu\chi_{S^\bfv}\bigr)
              }_{L^2(S^k_\bfv)}
              =
              \norm{
                  \nabla_\pw
                  \sum_{r\in\ZZ_K}
                  \left\langle
                      \bGamma^\bfv_r,
                      \bu
                  \right\rangle_{L^2(S^\bfv)}
                  (P^\bfv-I^\bfv)\Lambda^{0,r}_\bfv
              }_{L^2(S^k_\bfv)}.
          \end{align}
          By \eqref{Iv} and \eqref{Pv},
          $(P^\bfv-I^\bfv)\Lambda^{0,r}_\bfv$ is a linear combination of at
          most $K(\bfv)$ vertex basis functions with coefficients in
          $\{-1,0,1\}$. Hence, \eqref{eq:Lambda_bounded} and the bounded
          vertex valence \eqref{eq:bounded_valence} give
          \begin{equation}
              \norm{
                  (P^\bfv-I^\bfv)\Lambda^{0,r}_\bfv
              }_{L^2(S^k_\bfv)}
              \le C h.
          \end{equation}
          Together with Lemma~\ref{lem:inverse_est_physical}, this yields
          \begin{align}
              \norm{\tilde\Pi^1_\bfv\bu}_{L^2(S^k_\bfv)}
              &\le
              C h^{-1}
              \sum_{r\in\ZZ_K}
              \left|
                  \left\langle
                      \bGamma^\bfv_r,
                      \bu
                  \right\rangle_{L^2(S^\bfv)}
              \right|
              \norm{
                  (P^\bfv-I^\bfv)\Lambda^{0,r}_\bfv
              }_{L^2(S^k_\bfv)}
              \notag\\
              &\le
              C
              \sum_{r\in\ZZ_K}
              \left|
                  \left\langle
                      \bGamma^\bfv_r,
                      \bu
                  \right\rangle_{L^2(S^\bfv)}
              \right|.
          \end{align}
          By Definition~\ref{def:gamma_vertex},
          \begin{equation}
              \bGamma^\bfv_r
              =
              \sum_{s\in\ZZ_K}
              \left(
                  \alpha^{r,s}_1\bTheta^{1,s}_{1,\bfv}
                  +
                  \alpha^{r,s}_2\bTheta^{1,s}_{2,\bfv}
              \right).
          \end{equation}
          Therefore, the Cauchy--Schwarz inequality gives
          \begin{align}
              \norm{\tilde\Pi^1_\bfv\bu}_{L^2(S^k_\bfv)}
              &\le
              C
              \sum_{r,s\in\ZZ_K}
              \left(
                  |\alpha^{r,s}_1|
                  \norm{
                      \bTheta^{1,s}_{1,\bfv}
                  }_{L^2(S^\bfv)}
                  +
                  |\alpha^{r,s}_2|
                  \norm{
                      \bTheta^{1,s}_{2,\bfv}
                  }_{L^2(S^\bfv)}
              \right)
              \norm{\bu}_{L^2(S^\bfv)}.
          \end{align}
          Using the vertex
          estimate \eqref{eq:Theta1-extension-vertex}, the bound
          \eqref{eq:alpha_bounded} on the coefficients $\alpha^{r,s}_d$, and the
          bounded vertex valence \eqref{eq:bounded_valence}, we conclude that
          \begin{equation}
              \norm{\tilde\Pi^1_\bfv\bu}_{L^2(S^k_\bfv)}
              \le
              C\norm{\bu}_{L^2(S^\bfv)}.
          \end{equation}
      \end{proof}
  \end{lemma}

  \begin{lemma}[Local stability of $\tilde\Pi^1_{e,\bfv}$]
  \label{lem:stabPiOneEV}
      For every $e\in\cE$, $\bfv\in\cV(e)$, $k\in\cK(e)$, and
      $\bu\in L^2(\Omega)^2$, we have
      \begin{equation}
          \norm{\tilde\Pi^1_{e,\bfv}\bu}_{L^2(S^k_\bfv)}
          \le
          C\norm{\bu}_{L^2(S^\bfv)}.
          \label{eq:stabPiOneEV}
      \end{equation}
      Here, $S^k_\bfv$ is the vertex-related
      support defined in
      \eqref{eq:support_vertex_basis}, and $S^\bfv$ is the associated
      multipatch counterpart defined in \eqref{eq:def_Sv}.

      \begin{proof}
          By \eqref{tPi1_intro} and Definition~\ref{def:Phi-e-v}, we have
          \begin{equation}
              \tilde\Pi^1_{e,\bfv}\bu
              =
              \nabla_\parallel^e
              (I^e_\bfv-P^e_\bfv)\Phi^\bfv(\bu)
              +
              \nabla_\perp^e
              (I^e_\bfv-P^e_\bfv)\Phi^e_\perp(\bu).
          \end{equation}
          The operators $I^e_\bfv$ and $P^e_\bfv$ act on the vertex
          coefficients in the same way as $I^\bfv$ and $P^\bfv$,
          restricted to the two patches adjacent to $e$. Therefore, the
          argument from Lemmas~\ref{lem:Pi^1_v_locality} and
          \ref{lem:stabPiOneV}, applied to the parallel contribution,
          gives 
          \begin{equation}
              \norm{
                  \nabla_\parallel^e
                  (I^e_\bfv-P^e_\bfv)\Phi^\bfv(\bu)
              }_{L^2(S^k_\bfv)}
              \le
              C\norm{\bu}_{L^2(S^\bfv)}.
          \end{equation}

          Similarly, $I^e_\bfv$ and $P^e_\bfv$ act as the edge operators
          $I^e$ and $P^e$ restricted to the endpoint coefficient
          $i^e(\bfv)\in\{0,n\}$. Equation~\eqref{eq:Gamma_perp_diff_int}
          and the endpoint supports in \eqref{eq:support_Theta1_hat} show
          that the corresponding coefficient depends only on
          $\bu|_{S^\bfv}$. Therefore, the argument from
          Lemma~\ref{lem:stabPiOneE}, with
          \eqref{eq:Theta1-extension-vertex} in place of
          \eqref{eq:Theta1-extension-edge}, gives
          \begin{equation}
              \norm{
                  \nabla_\perp^e
                  (I^e_\bfv-P^e_\bfv)\Phi^e_\perp(\bu)
              }_{L^2(S^k_\bfv)}
              \le
              C\norm{\bu}_{L^2(S^\bfv)}.
          \end{equation}
          Combining the two estimates yields
          \begin{equation}
              \norm{\tilde\Pi^1_{e,\bfv}\bu}_{L^2(S^k_\bfv)}
              \le C\norm{\bu}_{L^2(S^\bfv)},
          \end{equation}
          which proves the claim.
      \end{proof}
  \end{lemma}

Finally, we do the same for $\Pi^2$. First, we provide locality properties of the different ingredients in Section~\ref{subsec:loc_pi2}, then show stability estimates of the dual fields in Section~\ref{subsec:dual_field_pi2},
and conclude with the stability of the ingredients of $\Pi^2$ in Section~\ref{subsec:stab_pi2}.
In total, this shows Lemma~\ref{lem:stability_ingredients} for $\ell=2$.


\subsubsection{Locality of $\Pi^2$}
\label{subsec:loc_pi2}

  \begin{lemma}[Locality of $\Pi^2_k$]
  \label{lem:Pi^2_k_locality}
      For every $k\in\cK$, $\bi\in\bcI^0$, and $f\in L^2(\Omega)$,
      \begin{equation}
          \left.\Pi^2_k(f)\right|_{S^k_\bi}
          =
          \left.
          \Pi^2_k\bigl(f\chi_{E_k(S^k_\bi)}\bigr)
          \right|_{S^k_\bi}.
      \end{equation}
      Here, $S^k_\bi$ is the basis function support defined in \eqref{eq:Ski},
      and $E_k(S^k_\bi)$ is its extension from
      Definition~\ref{def:support_extension}.

      \begin{proof}
          Let $\bi=(i,j)$. By the definition of $\Pi^2_k$ in \eqref{eq:PiTwoPW} and of $\Psi^k$ in \eqref{eq:Psi-patch} and the
          support of the basis functions, we have on $S^k_\bi$
          \begin{equation}
              \left.\Pi^2_k(f)\right|_{S^k_\bi}
              =
              D^{2,k}
              \sum_{(m,n)\sim(i,j)}
              \left\langle
                  \Theta^{2,k}_{(m,n)},f
              \right\rangle
              \Lambda^{0,k}_{(m,n)},
              \label{eq:Pi2-k-local-sum}
          \end{equation}
          where $(m,n)\sim(i,j)$ is the relation from
          Definition~\ref{def:support_extension}.

          We work on the logical patch and write
          $
              \hat f=(\cF_k^2)^{-1}\bigl(f|_{\Omega_k}\bigr)$,
              and again 
              $
              \underline a_i=\min_{m\sim i}a_m,
              \underline a_j=\min_{n\sim j}a_n.
         $
          Using \eqref{eq:PushforwardInnerProduct20} and the definition of
          $\check\Theta^2_{(m,n)}$, we obtain
          \begin{align}
              \left\langle
                  \Theta^{2,k}_{(m,n)},f
              \right\rangle
              =
              \left\langle
                  \check\Theta^2_{(m,n)},\hat f
              \right\rangle_{L^2(\hat\Omega)}
              &=
              \int_0^{b_m}\int_0^{b_n}
                  \bar\theta_m(\hat x_1)
                  \bar\theta_n(\hat x_2)
                  \hat f(\hat x_1,\hat x_2)
              \,\dd\hat x_2\,\dd\hat x_1
              \notag\\
              &=
              \gamma_{m,n}(f)
              +\nu^{(1)}_m(f)
              +\nu^{(2)}_n(f)
              +\nu^{(0)}(f),
              \label{eq:Pi2-k-coefficient-splitting}
          \end{align}
          where
          \begin{align*}
              \gamma_{m,n}(f)
              &\coloneqq
              \int_{\underline a_i}^{b_m}
              \int_{\underline a_j}^{b_n}
                  \bar\theta_m(\hat x_1)
                  \bar\theta_n(\hat x_2)
                  \hat f(\hat x_1,\hat x_2)
              \,\dd\hat x_2\,\dd\hat x_1,\\
              \nu^{(1)}_m(f)
              &\coloneqq
              \int_{\underline a_i}^{b_m}
                  \bar\theta_m(\hat x_1)
                  \int_0^{\underline a_j}
                      \hat f(\hat x_1,\hat x_2)
                  \,\dd\hat x_2
              \,\dd\hat x_1,\\
              \nu^{(2)}_n(f)
              &\coloneqq
              \int_{\underline a_j}^{b_n}
                  \bar\theta_n(\hat x_2)
                  \int_0^{\underline a_i}
                      \hat f(\hat x_1,\hat x_2)
                  \,\dd\hat x_1
              \,\dd\hat x_2,\\
              \nu^{(0)}(f)
              &\coloneqq
              \int_0^{\underline a_i}
              \int_0^{\underline a_j}
                  \hat f(\hat x_1,\hat x_2)
              \,\dd\hat x_2\,\dd\hat x_1.
          \end{align*}

          The term $\gamma_{m,n}(f)$ only depends on the values of $f$ on
          $E_k(S^k_\bi)$. The other three contributions vanish after
          applying $D^{2,k}$ by the same local partition-of-unity argument
          as in the proof of Lemma~\ref{lem:Pi^1_k_locality}.
          Thus, \eqref{eq:Pi2-k-local-sum} only depends on the values of
          $f$ on $E_k(S^k_\bi)$, which proves the assertion.
      \end{proof}
  \end{lemma}

    \begin{lemma}[Locality of $\tilde\Pi^2_e$]
  \label{lem:Pi^2_e_locality}
      For every $e\in\cE$, $k\in\cK(e)$, $i\in\{0,\dots,n\}$, and
      $f\in L^2(\Omega)$, we have
      \begin{equation}
          \left.\tilde\Pi^2_e(f)\right|_{S^k_{e,i}}
          =
          \left.
          \tilde\Pi^2_e
          \bigl(f\chi_{E_e(S^e_i)}\bigr)
          \right|_{S^k_{e,i}}.
      \end{equation}
      Here, $S^k_{e,i}$ is the patch-local support at an edge defined in
      \eqref{eq:support_edge_basis}, $S^e_i$ is its multipatch counterpart
      from \eqref{eq:def_Sei}, and $E_e(S^e_i)$ is the extension from
      Definition~\ref{def:support_extension}.

      \begin{proof}
          If $e$ is a boundary edge, then $P^e=I^e$ on the edge space and
          hence $\tilde\Pi^2_e=0$. We may therefore assume that $e$ is an
          interior edge and use the edge-based parametrization.

          By \eqref{tPi2_intro}, Definition~\ref{def:Psi-edge}, and
          \eqref{eq:Pe-Ie}, we have
          \begin{equation}
              \left.\tilde\Pi^2_e(f)\right|_{S^+_{e,i}}
              =
              D^{2,e}
              \sum_{m\sim i}
              \left\langle
                  \Xi^{e,-}_m-\Xi^{e,+}_m,f
              \right\rangle
              \Lambda^{0,+}_{e,m},
              \label{eq:expr_Pi2_e_plus}
          \end{equation}
          where the relation $m\sim i$ is defined in
          \eqref{eq:def_relation_sim_1D}. Moreover,
          $\tilde\Pi^2_e(f)$ vanishes on $\Omega_-$, so the assertion is
          immediate on $S^-_{e,i}$.

          By Definition~\ref{def:Gamma2-edge}, the fields
          $\Xi^{e,-}_m$ and $\Xi^{e,+}_m$ are, up to a sign, the patchwise
          fields $\Theta^{2,-}_{(m,0)}$ and
          $\Theta^{2,+}_{(0,m)}$, respectively. We can therefore split
          their duality pairings at
          $
              \underline a_i=\min_{m\sim i}a_m
          $
          exactly as in the proof of
          Lemma~\ref{lem:Pi^2_k_locality}. The resulting local terms
          depend
          only on the values of $f$ in $E_e(S^e_i)$. The remaining
          terms are independent of $m$ and vanish after applying
          $D^{2,e}$ to the sum in \eqref{eq:expr_Pi2_e_plus}, by the same
          local partition-of-unity argument as in the proof of
          Lemma~\ref{lem:Pi^1_e_locality}.

          Consequently, \eqref{eq:expr_Pi2_e_plus} only depends on the
          values of $f$ in $E_e(S^e_i)$, which proves the assertion.
      \end{proof}
  \end{lemma}

    \begin{lemma}[Locality of $\tilde\Pi^2_{e,\bfv}$]
  \label{lem:Pi^2_e_v_locality}
      For every $e\in\cE$, $\bfv\in\cV(e)$, $k\in\cK(e)$, and
      $f\in L^2(\Omega)$, we have
      \begin{equation}
          \tilde\Pi^2_{e,\bfv}(f)
          =
          \tilde\Pi^2_{e,\bfv}
          \bigl(f\chi_{S^\bfv}\bigr).
      \end{equation}
      Here, $S^k_\bfv$ is the patch-local support at a vertex defined in
      \eqref{eq:support_vertex_basis}, and $S^\bfv$ is the associated
      multipatch counterpart defined in \eqref{eq:def_Sv}.

      \begin{proof}
          If $e$ is a boundary edge, then $\tilde\Pi^2_{e,\bfv} = 0$
          and there is nothing to prove, so let $e$ be an interior edge.
          By \eqref{tPi2_intro} and Definition~\ref{def:Psi-edge-vertex},
          we have
          \begin{equation}
              \tilde\Pi^2_{e,\bfv}(f)
              =
              -\left\langle\Xi^{e,\bfv,+},f\right\rangle
              D^{2,e}(P^e_\bfv-I^e_\bfv)\Lambda^{0,+}_\bfv.
          \end{equation}
          Hence, it remains to determine the support of the antiderivative
          $\Xi^{e,\bfv,+}$.
          By its definition \eqref{eq:Xi-edge-vertex}, i.e.
          \begin{equation}
              \Xi^{e,\bfv,+}
              =
              \sigma^{e,\bfv}
              \sum_{s\in\ZZ_K}\Theta^{2,s}_{\bm 0},
          \end{equation}
          we can infer the support from \eqref{eq:support_scaling_Theta0_hat},
          together with $a_0=0$, which gives
          \begin{equation}
              \supp\Xi^{e,\bfv,+}
              \subset
              \bigcup_{s\in\ZZ_K}S^{k_s(\bfv)}_\bfv
              \overset{\strut\text{\eqref{eq:def_Sv}}}{=}
              S^\bfv.
          \end{equation}
          Consequently,
          \begin{equation}
              \left\langle\Xi^{e,\bfv,+},f\right\rangle
              =
              \left\langle
                  \Xi^{e,\bfv,+},
                  f\chi_{S^\bfv}
              \right\rangle.
          \end{equation}
          Inserting this identity into the definition of
          $\tilde\Pi^2_{e,\bfv}$ proves the assertion.
      \end{proof}
  \end{lemma}


\subsubsection{Dual-field bounds for $\Pi^2$}
\label{subsec:dual_field_pi2}

  \begin{lemma}[Local bounds for the dual scalar fields]
  \label{lem:w-patch-est} 
      The physical dual fields defined in
      \eqref{eq:def_theta_ell_k} satisfy the following estimates.

      For patch-local supports,
      \begin{equation}
          \norm{\Theta^{2,k}_{\bj}}_{L^2(E_k(S^k_\bi))}
          \le C h_k
          \qquad
          k\in\cK,\quad \bi\in\bcI^0,\quad
          \bj\in\check\bcI^2.
          \label{eq:Theta0-extension-patch}
      \end{equation}

      For edge-local supports,
      \begin{equation}
          \norm{\Theta^{2,k'}_{\bj}}_{L^2(E_e(S^e_i))}
          \le C h_{k'}
          \qquad
          \begin{aligned}
              &e\in\cE,\quad k,k'\in\cK(e),\\
              &i\in\{0,\dots,n\},\quad \bj\in\check\bcI^2.
          \end{aligned}
          \label{eq:Theta0-extension-edge}
      \end{equation}

      For vertex-local supports,
      \begin{equation}
          \norm{\Theta^{2,k'}_{\bj}}_{L^2(S^\bfv)}
          \le C h_{k'}
          \qquad
          \bfv\in\cV,\quad k,k'\in\cK(\bfv),\quad
          \bj\in\check\bcI^2.
          \label{eq:Theta0-extension-vertex}
      \end{equation}
      Here, the patch, edge, and vertex supports are defined in \eqref{eq:Ski},
      \eqref{eq:def_Sei}, and \eqref{eq:def_Sv}, respectively; the first two
      extensions are defined in Definition~\ref{def:support_extension}.
      \begin{proof}
          We first consider the corresponding logical fields. From
          \eqref{eq:Theta2_hat} and
          \eqref{eq:theta_bar_boundedness}, we obtain
          \begin{equation}
              \norm{\check\Theta^2_\bj}_{L^\infty(\hat\Omega)}
              \le C
              \qquad
              \bj\in\check\bcI^2.
          \end{equation}

          Consider any one of the domains occurring in
          \eqref{eq:Theta0-extension-patch}--%
          \eqref{eq:Theta0-extension-vertex}, and denote it by $\mathcal D$.
          For every patch $k'$ intersecting $\mathcal D$, set
          \begin{equation}
              \widehat{\mathcal D}^{k'}
              \coloneqq
              F_{k'}^{-1}\bigl(\mathcal D\cap\Omega_{k'}\bigr).
          \end{equation}
          The extension-measure estimate
          \eqref{eq:extension-measure}, established in the proof of
          Lemma~\ref{lem:Theta1-extension-estimates}, gives
          \begin{equation}
              \bigl|\widehat{\mathcal D}^{k'}\bigr|
              \le C\hat h^2.
          \end{equation}
          Consequently,
          \begin{equation}
              \norm{\check\Theta^2_\bj}_{L^2(\widehat{\mathcal D}^{k'})}
              \le
              \norm{\check\Theta^2_\bj}_{L^\infty(\hat\Omega)}
              \bigl|\widehat{\mathcal D}^{k'}\bigr|^{1/2}
              \le C\hat h.
          \end{equation}

          Finally, since $\tcF^2_{k'}=\cF^0_{k'}$, the first scaling
          relation in \eqref{L2_scale_pushforward} yields
          \begin{align}
              \norm{\Theta^{2,k'}_\bj}_{L^2(\mathcal D)}
              &=
              \norm{
                  \tcF^2_{k'}\check\Theta^2_\bj
              }_{L^2(\mathcal D\cap\Omega_{k'})}
              \le
              C H_{k'}
              \norm{
                  \check\Theta^2_\bj
              }_{L^2(\widehat{\mathcal D}^{k'})}
              \notag\\
              &\le
              C H_{k'}\hat h
              =
              C h_{k'}.
          \end{align}
          Applying this argument to the patch-, edge-, and vertex-local
          domains proves the three estimates.
      \end{proof}
  \end{lemma}

\subsubsection{Local stability of $\Pi^2$}
\label{subsec:stab_pi2}

\begin{lemma}[Local stability of $\Pi^2_k$]
  \label{lem:stabPiTwoPw}
      For every $k\in\cK$, $\bi\in\bcI^0$, and
      $f\in L^2(\Omega)$, we have
      \begin{equation}
          \norm{\Pi^2_k f}_{L^2(S^k_\bi)}
          \le
          C\norm{f}_{L^2(E_k(S^k_\bi))}.
          \label{eq:stabPiTwoPw}
      \end{equation}
      Here, $S^k_\bi$ is the basis function support defined in \eqref{eq:Ski},
      and $E_k(S^k_\bi)$ is its extension from
      Definition~\ref{def:support_extension}.

      \begin{proof}
          Throughout this proof, set $h\coloneqq h_k$.
          Using Lemma~\ref{lem:Pi^2_k_locality},
          \eqref{eq:PiTwoPW}, and Definition~\ref{def:Psi-k}, we obtain
          \begin{align}
              \norm{\Pi^2_k f}_{L^2(S^k_\bi)}
              =
              \norm{
                  \Pi^2_k
                  \bigl(f\chi_{E_k(S^k_\bi)}\bigr)
              }_{L^2(S^k_\bi)}
              =
              \norm{
                  D^{2,k}
                  \sum_{\bj\sim\bi}
                  \left\langle
                      \Theta^{2,k}_\bj,f
                  \right\rangle_{L^2(E_k(S^k_\bi))}
                  \Lambda^{0,k}_\bj
              }_{L^2(S^k_\bi)},
          \end{align}
          where the relation $\bj\sim\bi$ is defined in
          \eqref{eq:def_relation_sim_2D}.

          Applying Lemma~\ref{lem:inverse_est_physical}, the triangle inequality, and
          \eqref{eq:Lambda_bounded} gives
          \begin{align}
              \norm{\Pi^2_k f}_{L^2(S^k_\bi)}
              \le
              C h^{-2}
              \sum_{\bj\sim\bi}
              \left|
                  \left\langle
                      \Theta^{2,k}_\bj,f
                  \right\rangle_{L^2(E_k(S^k_\bi))}
              \right|
              \norm{\Lambda^{0,k}_\bj}_{L^2(S^k_\bi)}
              \le
              C h^{-1}
              \sum_{\bj\sim\bi}
              \left|
                  \left\langle
                      \Theta^{2,k}_\bj,f
                  \right\rangle_{L^2(E_k(S^k_\bi))}
              \right|.
          \end{align}
          By the Cauchy--Schwarz inequality and
          \eqref{eq:Theta0-extension-patch},
          \begin{align}
              \norm{\Pi^2_k f}_{L^2(S^k_\bi)}
              \le
              C h^{-1}
              \sum_{\bj\sim\bi}
              \norm{
                  \Theta^{2,k}_\bj
              }_{L^2(E_k(S^k_\bi))}
              \norm{f}_{L^2(E_k(S^k_\bi))}
              \le
              C\norm{f}_{L^2(E_k(S^k_\bi))},
          \end{align}
          where the last step also uses the uniformly bounded number of
          indices $\bj\sim\bi$.
      \end{proof}
  \end{lemma}

With Lemmas~\ref{lem:stabPiOnePw} and \ref{lem:stabPiTwoPw} we have shown
the local stability of the patchwise projections stated in
Lemma~\ref{lem:stability_ingredients}.

\begin{lemma}[Local stability of $\tilde\Pi^2_e$]
  \label{lem:stabPiTwoE}
      For every $e\in\cE$, $k\in\cK(e)$,
      $i\in\{0,\dots,n\}$, and $f\in L^2(\Omega)$, we have
      \begin{equation}
          \norm{\tilde\Pi^2_e f}_{L^2(S^k_{e,i})}
          \le
          C\norm{f}_{L^2(E_e(S^e_i))}.
          \label{eq:stabPiTwoE}
      \end{equation}
      Here, $S^k_{e,i}$ is the patch-local support at an edge defined in
      \eqref{eq:support_edge_basis}, $S^e_i$ is its multipatch counterpart
      from \eqref{eq:def_Sei}, and $E_e(S^e_i)$ is the extension from
      Definition~\ref{def:support_extension}.

      \begin{proof}
          If $e$ is a boundary edge, then $\tilde\Pi^2_e=0$, and the
          estimate is immediate. We may therefore assume that $e$ is an
          interior edge and use the edge-based parametrization.
          Set $h\coloneqq \max_{k'\in\cK(e)}h_{k'}$.
          By the local quasi-uniformity assumption
          \eqref{eq:local_quasi_uniformity},
          $h_{k'}\sim h$ uniformly for all $k'\in\cK(e)$.
          By \eqref{eq:Pe-Ie}, $\tilde\Pi^2_e f$ is supported on
          $\Omega_+$. Hence, the estimate is immediate for $k=-$, and it
          remains to consider $k=+$.

          Using Lemma~\ref{lem:Pi^2_e_locality} and
          \eqref{eq:expr_Pi2_e_plus}, we obtain
          \begin{align}
              \norm{\tilde\Pi^2_e f}_{L^2(S^+_{e,i})}
              =
              \norm{
                  \tilde\Pi^2_e
                  \bigl(f\chi_{E_e(S^e_i)}\bigr)
              }_{L^2(S^+_{e,i})}
              =
              \norm{
                  D^{2,e}
                  \sum_{m\sim i}
                  \left\langle
                      \Xi^{e,-}_m-\Xi^{e,+}_m,f
                  \right\rangle_{L^2(E_e(S^e_i))}
                  \Lambda^{0,+}_{e,m}
              }_{L^2(S^+_{e,i})},
          \end{align}
          where $m\sim i$ is defined in
          \eqref{eq:def_relation_sim_1D}.
          Definition~\ref{def:Gamma2-edge} gives
          \begin{equation}
              \Xi^{e,-}_m-\Xi^{e,+}_m
              =
              \Theta^{2,-}_{(m,0)}
              +
              \Theta^{2,+}_{(0,m)},
              \label{eq:Xi-edge-difference}
          \end{equation}
          thus by applying Lemma~\ref{lem:inverse_est_physical}, the triangle inequality, and
          \eqref{eq:Lambda_bounded}, we obtain
          \begin{align}
              \norm{\tilde\Pi^2_e f}_{L^2(S^+_{e,i})}
              &\le
              C h^{-2}
              \sum_{m\sim i}
              \left|
                  \left\langle
                      \Theta^{2,-}_{(m,0)}
                      +
                      \Theta^{2,+}_{(0,m)},
                      f
                  \right\rangle_{L^2(E_e(S^e_i))}
              \right|
              \norm{\Lambda^{0,+}_{e,m}}_{L^2(S^+_{e,i})}
              \notag\\
              &\le
              C h^{-1}
              \sum_{m\sim i}
              \left|
                  \left\langle
                      \Theta^{2,-}_{(m,0)}
                      +
                      \Theta^{2,+}_{(0,m)},
                      f
                  \right\rangle_{L^2(E_e(S^e_i))}
              \right|.
          \end{align}
          By the Cauchy--Schwarz inequality and
          \eqref{eq:Theta0-extension-edge},
          \begin{align}
              \norm{\tilde\Pi^2_e f}_{L^2(S^+_{e,i})}
              &\le
              C h^{-1}
              \sum_{m\sim i}
              \left(
                  \norm{\Theta^{2,-}_{(m,0)}}_
                  {L^2(E_e(S^e_i))}
                  +
                  \norm{\Theta^{2,+}_{(0,m)}}_
                  {L^2(E_e(S^e_i))}
              \right)
              \norm{f}_{L^2(E_e(S^e_i))}
              \notag\\
              &\le
              C\norm{f}_{L^2(E_e(S^e_i))},
          \end{align}
          where the last step also uses the uniformly bounded number of
          indices $m\sim i$.
      \end{proof}
  \end{lemma}

\begin{lemma}[Local stability of $\tilde\Pi^2_{e,\bfv}$]
  \label{lem:stabPiTwoEV}
      For every $e\in\cE$, $\bfv\in\cV(e)$, $k\in\cK(e)$, and
      $f\in L^2(\Omega)$, we have
      \begin{equation}
          \norm{\tilde\Pi^2_{e,\bfv}f}_{L^2(S^k_\bfv)}
          \le
          C\norm{f}_{L^2(S^\bfv)}.
          \label{eq:stabPiTwoEV}
      \end{equation}
      Here, $S^k_\bfv$ is the patch-local support at a vertex defined in
      \eqref{eq:support_vertex_basis}, and $S^\bfv$ is the associated
      multipatch counterpart defined in \eqref{eq:def_Sv}.

      \begin{proof}
          If $e$ is a boundary edge, then $\tilde\Pi^2_{e,\bfv} = 0$
          and there is nothing to prove, so let $e$ be an interior edge.
          Set $h\coloneqq \max_{k'\in\cK(\bfv)}h_{k'}$.
          By the local quasi-uniformity assumption
          \eqref{eq:local_quasi_uniformity},
          $h_{k'}\sim h$ uniformly for all $k'\in\cK(\bfv)$.
          Using Lemma~\ref{lem:Pi^2_e_v_locality},
          \eqref{tPi2_intro}, and
          Definition~\ref{def:Psi-edge-vertex}, we obtain
          \begin{align}
              \norm{\tilde\Pi^2_{e,\bfv}f}_{L^2(S^k_\bfv)}
              =
              \norm{
                  \tilde\Pi^2_{e,\bfv}
                  \bigl(f\chi_{S^\bfv}\bigr)
              }_{L^2(S^k_\bfv)}
              =
              \norm{
                  D^{2,e}(P^e_\bfv-I^e_\bfv)
                  \left\langle
                      \Xi^{e,\bfv,+},f
                  \right\rangle_{L^2(S^\bfv)}
                  \Lambda^{0,+}_\bfv
              }_{L^2(S^k_\bfv)}.
          \end{align}
          Definitions~\eqref{Iev} and \eqref{Pev} give
          \begin{equation}
              (P^e_\bfv-I^e_\bfv)\Lambda^{0,+}_\bfv
              =-\Lambda^{0,+}_\bfv.
          \end{equation}
          Hence, Lemma~\ref{lem:inverse_est_physical} and
          \eqref{eq:Lambda_bounded} give
          \begin{align}
              \norm{\tilde\Pi^2_{e,\bfv}f}_{L^2(S^k_\bfv)}
              &\le
              C h^{-2}
              \left|
                  \left\langle
                      \Xi^{e,\bfv,+},f
                  \right\rangle_{L^2(S^\bfv)}
              \right|
              \norm{\Lambda^{0,+}_\bfv}_{L^2(S^k_\bfv)}
              \notag\\
              &\le
              C h^{-1}
              \left|
                  \left\langle
                      \Xi^{e,\bfv,+},f
                  \right\rangle_{L^2(S^\bfv)}
              \right|.
          \end{align}

          By \eqref{eq:Xi-edge-vertex} and
          $|\sigma^{e,\bfv}|\le1$, the Cauchy--Schwarz inequality gives
          \begin{align}
              \left|
                  \left\langle
                      \Xi^{e,\bfv,+},f
                  \right\rangle_{L^2(S^\bfv)}
              \right|
              &\le
              \sum_{s\in\ZZ_K}
              \norm{
                  \Theta^{2,s}_{\bm 0}
              }_{L^2(S^\bfv)}
              \norm{f}_{L^2(S^\bfv)}
              \notag\\
              &\le
              C h\norm{f}_{L^2(S^\bfv)},
          \end{align}
          where we used \eqref{eq:Theta0-extension-vertex} and the
          uniformly
          bounded number of patches adjacent to $\bfv$ \eqref{eq:bounded_valence}. Combining the two
          estimates proves the claim.
      \end{proof}
  \end{lemma}

\subsection{Proof of the projection properties}
\label{sec:proof_proj}

We now prove Lemma~\ref{lem:projPiPw} which we recall for convenience:
\projPiPw*

\begin{proof}
The case of $\ell=0$ follows immediately from the fact that of $\Theta^{0,k}_\bi$, 
$\bi\in\{0,...,n\}^2$, $k\in\cK$, are dual to the basis functions 
$\Lambda^{0,k}_\bi$.

So let us start with proving it for $\ell=1$:
    From \eqref{eq:derivative_lambda} we have the relation for any $k\in\cK$, $d=1,2$,
    \begin{equation}\label{eq:nabla_kd_Lambda}
    \nabla^k_d \Lambda^{0,k}_\bi = \bLambda^{1,k}_{d,\bi} - \bLambda^{1,k}_{d,\bi+\be_d}
    \quad \forall \bi \in \{0, ..., n \}^2
    \end{equation}
    where we set $\bLambda^{1,k}_{d,\bj}=0$ for $j_d \notin \{1, ..., n \}$. This implies
    immediately that $\Pi^1_k \bu \in V^1_k$ for $\bu \in L^2(\Omega)^2$ and hence
    $\Pi^1_\pw \bu \in V^1_\pw$.

    Now we show that $\Pi^1_k \bLambda^{1,k}_{d,\bi} = \bLambda^{1,k}_{d,\bi}$ which implies
    $\Pi^1_\pw \bu_h = \bu_h$ for $\bu_h \in V^1_\pw$. We apply the definition \eqref{eq:Pi1PW}
    \begin{align}
        \Pi^1_k \bLambda^{1,k}_{d,\bi}
        &= \sum_{\tilde d\in\{1,2\}}\sum_{j_d, j_{d'} =0}^n 
            \sprod{\bTheta^{1,k}_{\tilde d,\bj}}{\bLambda^{1,k}_{d, \bi}}
            \nabla^k_{\tilde d} \bLambda^k_\bj.
    \end{align}
    All summands with $d \neq \tilde d$ vanish. Insert \eqref{eq:nabla_kd_Lambda}
    and after a change of index we have
    \begin{equation}
        \Pi^1_k \bLambda^{1,k}_{d,\bi} 
        = \sum_{j_d=1}^{n} \sum_{j_{d'}=0}^{n} 
            \sprod{\bTheta^{1,k}_{d,\bj} - \bTheta^{1,k}_{d,\bj - \be_d}}{\bLambda^{1,k}_{d,\bi}}
            \bLambda^{1,k}_{d,\bj}
        = \sum_{\bj \in \bcI^1_d} 
            \sprod{T^1_k \Lambda^{1,k}_{d,\bj}}{\bLambda^{1,k}_{d,\bi}}
            \bLambda^{1,k}_{d,\bj}
    \end{equation}
    with $T^1_k$ defined in Section~\ref{sec:extended_dual_spaces_physical}.
    Using \eqref{eq:duality_Tk} gives the result for $\ell=1$.

Let us now consider the case $\ell = 2$: 
    Looking at the definition in \eqref{eq:PiTwoPW} and Definition~\ref{def:Psi-k} for some patch $k$, we see that
        \begin{equation} \label{eq:D2-Lambda}
            \begin{aligned}
            D^{2,k} \Lambda^{0,k}_\bi &= \cF^2_k \hat \partial_1 \hat \partial_2 \hat \Lambda^0_\bi \\
            &= \cF^2_k \left(\hat \partial_1 \lambda^0_{i_1} \otimes \hat \partial_2 \lambda^0_{i_2} \right)\\
            &= \cF^2_k \left( (\lambda^{1}_{i_1} - \lambda^{1}_{i_1 +1}) \otimes (\lambda^{1}_{i_2} - \lambda^{1}_{i_2 +1}) \right) \\
            &= \Lambda^{2,k}_\bi - \Lambda^{2,k}_{(i_1, i_2 +1)} - \Lambda^{2,k}_{(i_1 +1, i_2)} + \Lambda^{2,k}_{(i_1 +1, i_2 +1)} \in V^2_k, 
        \end{aligned}
    \end{equation}
    where we set $\Lambda^{2,k}_\bi = 0$ if $\bi \notin \bcI^2$ as before.
    This shows that $\Pi^2_k$ maps into the correct space. 
    To ensure it's a projection, we need to prove that 
    $\Pi^2_k \Lambda^{2,k}_\bi = \Lambda^{2,k}_\bi$ holds for any basis function. 
    Similar to the $\ell=1$ case, we use a change of index and remember the mapping $T^2_k$
    from Section~\ref{sec:extended_dual_spaces_physical}
    to arrive at
    \begin{equation}
        \Pi^2_k \Lambda^{2,k}_\bi 
        = \sum_{\bj \in \bcI^2} \sprod{T^2_k \Lambda^{2,k}_\bj}{\Lambda^{2,k}_\bi}\Lambda^{2,k}_\bj.
    \end{equation}
    Then the result follows from \eqref{eq:duality_Tk}.
\end{proof}

We now prove Lemma~\ref{lem:projTPi} which we recall for convenience:
\projTPi*

We prove at first all lemmas for the case $\ell=1$. We start with $g=e$, where 
the perpendicular and parallel part will be treated separately.
In the following, we will use the edge-based parametrization from 
Section~\ref{sec:reparametrizations}.

\begin{lemma}\label{lem:projTPi1Perp}
    Let $e$ be an interior edge.
    For any $\bu \in V^1_\pw$, there exist $\zeta_{\perp,i} \in \RR$,
    $i=0, ..., n$, s.t.
    \begin{equation}\label{eq:proj_antiderivative_perp}
    \Phi^e_\perp \bu = \sum_{i=0}^n \zeta_{\perp,i} \Lambda^{0,e}_{i}
    \end{equation}

    In particular, 
    \begin{equation}\label{eq:projTPi1Perp}
    \nabla_\perp (P^e - I^e) \Phi^e_\perp \bu
    = 0.
    \end{equation}

\end{lemma}
\begin{proof}
    Since $\bTheta^{1, +}_{\perp,i} = \bTheta^+_{1,(0,i)}$ and 
    $\bTheta^{1, -}_{\perp,i} = \bTheta^-_{2,(i,0)}$
    we know from \eqref{eq:orthogonality_Theta1}
    \begin{equation}\label{eq:orthogonality_v_perp}
    \bTheta^{1, k}_{\perp,i} \perp V^1_\pw \text{ for } k \in \{-,+\}.
    \end{equation}
    We use this orthogonality to compute the inner product
    \begin{align*}
        \sprod{\bGamma^{e,+}_{\perp,i}}{\bLambda^{1,-}_{d,\bj}}
        &= -\sprod{\tilde\cF^1_-(\be_2 \theta_i \otimes 1)}{\bLambda^{1,-}_{d,\bj}}
        \\ &= \sprod{\bTheta^{1, -}_{\perp,i}}{\bLambda^{1,-}_{d,\bj}}
            - \sprod{\tilde\cF^1_-(\be_2 \theta_i \otimes 1)}{\bLambda^{1,-}_{d,\bj}}
        \\ &= \sprod{\bGamma^{e,-}_{\perp,i}}{\bLambda^{1,-}_{d,\bj}}
    \end{align*}
    for any $(d,\bj) \in \bcI^{1}$.
    On $\Omega_+$, we remind that $\bGamma^{e,+}_{\perp,i}|_{\Omega_+} = \bTheta^{1, +}_{\perp,i}$
    and $\bGamma^{e,-}_{\perp,i}|_{\Omega_+} = 0$ and hence with \eqref{eq:orthogonality_v_perp},
    $$
    \sprod{\bGamma^{e,+}_{\perp,i}}{\bLambda^{1,+}_{d,\bj}}
    = \sprod{\bGamma^{e,-}_{\perp,i}}{\bLambda^{1,+}_{d,\bj}}
    = 0.
    $$
    To summarize,
    $$
    \sprod{\bGamma^{e,+}_{\perp,i}}{\bLambda^{1,k}_{d,\bj}}
    = \sprod{\bGamma^{e,-}_{\perp,i}}{\bLambda^{1,k}_{d,\bj}}
    \text{ for } k \in \{+,-\}.
    $$
    With this equality and $\sum_{k\in\{+,-\}}\Lambda^{0,k}_{e,i} = \Lambda^{0,e}_i$, 
    \begin{align*}
        \Phi^e_\perp \bu
        &= \sum_{k, k' \in\{+,-\}} \sum_{i=0}^n \sum_{(d,\bj) \in \bcI^{1}} 
            u^{k'}_{d,\bj}\sprod{\bGamma^{e,k}_{\perp,i}}{\bLambda^{1,k'}_{d,\bj}} \Lambda^{0,k}_{e,i}
        \\ &=  \sum_{i=0}^n \underbrace{\sum_{k' \in \{+,-\}}\sum_{(d,\bj)\in \bcI^{1}} u^{k'}_{d,\bj}
            \sprod{\bGamma^{e,-}_{\perp,i}}{\bLambda^{1,k'}_{d,\bj}}}_{\eqqcolon \zeta_{\perp,i}} 
            \sum_{k \in \{+,-\}} \Lambda^{0,k}_{e,i}
        \\ &= \sum_{i=0}^n \zeta_{\perp,i} \Lambda^{0,e}_{i}
    \end{align*}
    we have shown \eqref{eq:proj_antiderivative_perp}.

    For \eqref{eq:projTPi1Perp}, we use $P^e \Lambda^{0,e}_i = \Lambda^{0,e}_i = I^e \Lambda^{0,e}_i$,
    $$
    \nabla_\perp (P^e - I^e) \Phi^e_\perp \bu
    = \nabla_\perp  \sum_{i=0}^n \zeta_{\perp,  i} (P^e - I^e) \Lambda^{0,e}_{i}
    = 0.
    $$
\end{proof}

In order to deal with the parallel direction, we need a property about the coefficients
of functions in $V^1_\cc$
\begin{lemma}\label{lem:conformity_Hcurl_coeffs}
    Take $\bu \in V^1_\cc$. Let $e$ be an interior edge and switch to the edge-based parametrization
    to get the resulting basis representation
    \begin{equation}
        \bu = \sum_{k \in \cK(e)}\sum_{(d,\bi)\in \bcI^1} u^k_{d,\bi} \bLambda^{1,k}_{d,\bi}
        \quad \text{in } \Omega(e).
    \end{equation}
    Then we have
    \begin{equation}\label{eq:conformity_Hcurl_coeffs}
        u^+_{2,(0,i)} = u^-_{1,(i,0)}.
    \end{equation}
\end{lemma}
\begin{proof}
    From the regularity condition \eqref{eq:conformity_Hcurl_e}, we know that
    \begin{equation}
        u^+_2(0,t) = u^-_1(t,0) \quad \text{for a.e. } t \in (0,1)
    \end{equation}
    must hold.
    After using the interpolating property of $\lambda^0_i$ \eqref{eq:interpolation_boundary},
    we obtain
    \begin{equation}
        \sum_{i_2=1}^n u^+_{2,(0,i_2)} \lambda^1_{i_2}(t)
        = \sum_{i_1=1}^n u^-_{1,(i_1,0)} \lambda^1_{i_1}(t)
        \quad \text{for a.e. } t \in (0,1).
    \end{equation}
    \eqref{eq:conformity_Hcurl_coeffs} follows then from the fact that the $\lambda^1_i$ form a basis of 
    $\VV^1$.
\end{proof}

\begin{lemma}\label{lem:projTPi1Parallel}
Let $e$ be an interior edge. 
For $\bu \in V^1_\cc$, there exist $\zeta_{\parallel,i} \in \RR$, $i=0,...,n$, s.t.
$$
\Phi^e_\parallel \mathbf{u} = \sum_{i=0}^n \zeta_{\parallel,i} \Lambda^{0,e}_{i}
$$

In particular, 
\begin{equation}\label{eq:projTPi1Parallel}
\nabla_\parallel (P^e - I^e) \Phi^e_\parallel \bu
= 0.
\end{equation}
\end{lemma}
 
\begin{proof}
    We know from \eqref{eq:duality_Theta1}
    and the fact that $\bGamma^{e,+}_{\parallel,i} = \bTheta^{1,+}_{2,(0,i)}$
    $$
    \sprod{\bGamma^{e,+}_{\parallel,i}}{\bLambda^{1,+}_{d,\bj}}
    = \delta_{d,2} \delta_{j_1,0} \chi_{i \geq j_2}  \quad \forall (d,\bj) \in \bcI^1,
    $$
    and analogous for the other patch
    $$
    \sprod{\bGamma^{e,-}_{\parallel,i}}{\bLambda^{1,-}_{d,\bj}}
    = \delta_{d,1} \delta_{j_2,0} \chi_{i \geq j_1} \quad \forall (d,\bj) \in \bcI^1.  
    $$
    This implies for the inner product with $\bu$
    \begin{align*}
        \sprod{\bGamma^{e,+}_{\parallel,i}}{\bu}
        = \sum_{(d,\bj) \in \bcI^1} u^+_{d,\bj}  \delta_{d,2} \delta_{j_1,0} \chi_{i \geq j_2}
        = \sum_{j_2=1}^i u^+_{2,(0,j_2)}
    \end{align*}
    and for $k_-$ from an analogous computation,
    \begin{align*}
        \sprod{\bGamma^{e,-}_{\parallel,i}}{\bu}
        = \sum_{j_1=1}^i u^-_{1,(j_1,0)}.
    \end{align*}
    Because $\bu$ is in $V^1_\cc$, we know from Lemma~\ref{lem:conformity_Hcurl_coeffs} that
    $u^+_{2,(0,j)} = u^-_{1,(j,0)}$ for $j=1,...,n$
    and
    we get 
    $$
    \sprod{\bGamma^{e,+}_{\parallel,i}}{\bu}
    = \sprod{\bGamma^{e,-}_{\parallel,i}}{\bu}
    \eqqcolon \zeta_{\parallel,i}
    $$
    and then using once again $\sum_{k\in \{+,-\}} \Lambda^{0,k}_{e,i} = \Lambda^{0,e}_i$
    $$
    \Phi^e_\parallel \bu = \sum_{i=0}^n \zeta_{\parallel,i} \sum_{k \in \{+,-\}} \Lambda^{0,k}_{e,i}
    = \sum_{i=0}^n \zeta_{\parallel,i} \Lambda^{0,e}_{i}
    $$

    For \eqref{eq:projTPi1Parallel}, we just use the above expression and the fact that 
    $P^e \Lambda^{0,e}_i = \Lambda^{0,e}_i = I^e \Lambda^{0,e}_i$
\end{proof}

\begin{lemma}\label{lem:projTPi1Edge}
    For any $\bu\in V^1_\cc$,
    $$
    \tilde{\Pi}^1_e \bu = 0.
    $$
\end{lemma}
\begin{proof}
Combine Lemmas~\ref{lem:projTPi1Perp} and \ref{lem:projTPi1Parallel}.
\end{proof}

Next up is the proof of Lemma~\ref{lem:projTPi} for $g=\bfv$. For this we switch to the vertex based parametrization
as described in Section~\ref{sec:reparametrizations}.
\begin{lemma}\label{lem:projTPi1Vertex}
    For any $\bu\in V^1_\pw$, it holds
    \begin{equation}\label{eq:proj_antiderivative_vertex}
        \Phi^\bfv \bu = 0
    \end{equation}
    which implies
    $$
    \tilde\Pi^1_\bfv \bu = 0.
    $$
\end{lemma}
\begin{proof}
By definition we have $\bTheta^{1, r}_{d, \bfv} = \bTheta^{1, k_r}_{d,\bm 0}$ for $r\in \ZZ_K$, $d =1,2,$ 
and hence \eqref{eq:proj_antiderivative_vertex} follows immediately 
from \eqref{eq:orthogonality_Theta1}.
\end{proof}

It remains to show Lemma~\ref{lem:projTPi} for $g = (e,\bfv)$.
\begin{lemma}\label{lem:projTPi1EdgeVertex}
    For any $\bu \in V^1_\pw$, we have
    $$
    \Pi^1_{e,\bfv} \bu = 0.
    $$
\end{lemma}
\begin{proof}
    We remind that $\Phi^{e,\bfv}_{\perp} = \Phi^e_\perp$ 
    and $\Phi^{e,\bfv}_{\parallel} = \Phi^\bfv$. 
    We plug in the corresponding properties of the antiderivative operators 
    \eqref{eq:proj_antiderivative_perp} and \eqref{eq:proj_antiderivative_vertex},
    $$
    \tPi^1_{e,\bfv} \bu
    = \nabla^e_\perp (P^e_\bfv - I^e_\bfv) \sum_{i=0}^n \zeta_{\perp,i} \Lambda^{0,e}_i.
    $$
    Then the claim is a consequence of $P^e_\bfv \Lambda^{0,e}_i = I^e_\bfv \Lambda^{0,e}_i$ just as in
    the edge case.
\end{proof}

Lemmas~\ref{lem:projTPi1Edge}, 
\ref{lem:projTPi1Vertex} and \ref{lem:projTPi1EdgeVertex} 
together now prove Lemma~\ref{lem:projTPi} for $\ell = 1$. 
Let us consider the case $\ell = 2$:

\begin{lemma}
    For any $f \in V^2_\pw$ and $g \in \{e, (e, \bfv)\}$, we have
    \begin{equation} 
        \tilde\Pi^2_g f = 0.
    \end{equation}
\end{lemma}
\begin{proof}

    For $g = e$, we look at Definition~\ref{def:Gamma2-edge}, which implies 
    \begin{equation}
        \Xi^{e, k}_\bi \perp V^2_k,
    \end{equation}
    by \eqref{eq:orthogonality_Theta0}.
    Thus, for $f = \sum_k \sum_\bi f^k_\bi \Lambda^{2, k}_\bi \in V^2_\cc= V^2_\pw$, we can write
    \begin{align}
        \Psi^e(f) = \sum_{k' \in \{-,+\} } \sum_{j = 0}^n \sprod{\Xi^{e,k'}_j}{f} \Lambda^{0,k'}_{e,j} 
        = \sum_{k' \in \{-,+\} }\sum_{j = 0}^{n} \sum_{i_1, i_2 = 0}^{n} f^k_\bi \underbrace{\sprod{\Xi^{e,k'}_j}{ \Lambda^{2, k}_\bi}}_{=0}\Lambda^{0,k'}_{e,j}  = 0,
    \end{align}
    and conclude with
    \begin{align}
        \tilde \Pi^2_e f &= D^{2,e} (P^e - I^e) \Psi^e(f) = 0.
    \end{align}
    Similar arguments hold in the case of $g = (e, \bfv)$.
\end{proof}

We now prove Lemma~\ref{lem:rangePiOne} which we recall for convenience:
\rangePiOne*

\begin{proof}
    It is easy to see that $\Pi^1$ maps to the patchwise
    space $V^1_\pw$, so that we need to show that its tangential 
    traces are continuous on any interior edge $e \in \cE$.
    Following the proof of \cite{cps_bounded_2025} we 
    consider the unit tangent vector $\btau_e$ of the edge $e$ defined in Section~\ref{sec:conformity_constraints}
    and $k \in \cK(e)$.
    Denoting by ${\cdot}|^k_e$ the restriction on $e$ 
    of the $\Omega_k$ piece of a broken field, we write
    \begin{equation*}
    \btau_e \cdot (\Pi^1 \bu)|^k_e = A^k_e  + B^k_e  + C^k_e + D^k_e
    \quad \text{ with } \quad
    \left\{
    \begin{aligned}
        A^k_e 
            &= \btau_e \cdot (\Pi^1_k \bu) |^k_e
        \\	
        B^k_e 
            &= \btau_e \cdot \sum_{e' \in \cE(k)} (\tilde \Pi^1_{e'} \bu)|^k_e
            \\
        C^k_e 
                &= \btau_e \cdot \sum_{\bfv \in \cV(e)} (\tilde \Pi^1_{\bfv} \bu)|^k_e
        \\
        D^k_e 
                &= \btau_e \cdot \sum_{\substack{\bfv \in \cV(e) \\ e' \in \cE(\bfv)}} (\tilde \Pi^1_{e',\bfv} \bu)|^k_e ~.
    \end{aligned}
    \right.
    \end{equation*}
    Here $\cE(k)$ denotes the set of edges of $\Omega_k$:
    the other edge corrections have no $\Omega_k$ piece, since $P^{e'} - I^{e'}$
    only produces functions on the patches in $\cK(e')$.
    To justify the restriction to $\bfv \in \cV(e)$ in $C^k_e$ and $D^k_e$, we
    observe that for $\psi \in V^0_k$ and $d \in \{1,2\}$, the tangential trace of
    $\nabla^k_d \psi$ on $e$ vanishes if $d$ is the logical direction transverse to $e$,
    as in \eqref{eq:btau_orthogonal_nabla_perp},
    and equals the derivative of $\psi|^k_e$ along $e$ otherwise. In both cases,
    \begin{equation} \label{eq:tangential_trace_principle}
        \btau_e \cdot (\nabla^k_d \psi)|^k_e \text{ only depends on } \psi|^k_e,
        \text{ and vanishes if } \psi|^k_e = 0.
    \end{equation}
    For a vertex $\bfv \notin \cV(e)$, the $\Omega_k$ pieces of the ranges of
    $P^\bfv - I^\bfv$ and $P^{e'}_\bfv - I^{e'}_\bfv$ are spanned by $\Lambda^{0,k}_\bfv$,
    which vanishes on $e$. By \eqref{eq:tangential_trace_principle}, the corresponding
    corrections do not contribute to the tangential trace on $e$.

    We now write $\Pi^1_k$ in the edge-based parametrization of $e$, which is
    allowed by Proposition~\ref{prop:invarianceProjections}.
    Using the definitions and \eqref{eq:btau_orthogonal_nabla_perp},
    \eqref{eq:btau_orthogonal_nabla_parallel},
    the patchwise projections read
    $$
    A^k_e = \btau_e \cdot \big(\nabla^e_\parallel \Phi^k_\parallel (\bu)\big) |^k_e
    =
    \btau_e \cdot \sum_{j=0}^n \sprod{\bTheta^{1,k}_{\parallel, j}}{\bu}
    \big( \nabla^e_\parallel \Lambda^{0,k}_{e,j}\big) |^k_e
    $$
    where $\Phi^k_\parallel$ denotes the operator $\Phi^k_d$ of Definition~\ref{def:Phi-k}
    with $d$ the logical direction along $e$,
    $\bTheta^{1,k}_{\parallel, j}$ is defined at \eqref{eq:bTheta-edge-par} and
    $\Lambda^{0,k}_{e,j}$ at \eqref{eq:Lambda_ke}.
    All the other patch-local basis functions $\Lambda^{0,k}_\bi$ vanish on $e$,
    so they do not contribute by \eqref{eq:tangential_trace_principle}.
    The perpendicular gradient vanishes due to \eqref{eq:btau_orthogonal_nabla_perp}.
    We use again \eqref{eq:btau_orthogonal_nabla_perp} and also \eqref{eq:btau_orthogonal_nabla_parallel}
    and are left with the following terms.
    The edge-based corrections read    
    $$
    \begin{aligned}
        B^k_e = B^k_{e, \conf} - B^k_{e, \parallel} + B^k_{e, \perp}
    \quad \text{ with } \quad
    \left\{
    \begin{aligned}
        B^k_{e, \conf}
            &= \btau_e \cdot \big(\nabla^e_\parallel P^e \Phi^e_\parallel (\bu)\big) |^k_e
        \\	
        B^k_{e, \parallel} 
            &= \btau_e \cdot \big(\nabla^e_\parallel I^e \Phi^e_\parallel (\bu) \big)|^k_e
            \\
            &= \btau_e \cdot \sum_{j=0}^n \sprod{\bGamma^{e,k}_{\parallel,j}}{\bu}
            \big(\nabla^e_\parallel \Lambda^{0,k}_{e,j}\big) |^k_e
            \\
        B^k_{e, \perp}
                &= \btau_e \cdot \sum_{e' \neq e} 
                    \big(\nabla^{e'}_\perp (P^{e'}-I^{e'}) \Phi^{e'}_\perp (\bu) \big)|^k_e ~.
    \end{aligned}
    \right.
    \end{aligned}
    $$
    In $B^k_{e,\perp}$, the edge $e'' \in \cE(k)$ opposite to $e$ does not contribute:
    on $\Omega_k$, the range of $P^{e''} - I^{e''}$ is spanned by the functions
    $\Lambda^{0,k}_{e'',m}$, which all vanish on $e$. Hence the sum in $B^k_{e,\perp}$
    reduces to the two edges $e' = e'(\bfv)$, $\bfv \in \cV(e)$, of $\Omega_k$ adjacent to $e$.
    Moreover, the vertex-based corrections read
    $$
    \begin{aligned}
        C^k_e = C^k_{e, \conf} - C^k_{e, \parallel}
    \quad \text{ with } \quad
    \left\{
    \begin{aligned}
        C^k_{e, \conf}
            &= \btau_e \cdot \sum_{\bfv \in \cV(e)}\big( \nabla^e_\parallel P^\bfv \Phi^\bfv (\bu)\big) |^k_e
        \\	
        C^k_{e, \parallel} 
            &= \btau_e \cdot \sum_{\bfv \in \cV(e)} \big(\nabla^e_\parallel I^\bfv \Phi^\bfv (\bu) \big)|^k_e
    \end{aligned}
    \right.
    \end{aligned}
    $$
    and the edge-vertex corrections are
    $$
    \begin{aligned}
        D^k_e = - D^k_{e, \conf} + D^k_{e, \parallel} - D^k_{e, \perp}
    \quad \text{ with } \quad
    \left\{
    \begin{aligned}
        D^k_{e, \conf}
            &= \btau_e \cdot \sum_{\bfv \in \cV(e)} \big(\nabla^e_\parallel P^e_\bfv 
            \Phi^{e,\bfv}_\parallel (\bu)\big) |^k_e
        \\	
        D^k_{e, \parallel} 
            &= \btau_e \cdot \sum_{\bfv \in \cV(e)} \big(\nabla^e_\parallel I^e_\bfv 
            \Phi^{e,\bfv}_\parallel (\bu)\big) |^k_e
        \\
        D^k_{e, \perp}
                &= \btau_e \cdot \sum_{\bfv \in \cV(e)} \big(\nabla^{e'}_\perp 
                (P^{e'}_\bfv - I^{e'}_\bfv)
                \Phi^{e',\bfv}_\perp (\bu)\big) |^k_e
    \end{aligned}
    \right.
    \end{aligned}
    $$
    where $e' = e'(\bfv)$ is the other edge contiguous to the vertex $\bfv$ 
    in the patch $k$.
    Above, the ``$\conf$'' terms are parallel gradients of continuous fields,
    so their tangential traces are single-valued on $e$.
    As for the other terms, we have 
    \begin{equation}
        A^k_e = B^k_{e,\parallel}
    \end{equation} 
    since $\bTheta^{1,k}_{\parallel, j} = \bGamma^{e,k}_{\parallel,j}$
    by Definition~\ref{def:Gamma-edge-parallel},
    \begin{equation}
        C^k_{e,\parallel} = D^k_{e,\parallel}
    \end{equation} 
    since we have $\Phi^{e,\bfv}_\parallel = \Phi^{\bfv}$ by definition, 
    $I^e_\bfv \phi = I^\bfv \phi$ holds on $\Omega_k$ for any $\phi \in V^0_\pw$,
    since both operators select the term $\Lambda^{0,k}_\bfv$ on $\Omega_k$.
    Finally 
    \begin{equation}
        B^k_{e,\perp} = D^k_{e,\perp}
    \end{equation} 
    since we have $\Phi^{e',\bfv}_\perp = \Phi^{e'}_\perp$ by definition, 
    $$
    I^{e'}_\bfv \phi |^k_e = I^{e'} \phi |^k_e,
    \qquad 
    P^{e'}_\bfv \phi |^k_e = P^{e'} \phi |^k_e,
    $$ 
    holds for any $\phi \in V^0_\pw$ as traces on $e$ (but not on $\Omega_k$).
    Indeed, writing $\phi = \sum_{k', \bi} c^{k'}_\bi \Lambda^{0,k'}_\bi$, the $\Omega_k$ pieces
    of $I^{e'}\phi$ and $P^{e'}\phi$ are
    $\sum_{m=0}^n c^{k}_{\bi^k(e',m)} \Lambda^{0,k}_{e',m}$ and
    $\sum_{m=0}^n c^{k_-(e')}_{\bi^-(e',m)} \Lambda^{0,k}_{e',m}$, respectively.
    Among the $\Lambda^{0,k}_{e',m}$, only $\Lambda^{0,k}_{e',i^{e'}(\bfv)} = \Lambda^{0,k}_\bfv$
    does not vanish on $e$, and the corresponding terms are exactly
    the $\Omega_k$ pieces of $I^{e'}_\bfv\phi$ and $P^{e'}_\bfv\phi$.
    The claim then follows from \eqref{eq:tangential_trace_principle},
    since $\nabla^{e'}_\perp$ is the derivative along $e$ on $\Omega_k$.
    This shows that the tangential traces of $\Pi^1 \bu$ are
    single valued on any edge, and thus establishes Lemma~\ref{lem:rangePiOne}.
\end{proof}



\subsection{Proof of the commuting properties}
\label{sec:proof_comm}

We now prove Lemma~\ref{lem:commPiPw} which we recall for convenience:
\commPiPw*

\begin{proof}
Let $k \in \cK$ be arbitrary. We then show
$$
\Pi^1_k \nabla \phi = \nabla^k \Pi^0_k \phi
$$
and \eqref{eq:CommPiPw1} follows by summing over $k$. We want to apply integration by parts. 
We know that $-\Div \bTheta^{1,k}_{d,\bi} = \Theta^{0,k}_\bi$ from 
\eqref{eq:DivTheta1}. For the flux, we use property \eqref{eq:transform_trace_normal}
of the pushforward 
and \eqref{eq:flux_Theta1_hat}. Define $d' = 3 - d$.
$$
\sprod{\bn^k \cdot \bTheta^{1,k}_{d,\bi}}{\phi}_{\partial \Omega_k}
= \sprod{\hat\bn \cdot \check\bTheta^1_{d,\bi}}{\hat\phi^k}_{\partial \hat\Omega}
= - \int_0^1 \theta_{i_{d'}} \hat\phi^k|_{x_d = 0}
\eqqcolon \gamma_{i_{d'}}
$$
So then with $\nabla^k = \nabla^k_1 + \nabla^k_2$ and \eqref{eq:DerivativeSumBasisFunctions}
$$
\Pi^1_k \nabla \phi
= \sum_{d\in\{1,2\}} \sum_{i_1, i_2 =0}^n \sprod{\bTheta^{1,k}_{d,\bi}}{\nabla\phi} 
    \nabla^k_d \Lambda^{0,k}_\bi
= \nabla^k \sum_{i_1, i_2 =0}^n \sprod{\Theta^{0,k}_\bi}{\phi} 
    + \sum_{d\in\{1,2\}}\sum_{i_{d'}=0}^n \gamma_{i_{d'}} \nabla^k_d \sum_{i_d=0}^n \Lambda^{0,k}_\bi
\overset{\strut\text{\eqref{eq:DerivativeSumBasisFunctions}}}{=} \nabla^k \Pi^0_k\phi.
$$
Regarding the second equation, we consider the patchwise projection $\Pi^1_k$ defined in \eqref{eq:Pi1PW} on the single patch $k \in \cK$.
We first apply the relation \eqref{curl-D2k} and Definition~\ref{def:Phi-k} to obtain
\begin{equation}
    \curl^k \Pi^1_k \bu = \curl^k \sum_{d \in \{1, 2\} } \nabla^k_d \Phi^k_d(\bu) = D^{2, k} (\Phi^k_2 - \Phi^k_1)(\bu) = D^{2, k} \sum_{i_1, i_2 = 0}^{n} \sprod{\bTheta^{1,k}_{2, \bi} - \bTheta^{1,k}_{1, \bi}}{\bu} \Lambda^{0,k}_\bi.
\end{equation}

Inserting relation \eqref{eq:bcurl-gamma-k} and performing integration by parts, we obtain
\begin{equation}
    D^{2,k} \sum_{i_1, i_2 = 0}^{n} \sprod{\bcurl^k \Theta^{2, k}_\bi}{\bu} \Lambda^{0,k}_\bi = D^{2, k} \underbrace{ \sum_{i_1, i_2 = 0}^{n} \sprod{ \Theta^{2, k}_\bi}{\curl^k \bu} \Lambda^{0,k}_\bi}_{ = \Psi^k(\curl^k \bu)} - \underbrace{D^{2, k} \sum_{i_1, i_2 = 0}^{n} \left(\int_{\partial \Omega_k}\Theta^{2, k}_\bi( \bu \cdot \btau_{\partial\Omega_k}) \right)  \Lambda^{0,k}_\bi}_{= 0}.
\end{equation}
The later part vanishes as all the boundary integrals are either zero or constant in one spatial direction, which gets removed by the differential operator $D^{2, k}$. 
Let us introduce the shorthand notation
\begin{equation}
    \{\hat x_1 = s\} \coloneqq F_k(\{s\} \times [0,1])\quad \text{for }s\in\{0,1\}
\end{equation}
and analogous for $\hat x_2$.
As an example for the vanishing boundary part, consider the boundary edge 
$\{\hat x_1 = 0\}$, 
where the values of $\Theta^{2, k}_\bi$ are given in \eqref{eq:gamma-k-bd} and we have
\begin{equation} \label{eq:int-by-parts-bc-V2}
    \begin{aligned}
    D^{2, k} \sum_{i_1, i_2 = 0}^{n} \left( \int_{\{\hat x_1 = 0\}} \Theta^{2, k}_\bi (\bu \cdot \tau_2) \right) \Lambda^{0,k}_\bi 
    &=   D^{2, k} \sum_{i_1, i_2 = 0}^{n} \left( \int_0^1 \bar \theta_{i_2}(\hx_2) \hat \bu_2(0, \hat x_2)  \dd \hat x_2 \right) \Lambda^{0,k}_\bi 
    \overset{\strut\text{Lemma~\ref{lem:DerivativeSumBasisFunctions}}}{=} 0.
\end{aligned}
\end{equation}

In total with Definition~\ref{def:Psi-k} and Definition~\ref{tPi2_intro}, we showed for the patchwise projection 
\begin{equation}
    \curl^k \Pi^1_k \bu = D^{2,k} \sum_{i_1, i_2 = 0}^{n} \sprod{\bcurl^k \Theta^{2, k}_\bi}{\bu} \Lambda^{0,k}_\bi = D^{2, k} \sum_{i_1, i_2 = 0}^{n} \sprod{ \Theta^{2, k}_\bi}{\curl^k \bu} \Lambda^{0,k}_\bi = D^{2, k} \Psi^k( \curl^k \bu) = \Pi^2_k \curl^k \bu.
\end{equation}
\end{proof}

We now prove Lemma~\ref{lem:commTPi} which we recall for convenience:
\commTPi*

We will start by proving \eqref{eq:commTPi1}. 
We will show the statement first for the edge correction
$\tilde\Pi^1_e$, then the vertex correction $\tilde\Pi^1_\bfv$ and then the edge--vertex correction
$\tilde\Pi^1_{e,\bfv}$. 

We start with lemmas about the edge antiderivative operators 
$\Phi^e_d$, $d\in\{\perp, \parallel\}$ which are defined at Definition~\ref{def:Phi-e-d}.
In order to prove these lemmas, we will use for any edge $e$ the 
edge-based parametrization defined in Section~\ref{sec:reparametrizations}. We remind 
of the notation where objects related to the patch $k_+(e)$ will often be referred to
by a $+$ and analogous for $k_-(e)$. For example, the basis function $\Lambda^{0,k_+(e)}_{e,i}$
and $\Lambda^{0,k_-(e)}_{e,i}$ will 
be denoted as $\Lambda^{0,+}_{e,i}$ and $\Lambda^{0,-}_{e,i}$, respectively.

Let us start with the parallel part of the edge correction.
\begin{lemma}\label{lem:comm_TPi_parallel}
Let $e$ be an interior edge. For $\phi \in H^1(\Omega)$, there exist $\gamma^e_k \in \RR$, $k\in\{+,-\}$ s.t.
\begin{equation}\label{eq:antiderivative_parallel_property}
    \Phi^e_\parallel(\nabla \phi) = I^e\Pi^0_\pw\phi + \sum_{k\in \{+,- \}}\gamma^e_k \sum_{i=0}^n \Lambda^{0,k}_{e,i}
\end{equation}
In particular, we have
\begin{equation}\label{eq:comm_TPi_parallel}
    \nabla^e_\parallel (P^e - I^e) \Phi^e_\parallel \nabla\phi
    = \nabla^e_\parallel \tilde\Pi^0_{e}\phi
\end{equation}
\end{lemma} 
\begin{proof}
    Be reminded that by definition 
    $\bGamma_{\parallel,i}^{e,k} = \bTheta^{1, k}_{\parallel,i}$ and it is supported in $\overline\Omega_k$
    for $k\in\{+,-\}$.
    Use integration by parts and
    \eqref{eq:regularity_gamma_edge},
    \begin{align*}
        \Phi^e_\parallel \nabla\phi 
        & = \sum_{k \in \{ +,- \}} \sum_{i=0}^n \langle \bGamma_{\parallel,i}^{e,k},  
            \nabla\phi\rangle \Lambda^{0,k}_{e,i}
        \\ &= \sum_{k \in \{ +,- \}} \sum_{i=0}^n \left(\langle \Theta^{0,k}_{e,i}, \phi \rangle
            + \sprod{\bn \cdot \bGamma_{\parallel,i}^{e,k}}{\phi}_{\partial\Omega_k} \right)
            \Lambda^{0,k}_{e,i}
    \end{align*}
    It is easy to see from the definitions of $\Pi^0_\pw$ and $I^e$ that
    $$
    \sum_{k \in \{ +,- \}} \sum_{i=0}^n 
    \langle \Theta^{0,k}_{e,i}, \phi \rangle\Lambda^{0,k}_{e,i}
    = I^e \Pi^0_\pw \phi
    $$
    For the boundary terms, we get the flux of the pullback of $\bGamma_{\parallel,i}^{e,+}$
    from \eqref{eq:flux_Theta1_hat}
    and hence after using property \eqref{eq:transform_trace_normal} of the pushforward
    $$
    \sprod{\bn \cdot \bGamma_{\parallel,i}^{e,+}}{\phi}_{\partial\Omega_+}
    = \sprod{\hat\bn \cdot \check\bTheta^1_{\parallel,i}}{\hat\phi^+}_{\partial\hat\Omega}
    = \int_0^1 (-\theta_0(x_1)) \hat{\phi}^+(x_1, 0) dx_1
    \eqqcolon \gamma^e_{+}.
    $$
    In an analogous way, we obtain
    $$
    \sprod{\bn \cdot \bGamma_{\parallel,i}^{e,-}}{\phi}_{\partial\Omega_-}
    = \int_0^1 (-\theta_0(x_2)) \hat{\phi}^-(0, x_2) dx_2
    \eqqcolon \gamma^e_{-}
    $$
    which proves \eqref{eq:antiderivative_parallel_property}.

    In order to obtain the second equation \eqref{eq:comm_TPi_parallel},
    we can now plug in \eqref{eq:antiderivative_parallel_property},
    and $(P^e - I^e)I^e = P^e - I^e$, which gives us
    $$
    \nabla^e_\parallel (P^e - I^e) \Phi^e_\parallel \nabla\phi
    = \nabla^e_\parallel \tilde\Pi^0_e \phi 
        + \nabla^e_\parallel (P^e - I^e)\sum_{k\in \{+,- \}}\gamma^e_k 
        \sum_{i=0}^n \Lambda^{0,k}_{e,i}
    $$
    and then it follows from Lemma~\ref{lem:DerivativeProjectedSumEdgeFunctions}.
\end{proof}

Next, we move to the perpendicular part.
\begin{lemma}\label{lem:comm_TPi_perp}
    Let $e$ be an interior edge.
    For any $\phi \in H^1(\Omega)$, there exist $\zeta_{\perp,i} \in \RR$, 
    $i=0, ..., n$, s.t.
    \begin{equation}\label{eq:antiderivative_perp_property}
    \Phi^e_\perp(\nabla \phi) = I^e\Pi^0_\pw\phi + \sum_{i=0}^n \zeta_{\perp,i}  \Lambda^{0,e}_{i}.
    \end{equation}

    In particular, we have
    \begin{equation}\label{eq:comm_TPi_perp}
        \nabla^e_\perp (P^e - I^e) \Phi^e_\perp \nabla\phi
        = \nabla^e_\perp \tilde\Pi^0_{e}\phi
    \end{equation}
\end{lemma}
\begin{proof}
    We know from \eqref{eq:regularity_gamma_edge} 
    that $\bGamma^{e,k}_{\perp, i} \in H(\Div,\Omega(e))$ and 
    $
    -\Div \bGamma^{e,k}_{\perp, i} = \Theta^{0,k}_{e,i}.
    $
    So
    \begin{align}
        \Phi^e_\perp \nabla\phi 
        &= \sum_{k\in\{+,-\}} \sum_{i=0}^n \sprod{\bGamma^{e,k}_{\perp,i}}{\nabla\phi} 
            \Lambda^{0,k}_{e,i} \nonumber
        \\ &= \sum_{k\in\{+,-\}} \sum_{i=0}^n (\sprod{\Theta^{0,k}_{e,i}}{\phi} 
            + \sprod{\bn \cdot \bGamma^{e,k}_{\perp,i}}{\phi}_{\partial\Omega(e)}) 
            \Lambda^{0,k}_{e,i} \label{eq:comm_antiderivative_perp_sum_boundary}
    \end{align}
    Let us look at the boundary terms. Use the definition of $\bGamma^{e,+}_{\perp,i}$ 
    (Definition~\ref{def:Gamma-edge-perp}), the trace property of the pushforward \eqref{eq:transform_trace_normal}
    and the flux values of the logical fields 
    $\check\bTheta^1_{\perp,i}$ and $\be_2 \theta_i \otimes 1$ 
    which can be found in \eqref{eq:flux_Theta1_hat}
    and \eqref{eq:flux_theta_otimes_one},
    $$
    \int_{\partial\Omega(e)}\bn \cdot \bGamma^{e,+}_{\perp,i} \phi
    = \int_{\partial\Omega_+ \setminus e}\bn \cdot \bTheta^{1, +}_{\perp,i} \phi
        - \int_{\partial\Omega_- \setminus e}\bn \cdot \tilde\cF^1_-(\be_2 \theta_i \otimes 1) \phi
    = - \int_0^1 \theta_i(\hat x_1) \hat\phi^-(\hat x_1,1) \, d\hat x_1
    \eqqcolon \zeta_{\perp,i}
    $$
    Similarly, we have
    $$
    \int_{\partial\Omega(e)}\bn \cdot \bGamma^{e,-}_{\perp,i} \phi
    = \zeta_{\perp,i}
    $$
    which can be seen by using
    the fluxes of the logical fields from \eqref{eq:flux_Theta1_hat} and
    again \eqref{eq:flux_theta_otimes_one}.
    \eqref{eq:antiderivative_perp_property} follows now by plugging 
    this into \eqref{eq:comm_antiderivative_perp_sum_boundary}
    and remembering the definition of $\Lambda^{0,e}_i$ \eqref{eq:Lambda_e}.

    To prove \eqref{eq:comm_TPi_perp} we continue using 
    $P^e \Lambda^{0,e}_i =\Lambda^{0,e}_i = I^e\Lambda^{0,e}_{i}$
    and $(P^e - I^e)I^e = P^e - I^e$,
    $$
    \nabla_\perp (P^e - I^e) \Phi^e_\perp \nabla\phi
    = \nabla_\perp \tilde \Pi^0_e\phi + \nabla_\perp (P^e - I^e) \sum_{i=0}^n \zeta_{\perp,i}  \Lambda^{0,e}_{i}
    = \nabla_\perp \tilde \Pi^0_e\phi.
    $$
\end{proof}

We can now prove the first part \eqref{eq:commTPi1} of 
Lemma~\ref{lem:commTPi} for $g=e$.
\begin{lemma}\label{lem:commTPiEdge}
    Let $e$ be an arbitrary edge. For any $\phi \in H^1(\Omega)$,
    $$
    \tilde{\Pi}^1_e \nabla \phi = \nabla_\pw \tilde\Pi^0_e \phi
    $$
\end{lemma}
\begin{proof}
    If $e$ is a boundary edge, $P^e = I^e$ and the statement is trivially true.

    If $e$ is an interior edge, it is an easy consequence of Lemmas
    \ref{lem:comm_TPi_parallel} and \ref{lem:comm_TPi_perp}
    and using $\nabla^e_\parallel + \nabla^e_\perp = \nabla_\pw$ in $\Omega(e)$.
\end{proof}

The next step is to prove \eqref{eq:commTPi1} for $g=\bfv$. In order to do so, we switch 
the parametrization from an edge-based to a vertex-based one as described in 
Section~\ref{sec:reparametrizations}. We remind of the definition
$K = K(\bfv) = |\mathcal{K}(\bfv)|$, i.e. the number of patches attached to a vertex $\bfv$.
Here, we will often refer to quantities related to
a patch index $k_r = k_r(\bfv)$, $r\in\ZZ_K$, just by the local index $r$, e.g. the basis function
at the vertex 
$\Lambda^{0,k_r}_\bfv$ might be referred to just as $\Lambda^{0,r}_\bfv$. 

We start with a lemma concerning the properties $\bGamma^\bfv_r$ defined at 
Definition~\ref{def:gamma_vertex}.

\begin{lemma}\label{lem:gamma_vertex}
    $\{ \beta^r\}_{r\in\ZZ_K}$ is the partition of unity used to define 
    $\bGamma^\bfv_r$.
    Define
    $$
    \eta_\bfv = \sum_{r \in \ZZ_K} \beta^r \Theta^{0,r}_\bfv
    $$
    then we have
    $$
    \bGamma^\bfv_r \in H_0(\Div; \Omega(\bfv))
    $$ 
    and
    $$
    -\Div \bGamma^\bfv_r = \Theta^{0,r}_\bfv - \eta_\bfv.
    $$
\end{lemma}
\begin{proof}
    Assume first that $\bfv$ is an inner vertex.
    Check that the flux condition \eqref{eq:conformity_Hdiv_Omega_v} 
    is satisfied at edges between the patches 
    around the vertex
    which reads
    \begin{equation}\label{eq:flux_condition_Gamma_v}
        \left((\tcF^1_s)^{-1} \bGamma^\bfv_r\right)_1 (0,t)
        = -\left((\tcF^1_{s+1})^{-1} \bGamma^\bfv_{r}\right)_2 (t,0)
        \quad \forall t\in(0,1).
    \end{equation}
    for $s\in \ZZ_K$.
    For the values of the pullback, we have from \eqref{eq:flux_Theta1_hat}
    \begin{equation}
        \left((\tcF^1_s)^{-1} \bGamma^\bfv_r \right)_1 (0,t) = \alpha^{r,s}_1 \theta_0(t)
    \end{equation}
    and 
    \begin{equation}
        \left((\tcF^1_{s+1})^{-1} \bGamma^\bfv_{r}\right)_2 (t,0) = \alpha^{r,s+1}_2 \theta_0(t)
    \end{equation}
    So \eqref{eq:flux_condition_Gamma_v} holds because $-\alpha^{r,s}_1 = \alpha^{r,s+1}_2$ holds by definition.
    We also know from \eqref{eq:flux_Theta1_hat}
    and the transformation of the fluxes \eqref{eq:transform_trace_normal_edge}
    that the fluxes of $\bTheta^{1, s}_{d, \bfv}$ vanish on $\partial\Omega(\bfv)$
    and so 
    $\bGamma^\bfv_r \in H_0(\Div,\Omega(\bfv))$.

    If $\bfv$ is a boundary vertex, then $e_s$ are interior edges
    for $s=1,..., K-1$ (cf.~Figure~\ref{fig:sketch_omega_v}) where the flux condition is satisfied due to the argument above for 
    $ K > 1$ and 
    if $K=1$, there are no interior edges.
    Thanks to $\alpha^{r,0}_2 = -\alpha_1^{r,K-1} = 0$,
    $$
    \bGamma^\bfv_r \cdot \bn |_{e_0}
    = 0
    \quad \text{and} \quad \bGamma^\bfv_r \cdot \bn |_{e_K}
    = 0
    $$
    So the boundary fluxes vanish as well and we get for the boundary case again
    $\bGamma^\bfv_r \in H_0(\Div,\Omega(\bfv))$.

    We return to the general case, where $\bfv$ can be an inner or boundary vertex.
    On each patch $\Omega_s$, since $\bTheta^{1, s}_{d, \bfv} = \bTheta^{1, k_s}_{d,\bm 0}$ we know
    that $- \Div \bTheta^{1, s}_{d, \bfv} = \Theta^{0,k_s}_{\bm 0} = \Theta^{0,s}_\bfv$ and thus
    \begin{align*}
        -\Div \bGamma^\bfv_r|_{\Omega_s}
        = (\alpha^{r,s}_1 + \alpha^{r,s}_2) \Theta^{0,s}_\bfv
        \overset{\strut\text{\eqref{eq:alpha_diff_s}}}{=}
        (\delta_{r,s} - \beta^s) \Theta^{0,s}_\bfv
        = (\Theta^{0,r}_\bfv - \eta_\bfv)|_{\Omega_s}
    \end{align*}
\end{proof}

Now we can move on to a lemma about the vertex antiderivative operator defined at
Definition~\ref{def:Phi-v} and prove Lemma~\ref{lem:commTPi} for $\ell=1$ and $g=\bfv$.
\begin{lemma}\label{lem:commTPiVertex}
    For any $\phi\in H^1(\Omega)$, there exists $\zeta_\bfv \in \RR$ s.t.
    \begin{equation}
        \Phi^\bfv \nabla \phi = I^\bfv\Pi^0_{\pw}\phi + \zeta_\bfv \Lambda^{0,\bfv} 
        \label{eq:commuting_phi_v}
    \end{equation}
    This implies for the vertex correction
    \begin{equation}\label{eq:comm_TPi_vertex}
        \tilde{\Pi}^1_\bfv \nabla \phi = \nabla_\pw \tilde\Pi^0_\bfv \phi.
    \end{equation}
\end{lemma}
\begin{proof}
    Use integration by parts and then Lemma~\ref{lem:gamma_vertex},
    \begin{align*}
        \Phi^\bfv \nabla \phi
        &= \sum_{r\in\ZZ_K} \sprod{\bGamma^\bfv_r}{\nabla\phi} \Lambda^{0,r}_\bfv
        = \sum_{r\in\ZZ_K} \sprod{-\Div \bGamma^\bfv_r}{\phi} \Lambda^{0,r}_\bfv
        = \sum_{r\in\ZZ_K} \sprod{\Theta^{0,r}_\bfv}{\phi} \Lambda^{0,r}_\bfv 
            - \sprod{\eta_\bfv}{\phi} \sum_{r \in \ZZ_K} \Lambda^{0,r}_\bfv
    \end{align*}
    and then \eqref{eq:commuting_phi_v} follows by using
    $$
    \sum_{r\in\ZZ_K} \sprod{\Theta^{0,r}_\bfv}{\phi} \Lambda^{0,r}_\bfv = I^\bfv\Pi^0_\pw \phi
    $$
    and defining $\zeta_\bfv \coloneqq -\sprod{\eta_\bfv}{\phi}$.

    For \eqref{eq:comm_TPi_vertex}, we plug in \eqref{eq:commuting_phi_v}
    and the definition of $\Lambda^{0,\bfv}$ at \eqref{eq:Lambda_v},
    $$
    \tilde\Pi^1_\bfv \nabla \phi
    = \nabla_\pw(P^\bfv - I^\bfv)(I^\bfv\Pi^0_{\pw}\phi + \zeta_\bfv \Lambda^{0,\bfv})
    $$
    and use then
    $$
    (P^\bfv - I^\bfv)I^\bfv = P^\bfv - I^\bfv
    $$
    and 
    $$
    (P^\bfv - I^\bfv) \Lambda^{0,\bfv} = 0.
    $$
\end{proof}

At last, we prove \eqref{eq:commTPi1} for $g=(e,\bfv)$.
\begin{lemma}\label{lem:CommTPiEdgeVertex}
    For $\phi \in H^1(\Omega)$
    \begin{equation}\label{eq:CommTPiEdgeVertex}
        \tilde{\Pi}^1_{e,\bfv} \nabla \phi = \nabla_\pw \tilde \Pi^0_{e,\bfv} \phi.
    \end{equation}
\end{lemma}
\begin{proof}
    For boundary edges as for the edge correction, there is in fact nothing to prove because
    $$
    P^e_\bfv = I^e_\bfv
    $$
    and so both sides of \eqref{eq:CommTPiEdgeVertex} vansish.

    For an interior edge $e$, be reminded that
    $$
    \Phi^{e,\bfv}_\parallel = \Phi^{\bfv}, 
    \quad \Phi^{e,\bfv}_\perp = \Phi^{e}_\perp 
    $$
    We just have to combine the corresponding statements about these
    operators, \eqref{eq:antiderivative_parallel_property} and 
    \eqref{eq:antiderivative_perp_property},
    to get
    \begin{align*}
        \tilde{\Pi}^1_{e,\bfv} \nabla \phi
        &= \nabla^e_\parallel (I^e_\bfv - P^e_\bfv) \Phi^\bfv \nabla \phi
            + \nabla^e_\perp (I^e_\bfv - P^e_\bfv) \Phi^e_\perp \nabla \phi
        \\ &= \nabla^e_\parallel (I^e_\bfv - P^e_\bfv) (I^\bfv \Pi^0_\pw \phi + \zeta_\bfv \Lambda^{0,\bfv})
            + \nabla^e_\perp (I^e_\bfv - P^e_\bfv) \big(I^e \Pi^0_\pw \phi 
            + \sum_{i=0}^n \zeta_{\perp,i} \Lambda^{0,e}_i\big)
    \end{align*}
    Use
    $$
    (I^e_\bfv - P^e_\bfv)\Lambda^{0,\bfv} = (I^e_\bfv - P^e_\bfv)\Lambda^{0,e}_i = 0
    $$
    and
    $$
    (I^e_\bfv - P^e_\bfv) I^e = (I^e_\bfv - P^e_\bfv) I^\bfv = I^e_\bfv - P^e_\bfv.
    $$
    Then the result follows from $\nabla^e_\parallel + \nabla^e_\perp = \nabla_\pw$
    in $\Omega(e)$.
\end{proof}

Lemmas~\ref{lem:commTPiEdge}, \ref{lem:commTPiVertex} and \ref{lem:CommTPiEdgeVertex} 
prove the first equation \eqref{eq:commTPi1} of Lemma~\ref{lem:commTPi}.
We will now turn our attention 
to the second equation \eqref{eq:commTPi2}.
We start with the case $g = e$.
\begin{lemma}
    \begin{equation}
    \curl_\pw \tilde{\Pi}^1_e \bu = \tilde{\Pi}^2_e \curl \bu
    \quad 
    \text{ for all } ~ \bu \in H(\curl;\Omega).
    \end{equation}
\end{lemma}
\begin{proof}
            Let $e \in \cE$ be an interior edge, then the edge-based correction terms from \eqref{tPi1_intro} can be written, using Lemma~\ref{lem:D2e}, as
        \begin{equation}
            \begin{aligned}
            \curl_\pw \tilde \Pi^1_e \bu &= \curl_\pw \sum_{d \in \{\parallel, \perp\}} \nabla^e_d (P^e - I^e) \Phi^e_{d}(\bu) \\
            &=D^{2, e} (P^e - I^e)\left( \Phi^e_\perp - \Phi^e_\parallel \right)(\bu) \\
            &= D^{2, e} (P^e - I^e) \sum_{i = 0}^{n}\left(  \sprod{\bGamma^{e, +}_{\perp, i} - \bGamma^{e, +}_{\parallel, i}}{\bu} \Lambda^{0,+}_{e, i} +  \sprod{\bGamma^{e, -}_{\perp, i} - \bGamma^{e, -}_{\parallel, i}}{\bu} \Lambda^{0,-}_{e, i}\right),
            \end{aligned}
        \end{equation}
        where we inserted Definition~\ref{def:Phi-e-d}.

                Our goal is to use relation \eqref{eq:b-curl-gamma-e}, for which we have to add conforming basis functions $\Lambda^{0,e}_i$, which are in the kernel of $(P^e - I^e)$, such that the contributions to the negative patch cancel out:  
    \begin{equation}
        \begin{aligned}
            &(P^e - I^e) \sum_{i = 0}^{n} \left( \sprod{\bGamma^{e, +}_{\perp, i} - \bGamma^{e, +}_{\parallel, i}}{\bu} \Lambda^{0,+}_{e, i} +   \sprod{\bGamma^{e, -}_{\perp, i} - \bGamma^{e, -}_{\parallel, i}}{\bu} \Lambda^{0,-}_{e, i}\right)\\
            &= (P^e - I^e) \sum_{i = 0}^{n} \left( \sprod{\bGamma^{e, +}_{\perp, i} - \bGamma^{e, +}_{\parallel, i}}{\bu} \Lambda^{0,+}_{e, i} +  \sprod{\bGamma^{e, -}_{\perp, i} - \bGamma^{e, -}_{\parallel, i}}{\bu} \Lambda^{0,-}_{e, i} - \sprod{\bGamma^{e, -}_{\perp, i} - \bGamma^{e, -}_{\parallel, i}}{\bu} \Lambda^{0,e}_i \right) \\
            &= (P^e - I^e) \sum_{i = 0}^{n} \left(\sprod{ (\bGamma^{e, +}_{\perp, i} - \bGamma^{e, +}_{\parallel, i}) - (\bGamma^{e, -}_{\perp, i} - \bGamma^{e, -}_{\parallel, i})}{\bu} \Lambda^{0,+}_{e, i} +  \sprod{\underbrace{(\bGamma^{e, -}_{\perp, i} - \bGamma^{e, -}_{\parallel, i}) - (\bGamma^{e, -}_{\perp, i} - \bGamma^{e, -}_{\parallel, i})}_{= 0}}{\bu} \Lambda^{0,-}_{e, i} \right)\\
            &\overset{\mathclap{\strut\eqref{eq:b-curl-gamma-e}}}{=}  (P^e - I^e) \sum_{i = 0}^{n} \sprod{ \bcurl_\pw (\Xi^{e,+}_i - \Xi^{e,-}_i)}{\bu} \Lambda^{0,+}_{e, i}.
        \end{aligned}
    \end{equation}

            We perform integration by parts, where the boundary terms vanish with similar arguments as in patchwise case,  and do the same trick as before to conclude:  
    \begin{equation}
        \begin{aligned}
            &D^{2,e} (P^e - I^e) \sum_{i = 0}^{n} \sprod{ \bcurl_\pw (\Xi^{e,+}_i - \Xi^{e,-}_i)}{\bu} \Lambda^{0,+}_{e, i} \\
            &= D^{2,e}(P^e - I^e) \sum_{i = 0}^{n} \left( \sprod{ \Xi^{e,+}_i - \Xi^{e,-}_i}{\curl_\pw \bu} \Lambda^{0,+}_{e, i} \right) 
            - \underbrace{D^{2,e}(P^e - I^e) \sum_{i = 0}^{n} \left(\int_{\partial \Omega(e)} (\Xi^{e,+}_i - \Xi^{e,-}_i) (\bu \cdot \tau_{\partial\Omega(e)}) \right) \Lambda^{0,+}_{e, i}}_{= 0} \\
            &= D^{2,e}(P^e - I^e) \sum_{i = 0}^{n} \left(\sprod{ \Xi^{e,+}_i - \Xi^{e,-}_i}{\curl_\pw \bu} \Lambda^{0,+}_{e, i} + \sprod{ \Xi^{e,-}_i}{\curl_\pw \bu} \Lambda^{0,e}_{i}\right)\\
            &= D^{2,e}(P^e - I^e) \sum_{k \in \{-, +\}} \sum_{i = 0}^{n} \sprod{ \Xi^{e,k}_i}{\curl_\pw \bu} \Lambda^{0,k}_{e, i} \\
            &= D^{2,e}(P^e - I^e) \Psi^e(\curl_\pw \bu) = \tilde \Pi^2_e \curl_\pw \bu,
        \end{aligned}
    \end{equation}
    where we inserted Definition~\ref{def:Psi-edge} and definition \eqref{tPi2_intro} in the final steps. 
    $\bu \in H(\curl;\Omega)$ then implies $\curl_\pw \bu = \curl \bu$.
\end{proof}

In the case $g = \bfv$ in equation \eqref{eq:commTPi2} of Lemma~\ref{lem:commTPi}, there is nothing to prove as the vertex-corrections, which are defined in \eqref{tPi1_intro} as a patchwise gradient, vanish: 
        \begin{equation}
            \curl_\pw \tilde\Pi^1_\bfv \bu = \underbrace{\curl_\pw \nabla_\pw}_{= 0} (P^\bfv - I^\bfv) \Phi^\bfv(\bu) = 0.
        \end{equation}

To conclude, we consider the second equation \eqref{eq:commTPi2} of Lemma~\ref{lem:commTPi} in the case $g = (e, \bfv)$:

\begin{lemma}
    \begin{equation}\label{eq:commTPi2EdgeVertex}
    \curl_\pw \tilde{\Pi}^1_{e,\bfv} \bu = \tilde{\Pi}^2_{e,\bfv} \curl \bu
    \quad 
    \text{ for all } ~ \bu \in H(\curl;\Omega).
    \end{equation}
\end{lemma}
\begin{proof}
If $e$ is a boundary edge, then $P^e_\bfv = I^e_\bfv$ and both sides of 
\eqref{eq:commTPi2EdgeVertex} vanish. 

If $e$ is an interior edge, then 
we commence for the edge--vertex corrections as in the edge-case by using the definition in \eqref{tPi1_intro}, Definition~\ref{def:Phi-e-v} and applying Lemma~\ref{lem:D2e}:
        \begin{align}
            \curl_\pw \tilde \Pi^1_{e , \bfv} \bu = \curl_\pw \sum_{d \in \{\parallel, \perp\}} \nabla^e_d (I^e_\bfv - P^e_\bfv) \Phi^{e, \bfv}_d(\bu) 
            = D^{2, e} (I^e_\bfv - P^e_\bfv) \left( \Phi^{e}_\perp - \Phi^\bfv \right)(\bu).
        \end{align}
        Due to $I^e_\bfv$ and $P^e_\bfv$ all summands from $\Phi^{e}_\perp$
        will vanish except the vertex-related ones.
        Insert Definition~\ref{def:Phi-e-d} and Definition~\ref{def:Phi-v} to obtain
        \begin{align}
            (I^e_\bfv - P^e_\bfv) \Phi^{e}_\perp(\bu) &= (I^e_\bfv - P^e_\bfv) \sum_{k \in \{-, +\}} \sprod{\bGamma^{e, k}_{\perp, i^e(\bfv)}}{\bu}\Lambda^{0,k}_{\bfv},
        \end{align}
        and
        \begin{align}
            (I^e_\bfv - P^e_\bfv) \Phi^{\bfv} &= (I^e_\bfv - P^e_\bfv) \sum_{r \in \cK(e)} \sprod{\bGamma^\bfv_r}{\bu} \Lambda^{0,r}_\bfv.
        \end{align}
        
        We switch now to the vertex-based parametrization for the remainder of the proof.
        Reminding that $k_{r_-(e)} = k_-(e)$ and $k_{r_+(e)} = k_+(e)$
        and the fact that $\Lambda^{0,e}_\bfv$ is in the kernel of $(I^e_\bfv - P^e_\bfv)$, we can use the same trick as before in order to remove the contributions on the $k_-(e)$-patch, which allows us to apply Lemma~\ref{lem:gamma-v-diff} (see below), i.e.
        \begin{equation}\label{eq:edge_vertex_last}
        \begin{aligned}
            \curl_\pw \tilde \Pi^1_{e , \bfv} \bu&=D^{2, e} (I^e_\bfv - P^e_\bfv) \left( \Phi^{e}_\perp - \Phi^\bfv \right)(\bu) \\
            &= D^{2, e} (I^e_\bfv - P^e_\bfv) \left(  \sprod{\bGamma^{e, k_+(e)}_{\perp, i^e(\bfv)} - \bGamma^\bfv_{r_+(e)} }{\bu}  \Lambda^{0,k_+(e)}_\bfv  + \sprod{\bGamma^{e, k_-(e)}_{\perp, i^e(\bfv)} - \bGamma^\bfv_{r_-(e)} }{\bu}  \Lambda^{0,k_-(e)}_\bfv\right) \\
            &= D^{2, e} (I^e_\bfv - P^e_\bfv) \left(  \sprod{\left(\bGamma^{e, k_+(e)}_{\perp, i^e(\bfv)} - \bGamma^\bfv_{r_+(e)}\right) -\left(\bGamma^{e, k_-(e)}_{\perp, i^e(\bfv)} - \bGamma^\bfv_{r_-(e)} \right)}{\bu}  \Lambda^{0,k_+(e)}_\bfv  \right) \\
            &\overset{\mathclap{\strut\text{Lemma~\ref{lem:gamma-v-diff}}}}{=}\hphantom{text} D^{2, e} (I^e_\bfv - P^e_\bfv) \left( \sprod{-\sigma^{e, \bfv} \sum_{s\in\ZZ_K}\bTheta^{1, s}_{1, \bm 0} - \bTheta^{1, s}_{2, \bm 0}}{\bu}  \Lambda^{0,k_+(e)}_\bfv   \right) \\
            &\overset{\mathclap{\strut\text{\eqref{eq:bcurl-gamma-k}}}}{=}\hphantom{text} D^{2, e} (I^e_\bfv - P^e_\bfv) \left( \sprod{ \sigma^{e, \bfv} \sum_{s\in\ZZ_K} \bcurl^s \Theta^{2, s}_{\bm 0}}{\bu}  \Lambda^{0,k_+(e)}_\bfv   \right) \\
            &\overset{\mathclap{\strut\text{Remark~\ref{rem:Xi-e-v-bc}}}}{=}\hphantom{text} D^{2, e} (I^e_\bfv - P^e_\bfv) \left( \sprod{ \sigma^{e, \bfv} \sum_{s\in\ZZ_K} \Theta^{2,s}_{\bm 0}}{\curl_\pw \bu}  \Lambda^{0,k_+(e)}_\bfv   \right) \\
            &\overset{\mathclap{\strut\text{Definition~\ref{def:Psi-edge-vertex}}}}{=}\hphantom{text}  D^{2, e} (I^e_\bfv - P^e_\bfv) \sprod{\Xi^{e, \bfv, +}}{\curl_\pw \bu}  \Lambda^{0,+}_\bfv \\
            &\overset{\mathclap{\strut\text{\eqref{tPi2_intro}}}}{=}\hphantom{text} D^{2, e} (I^e_\bfv - P^e_\bfv) \Psi^{e, \bfv}(\curl_\pw \bu) = \tilde \Pi^2_{e, \bfv} \curl_\pw \bu
        \end{aligned}
    \end{equation}
    and then use again that $\bu \in H(\curl;\Omega)$ implies $\curl_\pw \bu = \curl \bu$.
\end{proof}

In order to complete \eqref{eq:edge_vertex_last} we provide the following lemma.
\begin{lemma} \label{lem:gamma-v-diff}
    Let $e$ be an interior edge connected to vertex $\bfv$, then 

    \begin{equation}
        \bGamma^\bfv_{r_+(e)} - \bGamma^\bfv_{r_-(e)} =  \bGamma^{e, k_+(e)}_{\perp, i^{e}(\bfv)} - \bGamma^{e, k_-(e)}_{\perp, i^{e}(\bfv)} +  \sigma^{e, \bfv} \left(\sum_{s\in\ZZ_K} \bTheta^{1, s}_{1, \bfv} - \bTheta^{1, s}_{2, \bfv} \right),
    \end{equation}
    where $\sigma^{e, \bfv}$ encodes the relative agreement between the edge and vertex parametrizations, see \eqref{eq:sigma-edge-vertex} and Figure~\ref{fig:sketch_sigma_ev}.
\end{lemma}

\begin{proof}

        Let $r \in \ZZ_K$ be some patch index in the vertex-based parametrization. 
        Using Definition~\ref{def:gamma_vertex} and Lemma~\ref{lem:alpha_diff},
        we have
        \begin{equation}
        \begin{aligned}
            \bGamma^\bfv_{r+1} - \bGamma^\bfv_{r} 
            &= \sum_{s \in \ZZ_K} \left(\alpha^{r+1,s}_1 - \alpha^{r,s}_1\right) \bTheta^{1, s}_{1, \bfv} + \left(\alpha^{r+1,s}_2 - \alpha^{r,s}_2\right) \bTheta^{1, s}_{2, \bfv}
            \\
            &= \sum_{s \in \ZZ_K} \left( \delta_{r+1, 0} - \delta_{r+1, s+1}\right) \bTheta^{1, s}_{1, \bfv} + \left(-\delta_{r+1, 0} + \delta_{r+1, s}\right) \bTheta^{1, s}_{2, \bfv} \\
            &= \bTheta^{1, r+1}_{2, \bfv} - \bTheta^{1, r}_{1, \bfv} +  \delta_{r+1, 0} \sum_{s \in \ZZ_K} \left(\bTheta^{1, s}_{1, \bfv} - \bTheta^{1, s}_{2, \bfv}\right).
        \end{aligned}
    \end{equation}
    We then distinguish between two cases, depending on whether the edge-based and vertex based parametrizations align or not (see Figure~\ref{fig:sketch_sigma_ev}). If they align, then we have
    \begin{equation} \label{eq:r_pm_align}
    	\begin{cases}
	        r_-(e)=r+1
            \\
            r_+(e)=r
        \end{cases}
	\end{equation}
    moreover the edge-index of the vertex is $i^e(\bfv) = 0$.
    Let us investigate the relation between $\bTheta^{1,k}_{d,\bi}$ in the different parametrizations.
    For $k\in \cK(e)$, we denote with $F^e_k$ and $F^\bfv_k$
    the mappings of the edge
    and vertex parametrization respectively. As usual we use the shorthand
    $F^g_{k_\pm} = F^g_\pm$ for $g\in \{e,\bfv\}$. Then we have
    in the aligned case simply because $F^e_k = F^\bfv_k$
    \begin{equation} \label{eq:bv-edge-perp_align}
    	\begin{cases}
        \bTheta^{1, k_-(e)}_{\perp,i^e(\bfv)} 
        \coloneqq \tcF^1_{F^e_-}\check\bTheta^{1}_{2,(0,0)} 
        = \tcF^1_{F^\bfv_-}\check\bTheta^{1}_{2,(0,0)} 
        = \bTheta^{1,r_-(e)}_{2,\bfv},
	    \\
	    \bTheta^{1, k_+(e)}_{\perp,i^e(\bfv)} 
        \coloneqq \tcF^1_{F^e_+}\check\bTheta^{1}_{1,(0,0)} 
        = \tcF^1_{F^\bfv_+}\check\bTheta^{1}_{1,(0,0)} = \bTheta^{1,r_+(e)}_{1,\bfv}.
        \end{cases}
	\end{equation}
    If the paramatrizations do not align, then 
    \begin{equation} \label{eq:r_pm_notalign}
    	\begin{cases}
	        r_-(e)=r
            \\
            r_+(e)=r+1
        \end{cases}
	\end{equation}
    moreover the edge-index of the vertex is $i^e(\bfv) = n$ 
    and the mappings $F^e_k$ and $F^\bfv_k$ differ by a rotation
    as illustrated in Figure~\ref{fig:sketch_sigma_ev} (right plot).
    The edge-perpendicular fields defined in \eqref{eq:bv-edge-perp} read then
    \begin{equation} \label{eq:bv-edge-perp_notalign}
    	\begin{cases}
        \bTheta^{1, k_-(e)}_{\perp,i^e(\bfv)} 
        \coloneqq \tcF^1_{F^e_-}\check\bTheta^{1}_{2,(n,0)} 
        = \tcF^1_{F^\bfv_-}\check\bTheta^{1}_{1,(0, 0)} 
        = \bTheta^{1,r_-(e)}_{1,\bfv},
	    \\
	    \bTheta^{1, k_+(e)}_{\perp,i^e(\bfv)} 
        \coloneqq \tcF^1_{F^e_+}\check\bTheta^{1}_{1,(0,n)} 
        = \tcF^1_{F^\bfv_+}\check\bTheta^{1}_{2,(0,0)} 
        = \bTheta^{1,r_+(e)}_{2,\bfv}.            
        \end{cases}
	\end{equation}
    Finally, we infer from Definition~\ref{def:Gamma-edge-perp} that 
    \begin{equation}
        \label{eq:diff_Gamma_edge_perp}
        \bTheta^{1, k_-(e)}_{\perp,i} - \bTheta^{1, k_+(e)}_{\perp,i} = \bGamma^{e, k_-(e)}_{\perp, i} - \bGamma^{e, k_+(e)}_{\perp, i}
    \end{equation}
    holds for all $i$, where the patchwise $\bTheta^{1,k}_{\perp,i}$ functions are extended (as usual) by zero outside of their patches.
    Thus, in the first (aligned) case, we find that
    \begin{equation}
    \begin{aligned}
            \bGamma^\bfv_{r_+(e)} - \bGamma^\bfv_{r_-(e)} 
            &= - (\bGamma^\bfv_{r+1} - \bGamma^\bfv_{r})  \\
            &=  - \Big( \bTheta^{1, r_-(e)}_{2, \bfv} - \bTheta^{1, r_+(e)}_{1, \bfv} + \delta_{r_-(e), 0} \sum_{s \in \ZZ_K} (\bTheta^{1, s}_{1, \bfv} - \bTheta^{1, s}_{2, \bfv} ) \Big) \\
            &= - \Big( \bTheta^{1, k_-(e)}_{\perp,i^e(\bfv)} - \bTheta^{1, k_+(e)}_{\perp,i^e(\bfv)} + \delta_{r_-(e), 0} \sum_{s \in \ZZ_K} (\bTheta^{1, s}_{1, \bfv} - \bTheta^{1, s}_{2, \bfv} ) \Big)
            \\
            &= - \Big(\bGamma^{e, k_-(e)}_{\perp, i^e(\bfv)} - \bGamma^{e, k_+(e)}_{\perp, i^e(\bfv)} +  \delta_{r_-(e), 0} \sum_{s\in\ZZ_K} (\bTheta^{1, s}_{1, \bfv} - \bTheta^{1, s}_{2, \bfv} ) \Big),
        \end{aligned}
    \end{equation}
    and in the second (unaligned) case, we find
    \begin{equation}
    \begin{aligned}
            \bGamma^\bfv_{r_+(e)} - \bGamma^\bfv_{r_-(e)}
            &= \bGamma^\bfv_{r+1} - \bGamma^\bfv_{r}  \\
            &= \bTheta^{1, r_+(e)}_{2, \bfv} - \bTheta^{1, r_-(e)}_{1, \bfv} + \delta_{r_+(e), 0} \sum_{s \in \ZZ_K} (\bTheta^{1, s}_{1, \bfv} - \bTheta^{1, s}_{2, \bfv}) \\
            &= \bTheta^{1, k_+(e)}_{\perp, i^e(\bfv)} - \bTheta^{1, k_-(e)}_{\perp, i^e(\bfv)} + \delta_{r_+(e), 0} \sum_{s\in\ZZ_K} (\bTheta^{1, s}_{1, \bfv} - \bTheta^{1, s}_{2, \bfv}) \\
            &= \bGamma^{e, k_+(e)}_{\perp, i^e(\bfv)} - \bGamma^{e, k_-(e)}_{\perp, i^e(\bfv)} +  \delta_{r_+(e), 0} \sum_{s\in\ZZ_K} (\bTheta^{1, s}_{1, \bfv} - \bTheta^{1, s}_{2, \bfv}).
        \end{aligned}
    \end{equation}
    The desired result follows from the definition of $\sigma^{e,\bfv}$ in \eqref{eq:sigma-edge-vertex}. 
\end{proof}

%% file: sections/invariance.tex
\section{Invariance under rotational reparametrizations}
\label{sec:invariance}

This section deals with proving statements about invariance of finite element spaces 
(Proposition~\ref{prop:invariance_spaces}) and patchwise projections
(Proposition~\ref{prop:invarianceProjections}), when the mapping is reparametrized using
rotations that map the unit square to itself. We start with the spaces.

\InvarianceSpaces*
\begin{proof}
	We notice at first that it is sufficient to show that 
    \begin{equation}\label{eq:invariance_logical}
            \cF^\ell_R \hat V^\ell = \hat V^\ell
    \end{equation}
	because then \eqref{eq:invariance_spaces} follows from
	$$
	\cF^\ell_{F_k \circ R} = \cF^\ell_k \cF^\ell_{R}.
	$$
	In fact, if $\cF^\ell_R$ maps $\hat V^\ell$ to itself, then
    \eqref{eq:invariance_logical} follows.
    This is because $R$ is injective and thus $\cF^\ell_R$ is injective as well.

	We start with $\ell=0$. Notice that 
	$$
	R^{-1}(\bx) = (x_2, 1-x_1).
	$$
	and combine it with \eqref{eq:lambda_reparametrized} so for any $\bx \in \hat\Omega$
    \begin{equation}
            \cF^0_R \hat\Lambda^0_\bi (\bx) = \lambda^0_{i_1}(x_2) \lambda^0_{i_2}(1-x_1)
            = \lambda^0_{n-i_2}(x_1) \lambda^0_{i_1}(x_2)
            = \hat\Lambda^0_{(n-i_2, i_1)} (\bx) \in \hat V^0
            \quad \forall \bi \in \bcI^0.
    \end{equation}

	We continue with $\ell=1$.
	It is obvious from the chain rule that 
	\begin{equation}\label{eq:lambda_deriv_reparametrized}
		(\lambda^0_i)'(1-x) = -(\lambda^0_{n-i})'(x) \quad \forall i \in \{0,...,n\},
	\end{equation}
	which gives for $i \in \{1, ...,n\}$
	\begin{align*}  
		\lambda^1_i(1-t) 
		&= - \sum_{m=0}^{i-1}(\lambda^0_m)'(1-t)
		= \sum_{m=0}^{i-1}(\lambda^0_{n-m})'(t)
		= - \sum_{m=0}^{n-i}(\lambda^0_m)'(t)
		= \lambda^1_{n+1-i}(t)
	\end{align*}
	where we used that $\sum_{m=0}^n (\lambda^0_m)' = 0$ which follows from the partition of unity
    property \eqref{eq:lambda_pu}.
	We continue using $DR^{-T} = DR$
	$$
	\cF^1_R \hat\bLambda^1_{1,\bi}(\bx)
	= DR \be_1 \lambda^1_{i_1}(x_2) \lambda^0_{i_2}(1- x_1)
	= \be_2 \lambda^0_{n-i_2}(x_1) \lambda^1_{i_1}(x_2)
	= \hat\bLambda^1_{2,(n-i_2,i_1)}
	$$

	$$
	\cF^1_R \hat\bLambda^1_{2,\bi}(\bx)
	= DR \be_2 \lambda^0_{i_1}(x_2) \lambda^1_{i_2}(1- x_1)
	= -\be_1 \lambda^1_{n +1 -i_2}(x_1) \lambda^0_{i_1}(x_2)
	= -\hat\bLambda^1_{1,(n+1-i_2,i_1)}
	$$
	which concludes the proof for $\ell=1$.

	At last for $\ell=2$, we follow an analogous argument and use $\det DR = 1$ to 
	get 
	$$
	\cF^2_R \hat\Lambda^2_\bi = \hat\Lambda^2_{(n+1 - i_2, i_1)}
	$$
\end{proof}

Now we move on to the invariance of the patchwise projections.

\invarianceProjections*
\begin{proof}
    Analogous to the proof of Proposition~\ref{prop:invariance_spaces}, it is sufficient to show
    \begin{equation}\label{eq:invariance_projections_logical}
        \cF^\ell_{R} \hat\Pi^\ell (\cF^\ell_{R})^{-1} = \hat\Pi^\ell.
    \end{equation}

    We start with $\ell = 0$. Then we have due to \eqref{eq:theta_reparametrized}, $\det DR = 1$ and 
    the same reasoning as in the proof of Proposition~\ref{prop:invariance_spaces} 
    \begin{equation}\label{eq:invariance_projections_pushforwards}
        \tilde \cF_R^2 \check \Theta^0_\bi = \check \Theta^0_{(n - i_2, i_1)} \quad \text{and}
        \quad \cF_R^0 \hat \Lambda^0_\bi = \hat \Lambda^0_{(n - i_2, i_1)}
    \end{equation}
    Take $\hat\phi \in L^2(\hat\Omega)$ arbitrary. We use 
    \eqref{eq:PushforwardInnerProduct20} and plug in
    \eqref{eq:invariance_projections_pushforwards}
    to obtain
    $$
    \cF^0_{R} \hat\Pi^0 (\cF^0_{R})^{-1} \hat\phi
    = \sum_{\bi \in \bcI^0} \sprod{\check\Theta^0_\bi}{(\cF^0_{R})^{-1} \hat\phi} \cF^0_{R} \hat\Lambda^0_\bi
    = \sum_{\bi \in \bcI^0} \sprod{\tilde \cF^2_R \check\Theta^0_\bi}{\hat\phi} \cF^0_{R} \hat\Lambda^0_\bi
    = \sum_{\bi \in \bcI^0} \sprod{\check\Theta^0_{(n -i_2, i_1)}}{\hat\phi} \hat\Lambda^0_{(n-i_2, i_1)}
    = \hat \Pi^0 \hat \phi
    $$
    where we simply changed the order of summation in the last step.

    In order to move on to $\ell = 1$, 
    we first have to investigate the reparametrization behaviour of $\bar\theta_i$.
    Transform the integral and use $\bar\theta_i(0) = \int_0^1 \theta_i = 1$ for $i\in\{0,...,n\}$
    \begin{align}
        \bar\theta_i(1-t)
        &= \int_{1-t}^1 \theta_{i}(s) ds \nonumber
        = \int_0^t \theta_{i}(1-s) ds \nonumber
        \\ &\overset{\mathclap{\strut\text{\eqref{eq:theta_reparametrized}}}}{=} \int_0^t \theta_{n-i}(s) ds 
            + \int_t^1 \theta_{n-i}(s) ds - \int_t^1 \theta_{n-i}(s) ds \nonumber
        \\ &= 1 - \bar\theta_{n-i}(t) \nonumber
    \end{align}
    for all $t \in [0,1]$.

    For $\ell=1$,
    we compute the pushforward of the $\check\bTheta^1_{d,\bi}$ fields,
    \begin{align}
    \tcF^1_{R} \check\bTheta^1_{1,\bi} (\bx)
    &= DR \, \be_1 \bar\theta_{i_1} (x_2) \theta_{i_2}(1-x_1)
    = \be_2 \theta_{n-i_2}(x_1) \bar\theta_{i_1} (x_2)
    = \check\bTheta^1_{2,(n-i_2, i_1)} (\bx),
    \\ \tilde\cF^1_{R} \check\bTheta^1_{2,\bi} (\bx)
    &= DR \, \be_2 \, \theta_{i_1} (x_2) \bar\theta_{i_2}(1-x_1)
    = - \be_1 (1 - \bar\theta_{n-i_2}(x_1)) \theta_{i_1}(x_2)
    \\ &= \check\bTheta^1_{1,(n-i_2, i_1)}(\bx) - \be_1 1\otimes  \theta_{i_1} (\bx).
    \end{align}
    Let us denote $\hat\nabla_d = \be_d \hat\partial_d$ for $d\in \{1,2\}$.
    Then we compute the pushforward of $\hat\nabla_d \hat\Lambda^0$ using the same properties as
    before and \eqref{eq:lambda_deriv_reparametrized}
    $$
    \cF^1_{R} \hat\nabla_1 \hat\Lambda^0_\bi (\bx)
    = \cF^1_{R} (\be_1 (\lambda^0_{i_1})' \otimes \lambda^0_{i_2})(\bx)
    = \be_2 (\lambda^0_{i_1})'(x_2) \lambda^0_{i_2}(1-x_1)
    = \be_2 \lambda^0_{n-i_2}(x_1) (\lambda^0_{i_1})'(x_2)
    = \hat\nabla_2 \hat\Lambda^0_{(n-i_2, i_1)} (\bx)
    $$
    and
    $$
    \cF^1_{R} \hat\nabla_2 \hat\Lambda^0_\bi (\bx)
    = \cF^1_{R} (\be_2 \lambda^0_{i_1} \otimes (\lambda^0_{i_2})')(\bx)
    = -\be_1 \lambda^0_{i_1}(x_2) (\lambda^0_{i_2})'(1-x_1)
    = \be_1 (\lambda^0_{n-i_2})'(x_1) \lambda^0_{i_1}(x_2)
    = \hat\nabla_1 \hat\Lambda^0_{(n-i_2, i_1)}(\bx)
    $$
    Now we can show \eqref{eq:invariance_projections_logical}
    for $\ell=1$. Define $d' = 3-d$. Take $\hat \bu \in L^2(\hat\Omega)^2$ arbitrary.
    We start by applying \eqref{eq:PushforwardInnerProduct11}
    in the inner
    product and insert the previously shown properties
    \begin{align*}
        \cF^1_{R} \hat\Pi^1 (\cF^1_{R})^{-1} \hat\bu
        &= \sum_{d=1}^2\sum_{\bi \in \bcI^0} \sprod{\check\bTheta^1_{d,\bi}}{(\cF^1_{R})^{-1} \hat\bu}
            \cF^1_{R} \hat\nabla_d \hat\Lambda^0_\bi
        \\ &= \sum_{d=1}^2\sum_{\bi \in \bcI^0} \sprod{\tcF^1_{R} \check\bTheta^1_{d,\bi}}{\hat\bu}
            \cF^1_{R} \hat\nabla_d \hat\Lambda^0_\bi
        \\ &= \sum_{d=1}^2\sum_{\bi \in \bcI^0} \sprod{\check \bTheta^1_{d',(n-i_2, i_1)}
            - \delta_{d,2} \be_1 1\otimes  \theta_{i_1}}{\hat\bu} 
            \hat\nabla_{d'} \hat\Lambda^0_{(n-i_2, i_1)}
        \\ &= \hat\Pi^1 \hat\bu - \sum_{i_1=0}^n \sprod{- \be_1 1 \otimes  \theta_{i_1}}{\hat\bu}
            \hat\nabla_1 \big( \sum_{i_2 = 0}^n \lambda^0_{n-i_2} \big) \otimes \lambda^0_{i_1}
        \\ &= \hat\Pi^1 \hat\bu.
    \end{align*}
    where we used Lemma~\ref{lem:DerivativeSumBasisFunctions} in the last step.

    And we finish with $\ell=2$. We denote $\hat D^2 \coloneqq \hat\partial_1 \hat\partial_2$.
    Compute the pushforward of $\check \Theta^2_\bi$
    $$
    \tilde\cF^0_R \check \Theta^2_\bi (\bx)
    = \bar\theta_{i_2}(1-x_1) \bar\theta_{i_1}(x_2)
    = - \check \Theta^2_{(n - i_2, i_1)} (\bx) + 1 \otimes \bar\theta_{i_1} (\bx)
    $$
    and of $\hat D^2\hat\Lambda^0_\bi$
    $$
    \cF^2_R D^2\Lambda^0_\bi (\bx)
    = (\lambda^0_{i_2})'(1-x_1) (\lambda^0_{i_1})'(x_2)
    = - (\lambda^0_{n-i_2})' \otimes (\lambda^0_{i_1})' (\bx)
    = - D^{2} \Lambda^0_{n - i_2, i_1}
    $$
    and plug them in as before,
    \begin{align*}
        \cF^2_R \hat\Pi^2 (\cF^2_R)^{-1}f
        & = \sum_{\bi \in \bcI^0} \sprod{\check \Theta^2_\bi}{(\cF^0_R)^{-1} \hat f} \cF^2_R D^{2} \Lambda^0_\bi
        \\ &= \sum_{\bi \in \bcI^0} \sprod{- \check \Theta^2_{(n - i_2, i_1)}}{\hat f}  (- D^{2} \Lambda^0_{n - i_2, i_1})
            + \sum_{i_1 =0}^n\sprod{1 \otimes \bar\theta_{i_1}}{\hat f} 
                \left(-D^2 \big(\sum_{i_2 =0}^n\lambda^0_{n-i_2}\big) \otimes \lambda^0_{i_1}\right)
        \\ &= \hat\Pi^2 \hat f,
    \end{align*}
    using again Lemma~\ref{lem:DerivativeSumBasisFunctions} in the final step.
\end{proof}

%% file: sections/homogeneous.tex
\def\ext{\textnormal{ext}}
\def\sfE{\mathsf{E}}

\section{Homogeneous boundary conditions}
\label{sec:hom}
In this section, we consider the case where the primal de Rham complex has homogeneous
boundary conditions, i.e.~instead of \eqref{dR} we have the following de Rham complex
\begin{equation}
	\{0\} 
	~ \rightarrow  ~
	V^{0} = H_0^1(\Omega)
	~ \xrightarrow{ \nabla }  ~
	V^{1} = H_0(\curl;\Omega) 
	~ \xrightarrow{ \curl}  ~
	V^{2} = L^2(\Omega) 
	~ \xrightarrow{\int_\Omega}  ~
	\RR.
\end{equation}

\subsection{Extended domain}

\begin{figure}
    \centering
    \def\svgwidth{0.6\textwidth}
    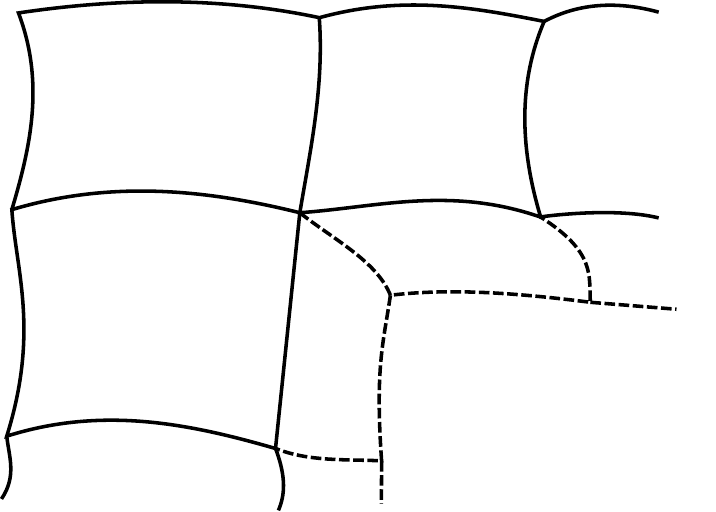
    \caption{Extended geometry (dashed lines) at a boundary vertex $\bfv$ and $K(\bfv) = 3$.
        $\Omega_{k_3}$ and 
        $\Omega_{k_4}$ are new patches of $\Omega_\ext$.
    }
    \label{fig:geometry_extended}
\end{figure}

We extend $\Omega$ to a multipatch domain $\Omega_\ext$
by attaching one exterior patch outside of $\Omega$ to every boundary edge $e$.
Its mapping is chosen such that it parametrizes $e$ in the same way as the
adjacent patch in $\Omega$ (up to orientation),
and the discrete spaces on the exterior patch are built from the same univariate spaces $\VV^0$, $\VV^1$
as on the patches of $\Omega$ (cf.~Section~\ref{tensorprodspaces}).
At a boundary vertex $\bfv$, the exterior patches of the two boundary edges attached to $\bfv$
share a new edge emanating from $\bfv$, along which their parametrizations are again chosen to match.
Since $\Omega$ is Lipschitz, its interior angle at every boundary vertex is strictly smaller than $2\pi$,
which leaves room for the two exterior patches at $\bfv$,
so the exterior mappings can be chosen to satisfy \eqref{kappa_12} and \eqref{eq:local_quasi_uniformity}
with constants depending only on those of $\Omega$ and on its angles at boundary vertices,
while the valence grows by at most two, see Figure \ref{fig:geometry_extended}.
Hence, $\Omega_\ext$, whose edges and vertices we denote by $\bar\cE$ and $\bar\cV$, satisfies the assumptions of Section~\ref{sec:geom} and
\begin{itemize}
    \item every patch of $\Omega$ is also a patch of $\Omega_\ext$,
    \item for any boundary edge $e$ there is an adjacent patch in the extended domain attached 
        to $e$ so that $e$ becomes an inner edge in the extended domain,
    \item for any boundary vertex $\bfv$ there is a new edge in the extended domain
        with a patch on either side, so $\bfv$ becomes an inner vertex in the extended domain
        with $K(\bfv) + 2$ attached patches. 
\end{itemize}
See Figure~\ref{fig:geometry_extended}.
For $\Omega_\ext$, we also make some specific choices for $k_\pm(e)$ 
and $k_r(\bfv)$, as they are introduced in Section~\,\ref{sec:reparametrizations}, for edges and vertices of $\Omega$.
For interior edges and vertices of $\Omega$ they are the same in the extended domain.
For boundary edges $e$ of $\Omega$, $k_+$ is chosen as the patch inside $\Omega$. 
For all vertices $\bfv \in \cV$, with $\cV$ being the set of vertices of $\Omega$ as before,
we keep $k_r(\bfv)$ the same in the extended domain. 
For boundary vertices we have the indices of the new patches $k_K$ and $k_{K+1}$
and for $k_*(\bfv)$, which was introduced for the definition of $P^\bfv$ at \eqref{Pv}, we set $k_*(\bfv) = k_{K+1}$.

Our approach to obtain operators on $\Omega$ will be to define operators on $\Omega_\ext$
without boundary conditions, as it was done in the main part of the paper, and then 
restrict them to $\Omega$. We will describe this construction in detail in the next section.

\subsection{Operators}
\label{sec:ModificationCorrectionOperators}

We define the operators on $\Omega$ with the help of the extended domain. Since the extended domain
satisfies the assumptions of Section~\ref{sec:geom}, as sketched above, we can apply the whole construction from the main part of the
paper on $\Omega_\ext$ and inherit the properties that we have shown.
We will indicate all operators in the extended domain with a "bar". 

Let us denote with $\sfE: L^2(\Omega) \rightarrow L^2(\Omega_\ext)$ the extension-by-zero operator
and with $\mathsf{R}: L^2(\Omega_\ext) \rightarrow L^2(\Omega)$ the restriction operator.
Both of these are also defined for vector-valued fields.
We use some operator $\bar S$ on the extended domain to 
define a new operator $S$ on $\Omega$ as
\begin{equation}\label{eq:definition_operators_hom_bc}
    S \coloneqq \mathsf{R} \bar S \sfE
\end{equation}
for $\bar S$ being one of the following:
\begin{itemize}
    \item a projection operator $\bar P^g$ or $\bar I^g$, $g\in\{e,\bfv,(e,\bfv)\}$, 
        defined in Section~\ref{sec:discrete_projections}
    \item a differential operator in 
        $\{\bar \nabla_\pw, \bar \nabla^k_{1}, \bar \nabla^k_2, \bar \nabla^e_\perp, 
        \bar \nabla^e_\parallel, \bar D^{2,k}, \bar D^{2,e}\}$
        from Section~\ref{sec:multipatch_differential_operators}
    \item an antiderivative operator $\bar \Phi^e_d$, $\bar \Phi^{e,\bfv}_d$ for $d \in \{\parallel, \perp\}$,
        $\bar\Phi^\bfv$, or
        $\bar \Psi^g$ for $g\in\{e,(e,\bfv)\}$ (see Section~\ref{sec:ConstructionCommutingProjections})
    \item $\bar \Pi^\ell_\pw$ for $\ell \in \{0,1,2\}$ (see Section~\ref{sec:Pipw})
\end{itemize}
with $e \in \cE$, $\bfv \in \cV$, $k\in\cK$, being the edges, vertices and patch indices of $\Omega$ respectively.
For a boundary vertex $\bfv$ of $\Omega$, we choose $\bar\beta^s(\bfv) = \delta_{s,K+1}$, with $s\in \ZZ_{K+2}$ and 
$K = K(\bfv)$ the number of adjacent patches in $\Omega$, to construct
the vertex antiderivative operator $\bar \Phi^\bfv$ (cf.~Definition~\ref{def:Phi-v}).
With this definition of the operators on $\Omega$,
we obtain the following commuting property.
\begin{lemma}\label{lem:commutativity_extension_S}
    Let $\bar S$ be one of the operators listed above and define $S$ as in \eqref{eq:definition_operators_hom_bc}.
    Then 
    \begin{equation}\label{eq:commutativity_extension_S}
        \bar S \sfE = \sfE S
    \end{equation}
\end{lemma}
\begin{proof}
Using the definition, we get that \eqref{eq:commutativity_extension_S} is equivalent to
\begin{equation}
    \bar S \sfE = \sfE \mathsf{R} \bar S \sfE
\end{equation}
which clearly holds if and only if for any $v$ s.t. $\sfE v$ is in the domain of $\bar S$
\begin{equation}\label{eq:zero_outside_omega}
    \bar S \sfE v = 0 \quad \text{in } \Omega_\ext \setminus \Omega.
\end{equation}
In order to show commutativity with $\sfE$ we thus only have to show \eqref{eq:zero_outside_omega} which we 
will do next.

Let us start with projection operators $\bar P^e$ and $\bar I^e$
for an edge $e$ in $\Omega$.
Take $\phi_h \in V^0_\pw$ arbitrary where $V^0_\pw$
is defined on $\Omega$. For inner edges of $\Omega$,
$\supp \bar P^e \sfE\phi_h$ is clearly contained in $\overline \Omega$ and thus \eqref{eq:zero_outside_omega} holds.
The same is true for $\bar I^e$, $\bar P^e_\bfv$, and $\bar I^e_\bfv$ for any vertex $\bfv$
of $\Omega$.
For a boundary edge $e$, $\bar I^e \sfE \phi_h$ is clearly zero 
outside of $\Omega$. Due to the choice of $k_+$ as the patch inside of $\Omega$, the definition
gives $\bar P^e \sfE\phi_h = 0$. The same reasoning applies to $\bar I^e_\bfv$
and $\bar P^e_\bfv$ again. 

When $\bfv \in \cV$ is an interior vertex of $\Omega$, then $\supp \bar P^\bfv \sfE \phi_h \subset \overline \Omega$
as well as $\supp \bar I^\bfv \sfE\phi_h \subset \overline \Omega$
is again clear from its definition.
For a boundary vertex $\bfv$, thanks to the choice of $k_*(\bfv) = k_{K+1}(\bfv)$, which lies outside
of $\Omega$, we get $\bar P^\bfv \sfE \phi_h = 0$. $\bar I^\bfv \sfE \phi_h$ vanishing outside of $\Omega$ follows again
directly from its definition.

For differential operators $\bar D$, that were listed above, $\bar D\sfE\phi_h = 0$ outside of $\Omega$ is obvious,
as well as for $\bar\Pi^\ell_\pw$.

Let us investigate the antiderivative operators. 
We start with an interior edge $e$ of $\Omega$. 
Let $\bu \in L^2(\Omega)^2$. Then
$\supp \bar\Phi^e_d \sfE \bu \subset \overline \Omega$ for $d\in \{\parallel, \perp\}$ 
follows directly from Definition \ref{def:Phi-e-d}.
If $e$ is a boundary edge, then it follows from the fact that 
$\supp \bar\bGamma^{e,-}_{d,i} \subseteq \overline \Omega_{k_-}$
and the choice of $k_-$ as the patch outside $\Omega$. The analogous reason applies to
$\bar\Psi^e$. $\supp \bar \Psi^{e,\bfv} \sfE f \subset \overline \Omega_{k_+}$ is true by construction
for any $f \in L^2(\Omega)$.

For $\bar \Phi^\bfv$ it requires a little more work.
For vertices $\bfv\in\cV$, that are in the interior of $\Omega$, 
we get directly from Definition~\ref{def:Phi-v} that $\supp \bar \Phi^\bfv \bu \subset \overline \Omega$. 
So assume now that $\bfv \in \cV$ is a boundary vertex of $\Omega$ and be reminded
of the definition of $\Phi^\bfv$ above at \eqref{eq:definition_operators_hom_bc}
and the special choice of $\bar \beta^s(\bfv) = \delta_{s,K+1}$.
In the extended domain, we have $k_0, ..., k_{K-1}$ being 
patches inside $\Omega$ and $k_K$ and $k_{K+1}$ outside.
So it is sufficient to show that 
\begin{equation}\label{eq:bGamma_extended_vanishes}
    \bar\bGamma^\bfv_{K}|_\Omega = \bar\bGamma^\bfv_{K+1}|_\Omega = 0
\end{equation}
where 
\begin{equation}
    \bar \bGamma^\bfv_r
    = \sum_{s \in \ZZ_{K+2}} \bar\alpha^{r,s}_1 \bar\bTheta^{1,s}_{1,\bfv}
        + \bar\alpha^{r,s}_2 \bar\bTheta^{1,s}_{2,\bfv} \quad \text{for }r \in \ZZ_{K+2}
\end{equation}
are the weighting functions for $\bar\Phi^\bfv$ (cf. Definition~\ref{def:Phi-v}).
For $r \in \{K, K+1\}$, $\bar\alpha_1^{r,K+1} = 0$ by definition and
\begin{equation}
    \bar\alpha_1^{r,s} - \bar\alpha_1^{r,s-1} = 0 \quad \text{for } s = 0,...,K-1
\end{equation}
by the choice of $\bar\beta^s$. Thus $\bar\alpha_1^{r,s} = 0$ for $s \in \{0,1,...,K-1\}$.
$\bar\alpha_2^{r,s} = 0$ follows from \eqref{eq:alpha2},
with indices taken modulo $K+2$, and so we have \eqref{eq:bGamma_extended_vanishes}.

It only remains to show \eqref{eq:zero_outside_omega} for the antiderivative operator
$\bar\Phi^{e,\bfv}_d$, $d\in \{\parallel, \perp\}$, but this follows from its
Definition~\ref{def:Phi-e-v} since
\begin{equation}
    \bar\Phi^{e,\bfv}_\parallel \coloneqq \bar\Phi^\bfv \quad\text{and}\quad \bar\Phi^{e,\bfv}_\perp \coloneqq \bar\Phi^e_\perp
\end{equation}
for both of which we have shown \eqref{eq:zero_outside_omega} already.
\end{proof}

Then we define 
correction operators $\tPi^\ell_g$ for $\ell \in \{0,1,2\}$ and
$g \in \{e,\bfv,(e,\bfv)\}$ and the commuting operators $\Pi^\ell$
as described in Section~\ref{sec:ConstructionCommutingProjections}.
With Lemma~\ref{lem:commutativity_extension_S}
we obtain the commutativity with the zero extension for the commuting projections. 
\begin{corollary}\label{lem:commutativity_extension_Pi}
    For $\ell \in \{0,1,2\}$, we have
    \begin{equation}
        \bar\Pi^\ell \sfE v = \sfE \Pi^\ell v \quad \forall v \in L^2(\Omega)
    \end{equation}
    where we implicitly mean that $v$ is vector-valued for $\ell = 1$.
\end{corollary}
\begin{proof}
    We set $\tPi^2_{\ext,\bfv}=0$ for $\bfv\in\bar\cV$ and
    $\tPi^2_\bfv=0$ for $\bfv\in\cV$.
    The patchwise projections $\Pi^\ell_\pw$ commute as explained above. All the ingredients 
    of the correction operators $\tPi^\ell_g$, $g\in\{e,\bfv,(e,\bfv)\}$,
    with $e\in \cE$ and $\bfv \in \cV$, commute with the extension
    and hence the correction operators themselves do, i.e.~$\tPi^\ell_{\ext,g} \sfE = \sfE \tPi^\ell_g$,
    where $\tPi^\ell_{\ext,g}$ denotes the correction operators on $\Omega_\ext$.
    It remains to show that $\tPi^\ell_{\ext,g} \sfE = 0$ if $g$ involves an exterior edge
    $\bar e \in \bar \cE \setminus \cE$ or an exterior vertex $\bar \bfv \in \bar \cV \setminus \cV$.

    All patches adjacent to an exterior edge $\bar e$ lie outside of $\Omega$. Thus, 
    $\bar P^{\bar e} \sfE$, $\bar I^{\bar e} \sfE$, $\bar P^{\bar e}_\bfv \sfE$ and $\bar I^{\bar e}_\bfv \sfE$ vanish
    for any vertex $\bfv\in\bar\cV$,
    and so do $\bar \Phi^{\bar e}_d \sfE$, $d\in \{\perp, \parallel\}$,
    and $\bar \Psi^{\bar e} \sfE$, since their weight functions
    are supported on these patches. Hence, $\tPi^\ell_{\ext,\bar e} \sfE = 0$ for $\ell \in \{0,1,2\}$.
    The same argument gives $\tPi^\ell_{\ext,\bar \bfv} \sfE = 0$ for an exterior vertex $\bar \bfv$
    and $\tPi^\ell_{\ext,\bar e,\bar \bfv} \sfE = 0$ if both $\bar e$ and $\bar \bfv$ are exterior.

    It remains to consider $\tPi^\ell_{\ext,\bar e,\bfv}$ with $\bar e \in \bar \cE \setminus \cE$ and 
    a boundary vertex $\bfv \in \cV$ of $\Omega$.
    For $\ell = 0$, the claim follows from $\bar P^{\bar e}_\bfv \sfE = \bar I^{\bar e}_\bfv \sfE = 0$.
    For $\ell = 1$, we have $\bar \Phi^{\bar e,\bfv}_\perp \sfE = \bar \Phi^{\bar e}_\perp \sfE = 0$,
    while $\bar \Phi^{\bar e,\bfv}_\parallel \sfE \bu = \bar \Phi^\bfv \sfE \bu$ vanishes 
    in $\Omega_\ext \setminus \Omega$ by \eqref{eq:zero_outside_omega}.
    Since $\bar P^{\bar e}_\bfv$ and $\bar I^{\bar e}_\bfv$ only act on coefficients on the patches 
    adjacent to $\bar e$, which lie outside of $\Omega$, we get
    \begin{equation}
        \bar P^{\bar e}_\bfv \bar \Phi^\bfv \sfE \bu = \bar I^{\bar e}_\bfv \bar \Phi^\bfv \sfE \bu = 0
    \end{equation}
    and thus $\tPi^1_{\ext,\bar e,\bfv} \sfE = 0$.
    For $\ell = 2$, \eqref{eq:sigma-edge-vertex} gives $\bar \sigma^{\bar e,\bfv} = 0$, 
    since $k_0(\bfv)$ is a patch of $\Omega$ and hence $k_0(\bfv) \notin \{k_-(\bar e), k_+(\bar e)\}$.
    Thus, $\bar \Psi^{\bar e,\bfv} = 0$ and $\tPi^2_{\ext,\bar e,\bfv} = 0$.

    We summarize,
    \begin{align*}
        \bar \Pi^\ell \sfE 
        &= \bar \Pi^\ell_\pw \sfE
            + \sum_{\bar e \in \bar\cE} \tPi^\ell_{\ext,\bar e} \sfE
            + \sum_{\bar \bfv \in \bar\cV} \tPi^\ell_{\ext,\bar \bfv} \sfE
            + \sum_{\bar e \in \bar\cE, \bar \bfv \in \bar\cV(\bar e)} \tPi^\ell_{\ext,\bar e, \bar \bfv} \sfE
        \\ &= \sfE \Pi^\ell_\pw
            + \sum_{e \in \cE} \sfE \tPi^\ell_{e}
            + \sum_{\bfv \in \cV} \sfE \tPi^\ell_{\bfv}
            + \sum_{e \in \cE, \bfv \in \cV(e)} \sfE \tPi^\ell_{e, \bfv}
        = \sfE \Pi^\ell.
    \end{align*}
\end{proof}

Before the proof of the main result for homogeneous boundary conditions, we need a
lemma concerning the maximal support extension defined at Definition~\ref{def:local_domains}.

\begin{lemma}\label{lem:difference_support_extensions}
    For any $k\in \cK$ and $\bi \in \bcI^0$, we have
    \begin{equation}
        \bar E_h(S^k_\bi) \setminus E_h(S^k_\bi) \subset \overline \Omega_\ext \setminus \overline\Omega.
    \end{equation}
\end{lemma}
\begin{proof}
    Notice that since $k$ is in $\cK$, i.e.~a patch in $\Omega$, the single patch extension 
    $E_k(S^k_\bi)$ is the same in the extended domain and thus
    \begin{equation}
        \bar E_h(S^k_\bi) = E_k(S^k_\bi) \cup \bar E_\cV(S^k_\bi) \cup \bar E_\cE(S^k_\bi),
    \end{equation}
    where $\bar E_\cV(S^k_\bi)$ and $\bar E_\cE(S^k_\bi)$ are the overlapping 
    vertex and edge domain on $\Omega_\ext$ respectively defined at Definition~\ref{def:local_domains}.
    Then observe
    \begin{equation}
        \bar E_\cV(S^k_\bi) \setminus E_\cV(S^k_\bi) \subset \overline\Omega_\ext \setminus \overline\Omega
        \quad \text{ and } \quad 
        \bar E_\cE(S^k_\bi) \setminus E_\cE(S^k_\bi) \subset \overline\Omega_\ext \setminus \overline\Omega.
    \end{equation}
    which is a simple consequence of the definition of the overlapping vertex and edge
    domain. With that,
    \begin{equation}
        \bar E_h(S^k_\bi) \setminus E_h(S^k_\bi) 
        \subset \left(\bar E_\cV(S^k_\bi) \setminus E_\cV(S^k_\bi)\right)
            \cup \left(\bar E_\cE(S^k_\bi) \setminus E_\cE(S^k_\bi)\right)
    \end{equation}
    proves the claim.
\end{proof}

\subsection{Main result}

\begin{theorem}\label{thm:main_hom}
    The operators $\Pi^\ell$ defined in Section~\ref{sec:ConstructionCommutingProjections} using the 
    modified correction operators of Section~\ref{sec:ModificationCorrectionOperators} 
    are projection operators onto $V^\ell_\cc$
    and commute with the differential operators, in the sense that 
    \begin{equation}
        \label{eq:cp-grad-hom}
        \Pi^1 \nabla \phi = \nabla \Pi^0 \phi,
        \qquad \forall\phi \in H^1_0(\Omega),
    \end{equation}
    and
    \begin{equation}
        \label{eq:cp-curl-hom}
        \Pi^2 \curl \bu = \curl \Pi^1 \bu,
        \qquad \forall\bu \in H_0(\curl;\Omega).
    \end{equation}
    As in Theorem~\ref{thm:main}, we have for any $k \in \cK$ and $\bi \in \bcI^0$
    \begin{equation}
        \Norm{ \Pi^\ell u}_{L^2(S^k_\bi)} \le C \Norm{u}_{L^2(E_h(S^k_\bi))},
        \qquad u \in L^2(\Omega),
    \end{equation}
    where we implicitly mean that $u$ is vector-valued for $\ell=1$.
\end{theorem}
\begin{proof}
    Let $\bar\cK$ be the set of patch indices in the extended domain and 
    $\bar E_h(S^{k}_\bi)$ be the extension of the support $S^k_\bi$ 
    in the extended domain (cf.~Definition~\ref{def:local_domains}).
    Remember that $S^k_\bi$ is the support of $\Lambda^{0,k}_\bi$ defined at \eqref{eq:Ski} which is a
    subset of $\overline \Omega$.
    The stability follows from applying the extension, using the commutativity, and 
    Theorem~\ref{thm:main}
    \begin{equation}
        \Norm{\Pi^\ell \bu}_{L^2(S^k_\bi)}
        = \Norm{\sfE \Pi^\ell \bu}_{L^2(S^k_\bi)}
        \leq C \Norm{\sfE \bu }_{L^2(\bar E_h(S^k_\bi))}
        \overset{\text{Lemma~\ref{lem:difference_support_extensions}}}{=} C \Norm{\bu }_{L^2(E_h(S^k_\bi))}.
    \end{equation}

    In order to show \eqref{eq:cp-grad-hom},
    we use the commutativity of $\sfE$ with $\nabla$ on $H^1_0(\Omega)$ and $\Pi^\ell$
    (Lemma~\ref{lem:commutativity_extension_Pi}),
    and Theorem~\ref{thm:main},
    \begin{equation}
        \sfE \Pi^1 \nabla \phi
        = \bar\Pi^1 \nabla \sfE \phi
        = \nabla \bar\Pi^0 \sfE \phi
        = \sfE \nabla \Pi^0 \phi
    \end{equation}
    which implies \eqref{eq:cp-grad-hom}.
    Analogously,
    \begin{equation}
        \sfE \Pi^2 \curl \bu
        = \bar\Pi^2 \curl \sfE \bu
        = \curl \bar\Pi^1 \sfE \bu
        = \sfE \curl \Pi^1 \bu
    \end{equation}
    implies \eqref{eq:cp-curl-hom}.

    Note that because $P^e = P^e_\bfv = 0$ for boundary edges of $\Omega$ and $P^\bfv = 0$
    for boundary vertices of $\Omega$, $P$ defined as in \eqref{P} is a conforming projection
    in the homogeneous boundary case, i.e.~as before
    \begin{equation}
        P: V^0_\pw \rightarrow V^0_\cc.
    \end{equation}
    Hence, $\Pi^0 = P \Pi^0_\pw$ maps to $V^0_\cc$.

    For $\Pi^1$ we observe that
    \begin{equation}\label{eq:extension_is_hcurl}
    \sfE \Pi^1 \bu = \bar\Pi^1 \sfE \bu \in H(\curl;\Omega_\ext) \quad \forall \bu \in L^2(\Omega)^2.
    \end{equation}
    It is easy to show using an extension and integration by parts argument 
    that if $\sfE \bw \in H(\curl;\Omega_\ext)$ for any $\bw \in H(\curl;\Omega)$
    then $\bw \in H_0(\curl;\Omega)$. See \cite{Monk.2003} for details on $H(\curl)$ spaces. 
    Hence, \eqref{eq:extension_is_hcurl} implies that $\Pi^1 \bu \in H_0(\curl;\Omega)$
    and thus
    $\Pi^1: L^2(\Omega)^2 \rightarrow V^1_\cc$. By definition of $\Pi^2$, it is clear that it maps to $V^2_\cc$.

    In order to show that $\Pi^\ell$, $\ell\in\{0,1, 2\}$, is a projection, use the fact that 
    $\bar\Pi^\ell$ is a projection in the 
    extended domain,
    \begin{equation}
        \sfE \Pi^\ell v_h = \bar\Pi^\ell \sfE v_h = \sfE v_h
    \end{equation}
    for $v_h \in V^\ell_\cc$.
\end{proof}

%% file: img/extended_geometry.pdf_tex
\begingroup%
  \makeatletter%
  \providecommand\color[2][]{%
    \errmessage{(Inkscape) Color is used for the text in Inkscape, but the package 'color.sty' is not loaded}%
    \renewcommand\color[2][]{}%
  }%
  \providecommand\transparent[1]{%
    \errmessage{(Inkscape) Transparency is used (non-zero) for the text in Inkscape, but the package 'transparent.sty' is not loaded}%
    \renewcommand\transparent[1]{}%
  }%
  \providecommand\rotatebox[2]{#2}%
  \newcommand*\fsize{\dimexpr\f@size pt\relax}%
  \newcommand*\lineheight[1]{\fontsize{\fsize}{#1\fsize}\selectfont}%
  \ifx\svgwidth\undefined%
    \setlength{\unitlength}{343.67252649bp}%
    \ifx\svgscale\undefined%
      \relax%
    \else%
      \setlength{\unitlength}{\unitlength * \real{\svgscale}}%
    \fi%
  \else%
    \setlength{\unitlength}{\svgwidth}%
  \fi%
  \global\let\svgwidth\undefined%
  \global\let\svgscale\undefined%
  \makeatother%
  \begin{picture}(1,0.71381956)%
    \lineheight{1}%
    \setlength\tabcolsep{0pt}%
    \put(0,0){\includegraphics[width=\unitlength,page=1]{extended_geometry.pdf}}%
    \put(0.58135017,0.53711408){\color[rgb]{0,0,0}\makebox(0,0)[lt]{\lineheight{1.25}\smash{\begin{tabular}[t]{l}\Large$\Omega_{k_0}$\end{tabular}}}}%
    \put(0.21513693,0.52807035){\color[rgb]{0,0,0}\makebox(0,0)[lt]{\lineheight{1.25}\smash{\begin{tabular}[t]{l}\Large$\Omega_{k_1}$\end{tabular}}}}%
    \put(0.18720756,0.24834506){\color[rgb]{0,0,0}\makebox(0,0)[lt]{\lineheight{1.25}\smash{\begin{tabular}[t]{l}\Large$\Omega_{k_2}$\end{tabular}}}}%
    \put(0.44204771,0.20145183){\color[rgb]{0,0,0}\makebox(0,0)[lt]{\lineheight{1.25}\smash{\begin{tabular}[t]{l}\Large$\Omega_{k_3}$\end{tabular}}}}%
    \put(0.62607462,0.33570406){\color[rgb]{0,0,0}\makebox(0,0)[lt]{\lineheight{1.25}\smash{\begin{tabular}[t]{l}\Large$\Omega_{k_4}$\end{tabular}}}}%
    \put(0.38777856,0.43720053){\color[rgb]{0,0,0}\makebox(0,0)[lt]{\lineheight{1.25}\smash{\begin{tabular}[t]{l}\Large$\bfv$\end{tabular}}}}%
    \put(0,0){\includegraphics[width=\unitlength,page=2]{extended_geometry.pdf}}%
  \end{picture}%
\endgroup%